\documentclass[12pt,leqno]{amsart}
\usepackage[a4paper, top=2.4cm, bottom=2cm, left=3cm, right=3cm]{geometry}

\usepackage{amsmath,amssymb,latexsym,amsthm, enumerate,enumitem,amscd,hyperref}
\usepackage{graphicx,tikz}
\usetikzlibrary{positioning,arrows}
\usepackage[utf8]{inputenc} 
\usepackage[T1]{fontenc}
\usepackage{hyperref}
\usepackage{theoremref}
\usepackage{wrapfig}
\usepackage{microtype}

\numberwithin{equation}{section}
\theoremstyle{plain}
\newtheorem{lem}[equation]{Lemma}

\newtheorem{prop}[equation]{Proposition}
\newtheorem{thm}[equation]{Theorem}
\newtheorem{cor}[equation]{Corollary}

\theoremstyle{definition}
\newtheorem{definition}[equation]{Definition}
\newtheorem{assumption}[equation]{Assumption}

\newtheorem{remark}[equation]{Remark}

\newtheorem*{claim*}{Claim}
\newtheorem*{que*}{Question}
\newtheorem*{remark*}{Remark}
\newtheorem*{definition*}{Definition}
\newtheorem*{mthm*}{Main Theorem}

\newcommand{\type}{\operatorname{Type}}

\newcommand{\bC}{\mathfrak C}

\newcommand{\Y}{\Upsilon}

\newcommand{\lk}{\operatorname{lk}}

\newcommand{\wtC}{\widetilde C}

\newcommand{\Sh}{\mathfrak{S}}

\newcommand\ck{\textup{C}$_k$}

\title[Shape reduction]{Shape reduction, contractibility, and non-positive curvature for typed simplicial complexes}

\author[K. Goldman]{Katherine Goldman}
\address{Department of Mathematics and Statistics,
    McGill University,
    Burnside Hall,
    805 Sherbrooke Street West,
    Montreal, QC,
    H3A 0B9, Canada}
    \email{kat.goldman@mcgill.ca}

\author[J. Huang]{Jingyin Huang}
\address{Department of Mathematics, The Ohio State University, 100 Math Tower, 231 W 18th Ave, Columbus, OH 43210, U.S.}
\email{huang.929@osu.edu}

\begin{document}

\begin{abstract}
We give a combinatorial criterion for the contractibility of
simply connected simplicial complexes modeled on Coxeter
diagrams, in terms of certain 4-cycles and 6-cycles in the links. In the presence of a type-preserving group
action, we also obtain, up to subdivision, invariant subcomplexes
exhibiting one of three forms of nonpositive curvature. Namely, they can be CAT$(0)$ spaces, injective metric spaces, or Bestvina complexes. 
Our framework has applications to the
$K(\pi,1)$ conjectures for Artin groups and Shephard groups,
and more broadly to the geometry of groups with a suitable
system of parabolic subgroups.
\end{abstract}

\maketitle

\section{Introduction}
\label{sec:intro}
A space is \emph{aspherical} if all its higher homotopy groups
vanish. For connected CW complexes, this is equivalent to
contractibility of the universal cover. Many spaces in topology and geometric group theory are given by specifying their cells and the ways in which these cells are assembled. We are motivated by the question of 
when can one read from these data that the spaces are aspherical.

Gromov’s link condition gives a particularly simple criterion for cube complexes: if the link of each vertex of a finite dimensional cube complex is flag, then its universal cover, with the standard piecewise Euclidean metric, is CAT$(0)$ and hence contractible. The hypothesis is local and purely combinatorial, which makes this criterion particularly useful in topology and group theory. There are also a number of local combinatorial criteria for asphericity for other types of complexes, including for example, systolic complexes \cite{januszkiewicz2006simplicial}, Garside groupoids and their Bestvina complexes \cite{Bestvina1999,charney2004bestvina}, \cite[Thm 3.3 and Sec 8]{bessis2006garside}, Helly complexes and \emph{sweakly modular} complexes \cite{weaklymodular}, $\widetilde A_n$-like and $\widetilde C_n$-like complexes \cite{haettel2021lattices,haettel2022link}, 353-complexes \cite{huang2025353}, and 7-located locally 5-large complexes \cite{osajda2015combinatorial,hoda20257,goldman20257}. From our point of view, each of these criteria has a particular ``Coxeter shape'' lurking in the background.

Our aim is to develop simple local combinatorial criteria for the asphericity of complexes built from general ``Coxeter shapes''. We work in the simply connected setting, as one does after passing to the universal cover, and seek combinatorial conditions on links that guarantee the contractibility of the whole complex, and nonpositive-curvature-like (but not necessarily CAT$(0)$) features of the complex. 

The main application will be on $K(\pi,1)$ problems related to Artin groups and Shephard groups. More broadly, our criterion applies to groups
equipped with a suitable system of parabolic subgroups, a
framework encompassing several other important variants of
Artin groups, Coxeter groups and braid groups. We present the criterion in
Section~\ref{subsec:main theorem} and its group-theoretic
applications in Section~\ref{subsec:intro group}.

\subsection{The main theorem}
\label{subsec:main theorem}
A \emph{Coxeter diagram} is a finite simple graph such that each edge is labeled by an integer $\ge 3$ or by $\infty$. 
Let $\Lambda$ be a Coxeter diagram with vertex set $S=\{s_1,\ldots,s_n\}$. A simplicial complex $\Delta_S$ is of
\emph{type $S$} if it is finite dimensional, flag and admits a type
function $\type\colon \Delta_S^{(0)}\to\{\hat s_1,\ldots,\hat s_n\}$
whose restriction to the vertex set of each maximal simplex is a bijection. If the type of the vertices of a face $\sigma$ are $\{\hat s:s\in T\}$, then the \emph{type} of $\sigma$ is defined to be $\widehat T$. The complex $\Delta_S$ is \emph{firm} if each codimension 1 face is contained in at least two top dimensional simplices.

\begin{definition}
	\label{def:complex}
A \emph{regular simplicial complex $\Delta_\Lambda$ modeled on $\Lambda$} is a simplicial complex of type $S$ such that
\begin{enumerate}
	\item for any simplex $\sigma$ of codimension $\ge 2$ in $\Delta_S$, $\lk(\sigma,\Delta_S)$ is connected;
\item for any simplex $\sigma$ of codimension $\ge 3$ in $\Delta_S$, $\lk(\sigma,\Delta_S)$ is simply connected;
\item  for any codimension two simplex $\sigma$ of type $\widehat T$ such that $S\setminus T$ gives two nonadjacent vertices in $\Lambda$, $\lk(\sigma,\Delta_S)$ is a complete bipartite graph; and
\item for any codimension two simplex $\sigma$ of type $\widehat T$ such that $S\setminus T$ spans an edge in $\Lambda$ with label $m$, $\lk(\sigma,\Delta_S)$ is a graph with girth $\ge 2m$.
\end{enumerate}
\end{definition}
We adopt the convention that the empty simplex has dimension $-1$ and its link is the whole complex. In particular, by Conditions (1) and (2), when $\dim (\Delta_\Lambda)\ge 2$, $\Delta_\Lambda$ is connected and simply connected. 
Conditions (3) and (4) can be thought as prescribing formally the dihedral angle at the given codimension two face to be either $\pi/2$ or $\pi/m$ where $m$ is the label of the edge in (4), and going around a codimension two face in the complex gives at least $2\pi$ worth of dihedral angles.

Our main theorem gives a criterion for the contractibility of a complex $\Delta_\Lambda$ as in Definition~\ref{def:complex} in terms of certain $4$-cycles and $6$-cycles in its links. In Gromov's criterion (and other criteria mentioned above), one tests every vertex link. However, here the cycle conditions are imposed only on links of specified types. To explain what this means, let $\sigma\subseteq\Delta_\Lambda$ be a simplex of type $\widehat T$. Its link $\lk(\sigma,\Delta_\Lambda)$ is itself a regular simplicial complex modeled on $\Lambda_{S\setminus T}$, the subdiagram of $\Lambda$ induced by $S\setminus T$. This subdiagram is the \emph{type} of the link.

\begin{figure}[h]
	\centering
	\includegraphics[scale=0.75]{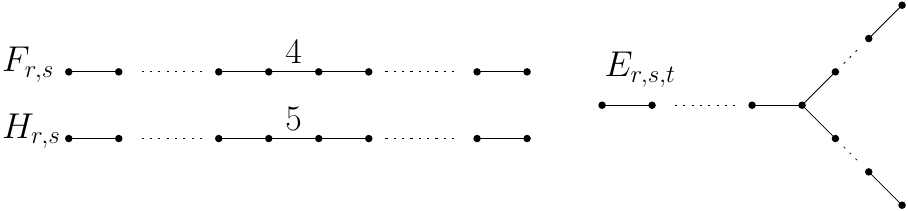}
	\caption{The three families of $EFH$-type diagrams. In $F_{r,s}$
			and $H_{r,s}$, the exceptional edge is labeled $4$ and $5$,
			respectively, and $r,s$ count the edges on either side of it.
			In $E_{r,s,t}$, the parameters are the lengths of the three arms.}
	\label{fig:special}
\end{figure}

\begin{definition}
	\label{def:special}
See Figure~\ref{fig:special}. A Coxeter diagram is of \emph{$EFH$-type} if it is either a path
with one edge labeled $4$ or $5$ and all remaining edges labeled $3$,
or a tripod with all edges labeled $3$. We allow arms of
length zero in the tripod. 
\end{definition}

The $4$-cycle and $6$-cycle conditions in our main theorem concern only links of type $EFH$.
In these links, the test for a square is especially simple. If the types of the vertices of an embedded square alternate between two types (called a \emph{special $4$-cycle}), its four vertices must have a common neighbor (called a center) in the link. For a hexagon, only certain type patterns of vertices are considered, and one asks for a common neighbor of just three alternate vertices (called a quasi-center). We describe these patterns after our discussion of the main theorem, in Definition~\ref{def:crosscenter}.

\begin{mthm*}(Theorem~\ref{thm:main})
Let $\Lambda$ be a connected Coxeter diagram which is not $EFH$-type and has at least three vertices, and let $\Delta_\Lambda$ be a firm regular simplicial complex modeled on $\Lambda$
 satisfying condition C$_5$.
 
Suppose that in each link of $\Delta_\Lambda$ of $EFH$-type, every special $4$-cycle has a center and every cross center $6$-cycle has a quasi-center. Then $\Delta_\Lambda$ is contractible. 
\end{mthm*}

Condition~C$_5$ (Definition~\ref{def:Ck}) is a local compatibility condition on cyclic sequences of
five faces. It holds automatically for buildings and Coxeter complexes, as well as our group theoretic applications.

\smallskip
\noindent
\textbf{Non-positive curvature.}
We also show that up to subdivision, $\Delta_\Lambda$ contains a subcomplex which either admits a CAT$(0)$ metric, or an injective metric, or is the Bestvina complex of a Garside groupoid. In the presence of a group $G$ acting on $\Delta_\Lambda$ preserving vertex types, both the subcomplex and its metric are $G$-invariant. 

The contractibility in the main theorem is established by proving $\Delta_\Lambda$ is homotopy equivalent to this subcomplex, and the contractibility of the subcomplex follows from its nonpositive-curvature-like properties. 
As the geometry used to prove
contractibility of $\Delta_\Lambda$ is carried by a smaller subspace, this leaves great freedom in the geometry of $\Delta_\Lambda$ itself
and allows us to treat natural examples beyond the reach of criteria
that imply nonpositive curvature on the whole complex.

\smallskip
\noindent
\textbf{Shape reduction.}
The \(EFH\) diagrams specify the links on which we impose hypotheses. The theorem uses this information to establish contractibility for complexes modeled on ambient diagrams outside these families. 
So our main theorem is a \emph{shape reduction theorem}. It reduces the question of contractibility and properties related to non-positive curvature for complexes modeled on general Coxeter diagrams to combinatorics of complexes modeled on the families in Figure~\ref{fig:special}. This continues a program of reducing questions about complexes made of general Coxeter shapes to questions about complexes made of successively simpler shapes \cite{huang2023labeled,huangbestvina,hoda2026trees}. 
Such a reduction has a group theoretical meaning; see Section~\ref{subsec:intro group}.

\smallskip
\noindent
\textbf{Comparison with Tits's work on buildings.} 
Our setting in Definition~\ref{def:complex} overlaps with that of Tits's local approach to buildings \cite{tits1981local}. However, one of the main relaxations here concerns condition~(4) of Definition~\ref{def:complex}, where we do not require the link to be a generalized $m$-gon as in \cite[Sec 1.4]{tits1981local}. 
This allows us to treat many natural examples beyond buildings, see Section~\ref{subsec:intro group}.

There is also an interesting coincidence in the choice of link types that must be considered. In \cite[Thm 1]{tits1981local}, to determine whether a geometry admits a covering by a building, it suffices to ask the same question for its links of type $C_3$ or $H_3$. These two diagrams are precisely the rank three members of our $F$ and $H$ families, respectively. Our theorem similarly singles out properties of particular link types, but the underlying mechanism is quite different.

\smallskip
\noindent
\textbf{Cross center 6-cycles.}
Identifying the cross center $6$-cycles is one of the main novelties
of this article. In earlier shape reduction theorems
\cite{huang2023labeled,huangbestvina,hoda2026trees}, the choice of
which $6$-cycles to test was suggested by configurations already
studied in the literature. For the present reduction, determining
which hexagons to test was itself a substantial part of the problem.
What singles them out is the position of their vertex types relative
to the \emph{center} and \emph{tips} of the link diagram.  More precisely, for $F_{r,s}$ and
$H_{r,s}$, the \emph{center} is the midpoint of the exceptional edge,
and the \emph{tips} are the endpoints of the path. For $E_{r,s,t}$,
the \emph{center} is the common endpoint of the three arms, and the
\emph{tips} are their other endpoints, with the tip of an arm of length
zero understood to coincide with the center.
\begin{definition}
	\label{def:crosscenter}
	Let $\Gamma$ be an $EFH$-type diagram.  Let
	$\Gamma_c$ denote the graph obtained by subdividing at its center $c$ when $c$ lies
	in the interior of an edge; otherwise, set $\Gamma_c=\Gamma$. For vertices $u,v$ of $\Gamma_c$,
	write $[u,v]$ for the unique path joining $u$ and $v$ in $\Gamma_c$ and $[u,v)=[u,v]\setminus\{v\}$. Suppose $\Delta_\Gamma$ is modeled on $\Gamma$.
	
	An embedded $6$-cycle in $\Delta^1_\Gamma$ is called a
	\emph{cross center $6$-cycle} if its vertex types, in cyclic order, are $
	\hat s,\hat t_1,\hat s,\hat t_2,\hat s,\hat t_3,$
	where $s,t_3$ are tips of $\Gamma$, $t_1$ and $t_2$ are adjacent
	to the center $c$ in $\Gamma_c$,  and
	\[
	c\in[s,t_i) \qquad \text{for } i=1,2,3.
	\]
	When $\Gamma$ is a path made of edges of length $3$, we require in addition that the center $c$ is interior in $\Gamma$ and $s=c$ in the definition of cross center 6-cycle.
	A \emph{quasi-center} of a cross center $6$-cycle is a common neighbor of
	its three vertices of type $\hat s$.
\end{definition}

\subsection{Group theory applications}
\label{subsec:intro group}
Let $\Lambda$ be a Coxeter diagram with vertex set $S$. Let $G$ be a group generated by a family of subgroups $\{H_s\}_{s\in S}$. For $T\subset S$, let $G_T$ be the subgroup generated by $\{H_s\}_{s\in T}$ (with $G_\emptyset$ being the trivial subgroup). For each pair $s,t$ with $s\neq t$, choose relations \(\mathcal R_{st}\) presenting \(G_{\{s,t\}}\) as a quotient of \(H_s*H_t\).

For each $s\in S$, let $G_{\hat s}=G_{S\setminus\{s\}}$.
The \emph{coset complex} $\Delta_\Lambda$ for $(G,\{H_s\}_{s\in S})$ has vertex set in 1-1 correspondence with the left cosets of $\{G_{\hat s}\}_{s\in S}$. A collection of vertices span a simplex if the corresponding cosets have nonempty common intersection.

\begin{definition}
	\label{def:admissible parabolic system intro}
	We call $(G,\{H_s\}_{s\in S})$ a
	\emph{strongly admissible parabolic system over $\Lambda$} if the following properties hold simultaneously:
	\begin{enumerate}
		\item	 For any $T\subset S$, the natural homomorphism from the following group to $G_T$ is an isomorphism:
		\[
		\left(\underset{s\in T}{*}H_s\right)
		\Big/
		\left\langle\!\left\langle
		\mathcal R_{st}:\,s,t\in T,\ s\ne t
		\right\rangle\!\right\rangle;
		\]
		\item  $H_s$ and $H_t$ commute if $s,t$ are not adjacent in $\Lambda$;
		\item for any edge $e=st$ in $\Lambda$ labeled by $m$, the coset complex for $G_{\{s,t\}}$ is a graph with girth $\ge 2m$; and
		\item For any $U,T_1,T_2,T_3,T_4\subset S$, we have $$G_U\cap (G_{T_1}G_{T_2}G_{T_3}G_{T_4})=G_{U\cap T_1}G_{U\cap T_2}G_{U\cap T_3}G_{U\cap T_4}.$$
	\end{enumerate}
The parabolic system  $(G,\{H_s\}_{s\in S})$ is \emph{firm}, if $H_s$ is nontrivial for each $s$.
\end{definition}

The class of groups satisfying Definition~\ref{def:admissible parabolic system intro} include Artin groups, Coxeter groups, even order Shephard groups, virtual Artin groups \cite{bellingeri2023virtual}, and singular Artin groups \cite{godelle2003singular}, with natural choices of $H_s$ in each case. It is proved that Artin groups and Coxeter groups satisfy Definition~\ref{def:admissible parabolic system intro} in \cite[Thm 2.15]{hoda2026trees}. The remaining three classes are proved to satisfy Definition~\ref{def:admissible parabolic system intro} in \cite{goldman2026}, based on  \cite{gavazzi2026deligne,mateos2026parabolic,goldman20242}.

For $T\subseteq S$, the \emph{standard parabolic subgroup} $G_T=\langle H_s:s\in T\rangle$ is \emph{proper} if $T\subsetneq S$.
It inherits a strongly admissible parabolic system over the
subdiagram $\Lambda'$ induced by $T$, with associated coset
complex $\Delta_{\Lambda'}$.

In this setting, the condition C$_5$ can be dropped.

\begin{thm}[Theorem~\ref{thm:main group}]
	\label{thm:main group intro}
Let $\Lambda$ be a connected Coxeter diagram not of $EFH$-type  with at least three vertices.
	Let $(G,\{H_s\}_{s\in S})$ be a firm strongly admissible parabolic system over $\Lambda$, with its coset complex $\Delta_\Lambda$. 
	Suppose that for any induced subdiagram $\Pi\subset \Lambda$ of type $EFH$, every special $4$-cycle in $\Delta_\Pi$ has a center and every cross center $6$-cycle in $\Delta_\Pi$ has a quasi-center. Then $\Delta_\Lambda$ is contractible. 
\end{thm}

We also obtain a geometric conclusion. Up to subdivision,
$\Delta_\Lambda$ contains a $G$-invariant subcomplex $X$ on which $G$
acts cocompactly with proper parabolic subgroups as face
stabilizers. Moreover, $X$ admits either a $G$-invariant CAT$(0)$ metric,
a $G$-invariant injective metric, or is the Bestvina complex of a
Garside groupoid.

Applying this geometric conclusion recursively to the face stabilizers,
we obtain a hierarchy of cocompact isometric actions on spaces exhibiting
one of the three forms of nonpositive curvature described above.
The hierarchy starts with $G$ and terminates in parabolic subgroups
whose diagrams are of type $EFH$. Such a \emph{nonpositive curvature
	hierarchy} is of independent interest and provides a framework for
studying other properties of $G$ inductively. 

\smallskip

An \emph{extended Coxeter diagram} is a Coxeter diagram with each vertex labeled by an element in $\{2,3,4,\ldots\}\cup \{\infty\}$ such that any two adjacent vertices connected by an odd edge in the diagram share the same vertex label. We use $A_\Lambda$ and $W_\Lambda$ to denote the Artin group and Coxeter group associated with $\Lambda$, ignoring the vertex labels. Let $\mathfrak{S}_\Lambda$ be the associated \emph{Shephard group}, which is the quotient
$
\mathfrak{S}_\Lambda=A_\Lambda/\langle\!\langle s_i^{p_i}\rangle\!\rangle_{i\in I}
$
where $\{s_i\}_{i\in I}$ denotes the collection of vertices of $\Lambda$ whose label $p_i$ is finite. A Shephard group is of \emph{even order} if all finite $p_i$ are even.
An extended Coxeter diagram $\Lambda$ is of type $EFH$ if it is of type $EFH$ after forgetting the labels of its vertices.

\begin{thm}[Theorem~\ref{thm:s}]
	\label{thm:s intro}
	Suppose $\Lambda$ is a connected extended Coxeter diagram diagram with at lease three vertices such that $\Lambda$ is not of EFH-type.
	Suppose $\Sh_\Lambda$ is an even order Shephard group, with its coset complex $\Delta_\Lambda$. 
	Suppose that for each induced subdiagram $\Lambda'\subset\Lambda$ of type EFH, every special $4$-cycle in $\Delta_{\Lambda'}$ has a center and every cross center $6$-cycle in $\Delta_{\Lambda'} $ has a quasi-center. Then $\Delta_\Lambda$ is contractible and $\Sh_\Lambda$ admits a nonpostive curvature hierarchy as above.
\end{thm}

At last we restrict to Artin groups. The relevant coset complex is called the \emph{Artin complex}, and using the relationship between contractibility of Artin complexes and the $K(\pi,1)$-conjecture for Artin groups \cite{godelle2012k}, we obtain the following reduction theorem for the $K(\pi,1)$-conjecture from general Artin groups to properties of Artin groups of type $EFH$.
\begin{thm}(Theorem~\ref{thm:reduction})
	\label{thm:reduction intro}
	Let $\Lambda$ be a Coxeter diagram. Suppose that,
	for every induced $EFH$-type subdiagram $\Pi\subset\Lambda$,
	\begin{enumerate}
		\item the Artin group $A_\Pi$ satisfies the $K(\pi,1)$-conjecture;
		\item every special $4$-cycle in $\Delta_\Pi$ has a center;
		\item every cross center $6$-cycle in $\Delta_\Pi$ has a quasi-center.
	\end{enumerate}
	Then the Artin group $A_\Lambda$ satisfies the $K(\pi,1)$-conjecture and admits a nonpositive curvature hierarchy as above.
\end{thm}

Two  companion articles extend and complement the results of this paper.
The first establishes the following generalization of
Theorem~\ref{thm:reduction intro} to even order Shephard groups,
with Theorem~\ref{thm:s intro} as a key ingredient.

\begin{thm}(\cite{goldman20262})
	\label{thm:reduction shephard}
Let $\Lambda$ be an extended even order Coxeter diagram. Suppose that,
	for every induced $EFH$-type subdiagram $\Pi\subset\Lambda$,
	\begin{enumerate}
		\item the Shephard group $\mathfrak{S}_\Pi$ satisfies the $K(\pi,1)$-conjecture;
		\item every special $4$-cycle in $\Delta_\Pi$ has a center;
		\item every cross center $6$-cycle in $\Delta_\Pi$ has a quasi-center.
	\end{enumerate}
	Then the Shephard group $\mathfrak{S}_\Lambda$ satisfies the $K(\pi,1)$-conjecture.
\end{thm}

The second companion article \cite{etendard}  verifies the $4$-cycle and $6$-cycle
conditions for many Artin and Shephard groups. Combined with the two
reduction theorems above, these results yield unconditional proofs of
the $K(\pi,1)$-conjecture for several families of Artin and Shephard
groups.

\begin{remark}
The $K(\pi,1)$-conjecture has already been
established for several important classes of Artin groups,
including those of spherical, FC, and affine type, and
3-dim Artin groups
\cite{Deligne,CharneyDavis,charney2004deligne,callegaro2010k,
	paolini2021proof,juhasz2023class,goldman2022k,haettel2023new,
	huang2023labeled,huang2024,goldman2025deligne,huang2025353,
	hoda2026trees}. 
    Theorem~\ref{thm:reduction intro} provides
a strategy for settling the conjecture in full generality
by focusing on three specific families of Artin groups. 

On October 6, 2026, OpenAI released a preprint \cite{OAI26}
announcing a proof of the $K(\pi,1)$-conjecture for all Artin
groups using methods from geometric representation theory,
thus claiming to establish the conclusion of
Theorem~\ref{thm:reduction intro} unconditionally.

The geometric conclusions of our work go considerably beyond
asphericity. The $4$-cycle and $6$-cycle hypotheses of
Theorem~\ref{thm:reduction intro} alone suffice to establish
the non-positive curvature hierarchy described above, which
we believe is of independent interest and provides a framework
for studying other important properties of Artin groups. Moreover, our
shape reduction theorem applies to a much broader class of
groups, including even order Shephard groups, as well as to
typed simplicial complexes without any group action.
\end{remark}
 
\subsection{Discussion of proof}
We will now discuss the proof of the Main Theorem. To motivate our
argument, we begin with a natural approach which turns out to fail.

We first recall the two previous shape reduction theorems, from general
connected diagrams to trees \cite{huangbestvina}, and from trees
to $EFH$-type diagrams \cite{hoda2026trees}. Let $\Lambda$ be a
connected Coxeter diagram not of $EFH$-type with at least
three vertices, and let $\Delta_\Lambda$ be a firm regular
simplicial complex modeled on $\Lambda$ satisfying condition C$_5$.
By \cite{hoda2026trees}, when $\Lambda$ is a tree, the
contractibility of $\Delta_\Lambda$ follows from certain conditions
on $4$-cycles and $6$-cycles in links of type $EFH$. The $4$-cycle
condition in \cite{hoda2026trees} is the same as ours,
while the $6$-cycle condition is weaker than ours. We will
not need the precise formulation of the latter for the present
discussion. Thus the Main Theorem
is already known when $\Lambda$ is a tree. Now assume
$\Lambda$ contains a cycle.

By \cite{huangbestvina}, to establish the contractibility of
$\Delta_\Lambda$, it suffices to show that in every link of tree
type, each special $4$-cycle has a center. Thus we are led back
to the case of trees, but with a different question. When
$\Lambda$ is a tree, instead of asking whether $\Delta_\Lambda$
is contractible, we ask whether every special $4$-cycle in
$\Delta_\Lambda$ has a center.

One might hope that under the assumptions of
\cite{hoda2026trees}, one could establish this $4$-cycle condition
in addition to contractibility, in which case the two shape
reduction theorems could be combined directly. However, this
turns out to be false. A counterexample already arises when
$\Lambda$ is a path with successive edge labels $3,4,3,4,3$. 

Thus we search for a new $6$-cycle condition on links
of type $EFH$ that is strong enough to guarantee the $4$-cycle
condition for complexes modeled on trees, yet
weak enough to be reasonable for applications. It should hold for classical complexes of type $EFH$, like Coxeter complexes and buildings, and there should be no
obvious obstruction to its holding for more complicated complexes of type $EFH$, like Artin and Shephard complexes.

\begin{figure}[h]
	\centering
	\includegraphics[width=\textwidth]{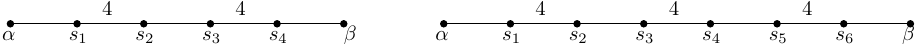}
	\caption{The diagram $\Lambda$.}
	\label{fig:34343}
\end{figure}

\smallskip
\noindent
\textbf{From a $4$-cycle to four convex subcomplexes.} 
We illustrate the argument for the diagram $\Lambda$ in
Figure~\ref{fig:34343} left (unlabeled edges implicitly have label $3$).
Let $\Delta_\Lambda$ be a firm regular simplicial complex modeled
on $\Lambda$. We focus on a particular special $4$-cycle
$\omega=x_1x_2x_3x_4$ of type
$\hat\alpha\hat\beta\hat\alpha\hat\beta$ in $\Delta_\Lambda$.
Our first step is to translate the problem of finding a center
for $\omega$ into a question about the intersection pattern of
four convex subcomplexes in a non-positively curved space. 

Recall that a geodesic metric space is \emph{injective} if each collection of  pairwise intersecting closed metric balls have nonempty common intersection. For example, $\mathbb R^n$ with the $\ell^\infty$ metric is an injective metric space. One can view injective metric spaces as nonlinear generalizations of $\ell^\infty$-spaces, just like CAT$(0)$ spaces are nonlinear generalizations of Hilbert spaces. 

Let $\Pi$ be the full subdiagram of $\Lambda$ spanned by
$s_1,s_2,s_3,s_4$. Then $\Pi$ is an affine Coxeter diagram of
type $\widetilde C_3$. Let $Y$ be the full subcomplex of
$\Delta_\Lambda$ spanned by vertices of type $\hat s_i$ with
$1\le i\le 4$. Then $Y$ is a complex modeled on $\Pi$.
Motivated by the shape of the fundamental domain of the action
of the Coxeter group of type $\widetilde C_3$ on $\mathbb R^3$,
we metrize each maximal simplex of $Y$ as the convex hull of
$$
(0,0,0),\quad (1,0,0),\quad (1,1,0),\quad (1,1,1)
$$
in $\mathbb R^3$ with the $\ell^\infty$-metric, where the four
vertices have types $\hat s_1,\hat s_2,\hat s_3,\hat s_4$,
respectively. 
Thus, as in
\cite{hoda2026trees}, we can apply Haettel's work
\cite{haettel2021lattices,haettel2022link} to conclude that $Y$
is an injective metric space, provided that certain $4$-cycle
and $6$-cycle conditions hold in the vertex links of $Y$.
 
 The convex hull in the previous paragraph is called an \emph{orthoscheme}, and the space
$Y$ is also called an \emph{injective orthoscheme complex}. 

Although all four vertices of $\omega=x_1x_2x_3x_4$ lie outside
$Y$, we can study $\omega$ through the way their links intersect
$Y$. For $1\le i\le 4$, let $X_i$ be the full subcomplex of $Y$
spanned by vertices adjacent to $x_i$ in $\Delta_\Lambda$.
 \cite{hoda2026trees} introduced a notion of combinatorial
convexity for subcomplexes of injective orthoscheme complexes
and showed that each $X_i$ is convex in this sense.

Extending each edge $x_ix_{i+1}$ to a maximal simplex of
$\Delta_\Lambda$, we see that $X_i\cap X_{i+1}$ contains a
maximal simplex of $Y$, where indices are taken modulo $4$.
We are thus led to the geometric problem of understanding the
relative positions of four convex subcomplexes of an injective
orthoscheme complex which intersect cyclically. We emphasize
that everything up to this point holds under the weaker
hypotheses of \cite{hoda2026trees}, and hence applies to the
counterexample mentioned earlier.

\smallskip
\noindent
\textbf{Identifying a key missing property.}
Our first observation is that $\omega$ has a center if and only
if two opposite subcomplexes intersect, i.e.,
\begin{equation}
	\tag{$*$}
	X_1\cap X_3\neq\emptyset
	\qquad\text{or}\qquad
	X_2\cap X_4\neq\emptyset.
\end{equation}
Combinatorial convexity and cyclic intersection alone do not
guarantee $(*)$.

In the classical case when $\Delta_\Lambda$ is a Coxeter complex
or, more generally, a building, $\omega$ does have a center,
as can be seen by simpler alternative arguments. This suggests the
following question. Are there natural additional geometric
properties of the subcomplexes $X_i$ in these classical examples
which guarantee $(*)$, and which we can hope to recover in our
more general setting?

To investigate this question, we consider a minimal quadrilateral
spanned by the four convex subcomplexes. Let $d$ be the path metric
on the $1$-skeleton of $Y$ with unit edge lengths. A vertex of $Y$
is \emph{extremal} if it has type $\hat s_1$ or $\hat s_4$.
Let $\Theta$ be the set of quadruples $(u_1,u_2,u_3,u_4)$ of
extremal vertices with $u_i\in X_i\cap X_{i+1}$ for each
$i\in\mathbb Z/4\mathbb Z$. Choose a quadruple in $\Theta$
minimizing the perimeter
$$
d(u_1,u_2)+d(u_2,u_3)+d(u_3,u_4)+d(u_4,u_1).
$$
A preferred geodesic
between any two extremal vertices was constructed in \cite{hoda2026trees}, called a \emph{normal form
	path}, and it was shown that each $X_i$ is \emph{normal form convex},
meaning that any normal form path with endpoints in $X_i$ stays
in $X_i$. Joining each $u_i$ to $u_{i+1}$ by a normal form path
gives what we call a \emph{minimal quadrilateral}. By convexity,
the side from $u_i$ to $u_{i+1}$ lies in $X_{i+1}$. If $(*)$
holds, we expect such a minimal quadrilateral to be degenerate.

\begin{wrapfigure}{r}{0.45\textwidth}
	\vspace{-2pt}
	\begin{minipage}{\linewidth}
		\centering
		\includegraphics[width=0.95\linewidth]{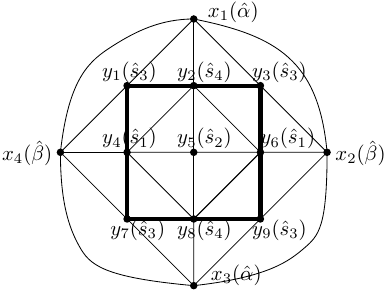}
		\caption{A minimal quadrilateral.}
		\label{fig:toy}
	\end{minipage}
\end{wrapfigure}

\smallskip
\noindent
\textbf{A toy example and 24-cell geometry.}
Consider the example of a nondegenerate minimal
quadrilateral shown in bold in Figure~\ref{fig:toy}.
Its top, right, bottom and left sides lie in
$X_1,X_2,X_3,X_4$, respectively. The diagram enclosed by
the quadrilateral consists of eight triangles and lies in $Y$. We give a name to each vertex ($x_i$ or $y_i$), along with its type in parentheses beside it. Let $\Pi$ be the full subdiagram of $\Lambda$ spanned by vertices in $\Lambda\setminus\{\beta,s_4\}$. Then it is of type $F_4=F_{1,1}$ from Definition~\ref{def:special}.
Let $\Delta_1$ be the full subcomplex of $\lk(y_2,\Delta_\Lambda)$ spanned by vertices with types in $\Pi$. Then $\Delta_1$ is a join factor of $\lk(y_2,\Delta_\Lambda)$, $\Delta_1$ is a simplicial complex modeled on $\Pi$, and the 6-cycle $y_1x_1y_3y_6y_5y_4$ around $y_2$ in Figure~\ref{fig:toy} is a cross center 6-cycle in $\Delta_1$. Similarly, the 6-cycles around $y_4,y_8,y_6$ in Figure~\ref{fig:toy} are all cross center 6-cycles in a simplicial complex modeled on a diagram of type $F_4$. 

When $\Delta_\Lambda$ is a Coxeter complex, $\Delta_1$ is the
Coxeter complex of type $F_4$, which is the barycentric subdivision
of the boundary of the $24$-cell. It is not hard to see from the
geometry of the $24$-cell that the cross center $6$-cycle
$y_1x_1y_3y_6y_5y_4$ has a quasi-center. The same holds for the
other $6$-cycles around $y_4,y_6,y_8$. Using these quasi-centers,
one can show that either the quadrilateral is degenerate, in which
case $(*)$ holds, or its perimeter can be shortened, contradicting
minimality. We omit the combinatorial argument here.

This example suggests an answer to our earlier question. When $\Delta_\Lambda$ is not necessarily a Coxeter complex, we can
require cross center $6$-cycles in $\Delta_1$ to have quasi-centers. This gives us additional control over the geometry of the $X_i$ beyond what combinatorial convexity
alone provides, and allows us to deduce $(*)$.

\smallskip
\noindent
\textbf{Propagating the $6$-cycle condition.} We now consider a slightly more complicated example diagram. Let $\Gamma$
be the diagram on the right in Figure~\ref{fig:34343}. This time,
let $Y'$ be the full subcomplex of $\Delta_\Gamma$ spanned by
vertices of type $\hat s_i$ with $1\le i\le 6$. Its maximal
simplices are metrized as unit orthoschemes in $\mathbb R^5$
with the $\ell^\infty$-metric, and $Y'$ is again injective.
Let $\omega$ be a special $4$-cycle of the same type as before.
We wish to repeat the previous argument to find a center for
$\omega$. This leads us to consider the link of a vertex $y'$ of
type $\hat s_6$. This link has a join
factor $\Delta'_1$ modeled on the full subdiagram
$\Pi=\Gamma\setminus\{s_6,\beta\}$.
Note that $\Pi$ is precisely the diagram $\Lambda$ in the previous
example. Thus, to complete the argument for $\Delta_\Gamma$, we
need to understand additional $6$-cycles in $\Delta_\Lambda$.
One such example, using the vertex labels of $\Lambda$, is a
$6$-cycle $z_1z_2z_3z_4z_5z_6$ of type
$\hat\beta\hat s_1\hat\beta\hat s_1\hat\beta\hat\alpha$. In particular, $\Pi$ is no longer of type $EFH$, so the main
theorem imposes no $6$-cycle condition directly on $\Delta_1$.

Let $Y\subseteq\Delta_\Lambda$ be as in the first example.
Note that $z_1,z_3,z_5,z_6$ lie outside $Y$. For
$i\in\{1,3,5,6\}$, let $Z_i$ be the full subcomplex of $Y$
spanned by vertices adjacent to $z_i$. We are again led to four
cyclically intersecting convex subcomplexes of $Y$, although the
intersections of consecutive subcomplexes may look different
from before. Fortunately, the additional geometric properties
identified in the first example still allow us to deduce that
either $
Z_1\cap Z_5\neq\emptyset$ or $
Z_3\cap Z_6\neq\emptyset$.
Moreover, either alternative suffices to
produce a quasi-center for the $6$-cycle.

As the passage from $\Lambda$ to $\Gamma$ illustrates,
proving the $4$-cycle condition for complexes modeled on a given
diagram (e.g., $\Gamma$) may require us to understand certain $6$-cycles in
complexes modeled on a simpler diagram (e.g., $\Lambda$). The desired property of
these $6$-cycles can in turn be reduced to a corresponding
property of $6$-cycles in complexes modeled on still simpler
diagrams (e.g., $F_4$). This suggests an inductive scheme in which we propagate
the $4$-cycle and $6$-cycle conditions simultaneously from
complexes with simpler Coxeter shapes to those with more
complicated ones.

So far, we have only identified the appropriate $6$-cycle
condition for diagrams of type $EFH$. To carry out the induction,
we need to do so for arbitrary tree diagrams. We package these
$6$-cycle conditions, together with the weaker $6$-cycle
conditions from \cite{hoda2026trees}, into a single condition
called the \emph{\'etendard condition}. The most technical part
of the proof is to show that the \'etendard condition itself
propagates from simpler diagrams to more complicated ones,
through an analysis of the geometry of minimal quadrilaterals
associated with the four convex subcomplexes.

\subsection{Organization of the article.}
In Section~\ref{sec:prelim}, we collect some preliminaries on
simplicial complexes of type $S$ modeled on a diagram $\Lambda$.
In Section~\ref{sec:nf}, we recall the geometry of $\wtC$-like
complexes, a special class of injective orthoscheme complexes.
In particular, we review combinatorial convexity, normal form
paths and the Bestvina inequality from \cite{hoda2026trees}.
In Section~\ref{sec:bd}, we recall the weaker $6$-cycle condition
from \cite{hoda2026trees} and prove a key result on its propagation.
In Section~\ref{sec:etendard}, we introduce the \'etendard
condition and establish its basic properties.

Sections~\ref{sec:corner} and~\ref{sec:convex} form the core of
this article, where we study the relative positions of four
cyclically intersecting convex subcomplexes. In
Section~\ref{sec:corner}, we study the geometry near each
corner of a minimal quadrilateral, where two consecutive convex
subcomplexes meet. In Section~\ref{sec:convex}, we use this
local information to analyze the quadrilateral as a whole.
This allows us to show in
Section~\ref{sec:diagram reduction} how the \'etendard condition
propagates from complexes with simpler Coxeter shapes to those
with more complicated ones. Finally, in Section~\ref{sec:induction},
we prove the main theorems by induction.
\subsection{Acknowledgments}
We thank Piotr Przytycki for very inspiring  long discussions on the geometry of the 24-cell and the Coxeter complexes of type $F_4$ and $\widetilde F_4$, leading us to one of the key ingredients in this article. We also thank Nima Hoda and Piotr Przytycki for helpful conversations on Helly graphs, bi-Helly graphs and injective orthoscheme complexes.

K.G. is partially supported by NSF grant DMS-2402105. J.H. is partially supported by a Sloan fellowship and NSF grant DMS-2305411.

\subsection*{AI disclosure}
No AI tools were used for any part of this work.

\section{Typed simplicial complexes}
\label{sec:prelim}

\subsection{Typed simplicial complexes}
Let $S=\{s_1,\ldots,s_n\}$. A simplicial complex $\Delta_S$ is of
\emph{type $S$} if it is finite dimensional, flag and admits a type
function $\type\colon \Delta^0_S\to\{\hat s_1,\ldots,\hat s_n\}$
whose restriction to the vertex set of each maximal simplex is a bijection. For $S'\subset S$, we define the \emph{$(S,S')$ relative subcomplex} $\Delta_{S,S'}$ be the full subcomplex of $\Delta_S$ spanned by vertices of type $\hat s$ with $s\in S'$.

If the type of the vertices of a simplex $\sigma$ of $\Delta_S$ are $\{\hat s:s\in T\}$, then the \emph{type} of $\sigma$ is defined to be $\widehat{T}$. For a simplex $\sigma$ of type $\widehat{T}$, we define $\Delta^\sigma_{S\setminus T}$ to be $\lk(\sigma,\Delta_{S})$, which is a simplicial complex of type $S\setminus T$. For any $R\subseteq S\setminus T$, let $\Delta^\sigma_{S\setminus T,R}$ be the full subcomplex of $\Delta^\sigma_{S\setminus T}$ spanned by vertices of type $\hat s$ with $s\in R$. Then for any $T\subseteq S'\subseteq S$, $\Delta^\sigma_{S\setminus T,S'\setminus T}=\lk(\sigma,\Delta_{S,S'})$. 

\begin{remark}
	\label{rmk:notation}
	If $\sigma$ is type $\widehat{T}$, then for $R\subseteq S\setminus T$, we may also use use the notation $\Delta^\sigma_R$ for $\Delta^\sigma_{S\setminus T,R}$, as this complex is completely determined by $\sigma$ and $R$.
	If $R_1\subseteq R_2\subseteq S\setminus T$, then $\Delta^\sigma_{R_1}\subseteq \Delta^\sigma_{R_2}$. So $\Delta^\sigma_{R_1}$ can also be viewed as a relative subcomplex inside $\Delta^\sigma_{R_2}$ (which is a simplicial complex of type $R_2$). Thus we will also use the notation $\Delta^\sigma_{R_2,R_1}$ to denote $\Delta^\sigma_{S\setminus T, R_1}=\Delta^\sigma_{R_1}$. The differing notation will give the same complex, but puts different emphasis on the ambient complex where this complex sits as a relative subcomplex.
\end{remark}

\begin{definition}
	\label{def:regular}
	A complex $\Delta_S$ of type $S$ is \emph{regular} if
	\begin{enumerate}
		\item for any simplex $\sigma$ of codimension $\ge 2$ in $\Delta_S$, $\lk(\sigma,\Delta_S)$ is connected; and
		\item for any simplex $\sigma$ of codimension $\ge 3$ in $\Delta_S$, $\lk(\sigma,\Delta_S)$ is simply connected.
	\end{enumerate} 
\end{definition}

In particular, we do not exclude the possibility that $\sigma=\varnothing$ (adopting the convention that this cell has codimension $|S|+1$). In this case, the link is $\Delta_S$.

\begin{lem}\textup{(\cite[Lem 10.2]{huangbestvina})}
	\label{lem:scgeneral}
	Suppose $\Delta_S$ is regular. Then for any $S'\subseteq S$, $\Delta_{S,S'}$ is a regular simplicial complex of type $S'$. In particular, $\Delta_{S,S'}$ is connected if $|S'|\ge 2$ and $\Delta_{S,S'}$ is simply connected if $|S'|\ge 3$.
\end{lem}

Let $\Delta'_S$ be the barycentric subdivision of $\Delta_S$. The \emph{type} of a vertex of $\Delta'_S$ is defined to be the type of the face of $\Delta_S$ containing this vertex as barycenter. For points $x,y\in \Delta_S$ or $\Delta'_S$, we write $x\sim y$ if they are contained in the same simplex of $\Delta_S$ or $\Delta'_S$, respectively. A \emph{generalized $k$-cycle in $\Delta_S$} is a sequence of vertices $\{x_i\}_{i\in \mathbb Z/k\mathbb Z}$ of the subdivision $\Delta_S'$ such that $x_i\sim x_{i+1}$ for each $i\in \mathbb Z/k\mathbb Z$. A \emph{generalized path (of length $k$)} $\{x_i\}_{i=0}^k$ is a sequence of vertices in $\Delta'_S$ with $x_i\sim x_{i+1}$ for $1\le i\le k-1$.

The following is a certain notion of convexity in terms of generalized paths.

\begin{definition}
	\label{def:Ck}
	The complex $\Delta_S$ satisfies \emph{property \ck} if for any generalized $k$-cycle $\{x_i\}_{i\in \mathbb Z/k\mathbb Z}$ in $\Delta'_S$, we can replace the generalized path $x_2x_3\cdots x_k$ by another generalized path $x'_2x'_3\cdots x'_k$ satisfying
    \begin{enumerate}
        \item $x_2' = x_2$ and $x_k' = x_k$;
        \item $x_i'$ has the same type as $x_i$ for $2 \leq i \leq k$; and
        \item $x_1\sim x'_i$ for $2\le i\le k$
    \end{enumerate}
\end{definition}

Note that property \ck{} implies property C$_\ell$ for $\ell\le k$.

\begin{lem}(\cite[Lem 2.5]{hoda2026trees})
	\label{lem:C_k link inherit}
	If $\Delta_S$ satisfies property \ck, then for any simplex $\sigma$ of type $\widehat{T}$, $\Delta^\sigma_{S\setminus T}$ also satisfies property \ck. 
\end{lem}

A \emph{diagram} is a finite simplicial graph. Let $\Lambda$ be a diagram with vertex set $S$ and edge set $E$. We say $\Lambda$ is  \emph{doubly marked} if we have two distinguished set of edges of $\Lambda$, denoted $E_m$ and $E_h$, with $E_h\subseteq E_m \subseteq E$. An edge $e$ of $\Lambda$ is \emph{plain} if $e\notin E_m$, \emph{marked} if $e\in E_m$, \emph{singly marked} or \emph{low} if $e \in E_m \setminus E_h$, and \emph{doubly marked} or \emph{high} if $e \in E_h$. Each induced subgraph $\Lambda'$ of a doubly marked diagram $\Lambda$ has an induced doubly marked structure.

If $\Lambda$ is a doubly marked diagram with vertex set $S$ and $\Delta_S$ is a simplicial complex of type $S$, we may write $\Delta_\Lambda$ for $\Delta_S$. Similarly, if $S' \subseteq S$ and $\Lambda'\subseteq \Lambda$ is the subdiagram induced on $S'$, we may write $\Delta_{\Lambda,\Lambda'}$ to denote $\Delta_{S,S'}$.
We may also mix notation and write $\Delta_{S,\Lambda'}$ or $\Delta_{\Lambda,S'}$ for this complex. A similar convention will be used for links of simplices.

\begin{definition}
	\label{def:model}
	Let $\Lambda$ be a diagram with vertex set $S$. A simplicial complex $\Delta_S$ of type $S$ is \emph{modeled on $\Lambda$} if
	for any simplex $\sigma$ of type $\widehat{T}$ in $\Delta_S$, we have a join decomposition 
	\begin{equation}
		\label{eq:join}
		\Delta^\sigma_{S\setminus T}=\Delta^\sigma_{S\setminus T,\Pi_1}*\Delta^\sigma_{S\setminus T,\Pi_2}*\cdots*\Delta^\sigma_{S\setminus T,\Pi_k}
	\end{equation}
	where $\Pi_1,\Pi_2,\ldots,\Pi_k$ are connected components of the subdiagram of $\Lambda$ induced by the vertices $S\setminus T$.
	If $\Lambda$ is a doubly marked diagram, then we require in addition that
	\begin{enumerate}
		\item for any codimension 2 simplex $\sigma$ of type $\widehat{T}$ such that $S\setminus T$ spans an edge in $E_m$, $\Delta^\sigma_{S\setminus T}$ is a graph with girth $\ge 8$;
		\item for any codimension 2 simplex $\sigma$ of type $\widehat{T}$ such that $S\setminus T$ spans an edge in $E_h$, $\Delta^\sigma_{S\setminus T}$ is a graph with girth $\ge 12$.
	\end{enumerate}
\end{definition}

Often, we will write ``$\Delta_\Lambda$ is a simplicial complex modeled on $\Lambda$'' to mean $S$ is the vertex set of $\Lambda$ and $\Delta_\Lambda = \Delta_S$ is a simplicial complex of type $S$ modeled on $\Lambda$.

For \emph{regular} simplicial complexes of type $S$, the join decomposition \eqref{eq:join} can be replaced by a seemingly weaker condition on codimension 2 links.

\begin{lem}
\label{lem:bipartite to join}
Let $\Lambda$ be a diagram with vertex set $S$. Let $\Delta_S$ be a simplicial complex of type $S$ such that the link of each simplex of codimension $\ge 2$ is connected.
Suppose that for any codimension 2 simplex $\sigma$ of type $\widehat{T}$, if $S\setminus T$ consists of two nonadjacent vertices of $\Lambda$, then $\Delta^\sigma_{S\setminus T}$ is a complete bipartite graph.
Then for any simplex $\sigma$ of type $\widehat{T}$ in $\Delta_S$, we have the join decomposition of \eqref{eq:join}.
\end{lem}

\begin{proof}
	We induct on the codimension of $\sigma$ in
	$\Delta_S$. Suppose $\sigma$ is of type $\widehat{T}$ and $\Lambda_{S\setminus T}$ is the subdiagram induced on $S\setminus T$. The case of codimension at most $1$ is trivial, and the case of codimension $2$ follows from the assumptions of the lemma.
	
	Suppose $\sigma$ is of type $\widehat{T}$ and has
	codimension $k\ge 3$.
	Let $\Lambda_{S\setminus T}=\Lambda_1\sqcup\Lambda_2$,
	where each $\Lambda_i$ is a nonempty union of
	connected components of $\Lambda_{S\setminus T}$.
	By the flag property, it suffices to show that
	each vertex $v\in\Delta^\sigma_{\Lambda_1}$
	is adjacent to each vertex
	$w\in\Delta^\sigma_{\Lambda_2}$.
	As $k\ge 3$, we may assume without loss of
	generality that $\Lambda_1$ has at least two
	vertices.
	
	Note that by induction, if two vertices in $\lk(x, \Delta_{S \setminus T}^\sigma)$ (for some vertex $x$ of $\Delta_{S \setminus T}^\sigma$) belong to
	different $\Delta^\sigma_{\Lambda_i}$, then they
	are adjacent.
    
	As $\Delta^\sigma_{S\setminus T}$ is connected,
	there is an edge path
	$\omega=v_0v_1\ldots v_n$ from $v=v_0$ to $w=v_n$ in this complex.
	We choose $\omega$ to minimize the number of
	indices $j$ such that
	$v_j\in\Delta^\sigma_{\Lambda_2}$ and, subject
	to this restriction, to minimize its length. We will show that $n=1$.
    
	Let $i$ be the smallest index such that $v_i\in\Delta^\sigma_{\Lambda_2}$. We claim that $i=n$. Suppose to the contrary that $i < n$.
    
    If $v_{i+1}\in\Delta^\sigma_{\Lambda_2}$, then by the preceding observation, $v_{i-1}$ and
	$v_{i+1}$ are adjacent. Replacing
	$v_{i-1}v_iv_{i+1}$ by $v_{i-1}v_{i+1}$
	contradicts our choice of $\omega$.
	
	Now suppose $v_{i+1}\in\Delta^\sigma_{\Lambda_1}$.
	Extend the simplex $\sigma*\{v_i\}$ to a simplex $\sigma'$
	of type $\widehat{T}'$ of $\Delta_S$ such that the subdiagram of $\Lambda$
	induced by $S\setminus T'$ is exactly $\Lambda_1$.
	By the preceding observation, both $v_{i-1}$
	and $v_{i+1}$ are adjacent to every vertex of
	$\sigma'$. Thus by the flag property, they belong
	to $\Delta^{\sigma'}_{\Lambda_1}$.
	As $\Lambda_1$ has at least two vertices,
	$\Delta^{\sigma'}_{\Lambda_1}$ is connected.
	Replacing $v_{i-1}v_iv_{i+1}$ by an edge path
	in $\Delta^{\sigma'}_{\Lambda_1}$ again
	contradicts our choice of $\omega$.
	This proves the claim.
	
	If $n\ge 2$, then $v_{n-2}$ and $v_n$ are
	adjacent by the preceding observation.
	Replacing $v_{n-2}v_{n-1}v_n$ by $v_{n-2}v_n$
	contradicts the minimality of the length of
	$\omega$. Hence $n=1$.
\end{proof}

\begin{cor}
Suppose $\Lambda$ is a diagram with vertex set $S$. Suppose $\Delta_S$ is a regular simplicial complex of type $S$ such that $\Delta^\sigma_{S\setminus T}$ is a complete bipartite graph for each codimension 2 simplex $\sigma$ of type $\widehat{T}$ such that $S\setminus T$ consists of two nonadjacent vertices in $\Lambda$. Then $\Delta_S$ is modeled on $\Lambda$.
\end{cor}

The following two lemmas are a direct consequence of \eqref{eq:join}.

\begin{lem}
	\label{lem:transitive}
	Let $\Delta_\Lambda$ be a simplicial complex modeled on a diagram $\Lambda$. Let $x_1,x_2,x_3$ be vertices of $\Delta'_\Lambda$ of types
	$\hat S_1,\hat S_2,\hat S_3$, respectively. Suppose that for any
	$s\in S_1\setminus S_2$ and $t\in S_3\setminus S_2$, the vertices $s$ and $t$
	lie in different connected components of $\Lambda\setminus S_2$.
	If $x_1\sim x_2$ and $x_2\sim x_3$, then $x_1\sim x_3$.
\end{lem}

\begin{lem}
	\label{lem:link}
	Let $\Delta_\Lambda$ be a simplicial complex modeled on a diagram $\Lambda$. Let $\Lambda'\subseteq \Lambda$ be an induced subdiagram.  Let $v\in \Delta_{\Lambda,\Lambda'}$ be a vertex of type $\hat s$ with $s$ a vertex of $\Lambda'$. Let $\Lambda_s$ and $\Lambda'_s$ be the induced subgraph of $\Lambda$ and $\Lambda'$, respectively, spanned by all the vertices distinct from $s$. Let $I_s$ be the union of the connected components of $\Lambda_s$ which contain at least one component of $\Lambda'_s$. Then $\Lambda'_s\subseteq I_s$ and  $\lk(v,\Delta_{\Lambda,\Lambda'})=\Delta^v_{I_s,\Lambda'_s}$ (see Remark~\ref{rmk:notation} for clarification of notation). More generally, links of faces are given by the same formula with the face as superscript in place of the vertex $v$.
\end{lem}

\begin{definition}
	\label{def:nondeg}
    We say a simplicial complex $\Delta_S$ of type $S$ is \emph{firm} if each codimension 1 face is contained in at least two top dimensional simplices.
\end{definition}

We record a result on homotopy types of $\Delta_S$.

\begin{lem} \textup{(\cite[Lem 10.5]{huangbestvina})}
	\label{lem:dr}
	Let $\Delta_S$ be a simplicial complex of type $S$.
	Let $T$ be a subset of $S$. Suppose for every simplex $\sigma$ in $\Delta_{S}$ of type $\widehat R$ with $\varnothing \not= R\subseteq T$ that $\Delta^\sigma_{S\setminus R}$ is contractible. Then $\Delta_S$ deformation retracts onto $\Delta_{S,S\setminus T}$.
\end{lem}

\subsection{A group theoretical setting}
Let $\Lambda$ be a finite diagram with vertex set $S$. Let $G$ be a group generated by a family of subgroups $\{H_s\}_{s\in S}$. For $T\subseteq S$, let $G_T$ be the subgroup generated by $\{H_s\}_{s\in T}$ (with $G_\varnothing$ being the trivial subgroup). For each pair $s,t$ with $s\neq t$, choose relations \(\mathcal R_{st}\) presenting \(G_{\{s,t\}}\) as a quotient of \(H_s*H_t\).
For each $s\in S$, let $G_{\hat s}=G_{S\setminus\{s\}}$.
We define the \emph{coset complex} $\Delta_\Lambda$ (or $\Delta_S$) associated with the admissible parabolic system as follows. 

The vertices of $\Delta_\Lambda$ are in one to one correspondence with left cosets of $\{G_{\hat s}\}_{s\in S}$. A collection of vertices span a simplex if the corresponding cosets have non-empty common intersection. In other words, $\Delta_S$ is the nerve of the covering of $G$ by left cosets of $\{G_{\hat s}\}_{s\in S}$. For each induced subdiagram $\Lambda'\subseteq \Lambda$, we define the \emph{relative coset complex} $\Delta_{\Lambda,\Lambda'}$, and types of vertices and simplices in $\Delta_{\Lambda,\Lambda'}$ the same way as before. 
\begin{definition}
	\label{def:admissible parabolic system}
	We call $(G,\{H_s\}_{s\in S})$ a
	\emph{strongly admissible parabolic system over $\Lambda$} if the following properties hold simultaneously:
	\begin{enumerate}
		\item	 For any $T\subseteq S$, the natural homomorphism from the following group to $G_T$ is an isomorphism:
		\[
		\left(\underset{s\in T}{*}H_s\right)
		\Big/
		\left\langle\!\left\langle
		\mathcal R_{st}:\,s,t\in T,\ s\ne t
		\right\rangle\!\right\rangle;
		\]
		\item  $H_s$ and $H_t$ commute if $s,t$ are not adjacent in $\Lambda$;
		\item For any $U,T_1,T_2,T_3,T_4\subseteq S$, we have $$G_U\cap (G_{T_1}G_{T_2}G_{T_3}G_{T_4})=G_{U\cap T_1}G_{U\cap T_2}G_{U\cap T_3}G_{U\cap T_4}.$$
	\end{enumerate}
	If, in addition, $\Lambda$ is a doubly marked diagram with marked edge sets $E_h\subseteq E_m$, then we also require  that for any edge $e=st\in E_m$, the coset complex for $G_{\{s,t\}}$ is a graph with girth $\ge 8$, and for any edge $e=st\in E_h$,  $G_{\{s,t\}}$ has girth $\ge 12$.
	
	The parabolic system  $(G,\{H_s\}_{s\in S})$ is \emph{firm}, if $H_s$ is nontrivial for each $s$.
\end{definition}

In Definition~\ref{def:admissible parabolic system} (3), we could assume instead $U,T_1,T_2,T_3,T_4\subsetneq S$, as if one of these sets are $S$, the property is trivial. Also, if we set $T_2=T_3=T_4=\varnothing$, then Definition~\ref{def:admissible parabolic system} implies that $G_U\cap G_{T_1}=G_{U\cap T_1}$ for any $U,T_1\subseteq S$.

\begin{lem}(\cite[Lem 2.13]{hoda2026trees})
	\label{lem:group}
	Suppose $(G,\{H_s\}_{s\in S})$ is a strongly admissible parabolic system over $\Lambda$ (doubly marked or unmarked). Then $\Delta_S$ is a regular simplicial complex of type $S$ modeled on $\Lambda$ and it satisfies condition $C_5$.
	
	If the parabolic system is firm, then $\Delta_S$ is firm.
\end{lem}

\subsection{Artin groups, Coxeter groups and Shephard groups}
\label{subsec:rel Artin complex}
A \emph{Coxeter diagram} $\Lambda$ is a finite simple graph with vertex set
$S=\{s_i\}_i$, where each edge $s_is_j$ is labeled by an integer
$m_{ij}\in\{3,4,\dots,\infty\}$. If $s_is_j$ is not an edge, we set $m_{ij}=2$.
The associated \emph{Artin group} $A_\Lambda$ is generated by $S$ with defining
relations $
s_is_js_i\cdots = s_js_is_j\cdots,$
where both sides are alternating words of length $m_{ij}$ whenever
$m_{ij}<\infty$. The \emph{Coxeter group} $W_\Lambda$ is obtained from
$A_\Lambda$ by adding the relations $s_i^2=1$ for all $i$.

The \emph{pure Artin group} $PA_\Lambda$ is the kernel of the natural
homomorphism $A_\Lambda\to W_\Lambda$. We say that $A_\Lambda$ is
\emph{spherical} if $W_\Lambda$ is finite.

An \emph{extended Coxeter diagram} is a Coxeter diagram with each vertex labeled by an element in $\{2,3,4,\ldots\}\cup \{\infty\}$ such that any two adjacent vertices connected by an odd edge in the diagram share the same vertex label. We still use $A_\Lambda$ and $W_\Lambda$ to denote the corresponding Artin group and Coxeter group, ignoring the vertex labels. Let $\mathfrak{S}_\Lambda$ be the associated \emph{Shephard group}, which is the quotient
\[
\mathfrak{S}_\Lambda=A_\Lambda/\langle\!\langle s_i^{p_i}\rangle\!\rangle_{i\in I}
\]
where $\{s_i\}_{i\in I}$ denotes the collection of vertices of $\Lambda$ whose label $p_i$ is finite. Note in particular that Artin groups are Shephard group with each $p_i = \infty$ and Coxeter groups are Shephard groups with each $p_i = 2$. 

Let $S$ be the vertex set of $\Lambda$. A \emph{standard parabolic subgroup} $\mathfrak{S}_T $ of $\mathfrak{S}_\Lambda$ is the subgroup of $\mathfrak{S}_\Lambda$ generated by $T\subseteq S$. 
A Shephard group $\mathfrak{S}_\Lambda$ is \emph{strongly admissible} if
\begin{enumerate}
	\item for any induced subdiagram $\Lambda'\subseteq\Lambda$, the natural homomorphism $\mathfrak{S}_{\Lambda'}\to \mathfrak{S}_\Lambda$ is injective;
	\item For any $U,T_1,T_2,T_3,T_4\subseteq S$, we have 
	\begin{center}
		$\mathfrak{S}_U\cap (\mathfrak{S}_{T_1}\mathfrak{S}_{T_2}\mathfrak{S}_{T_3}\mathfrak{S}_{T_4})=\mathfrak{S}_{U\cap T_1}\mathfrak{S}_{U\cap T_2}\mathfrak{S}_{U\cap T_3}\mathfrak{S}_{U\cap T_4}$.
	\end{center}
\end{enumerate}

\begin{definition}
	\label{def:Coxeter to doubly marked}
Each (extended) Coxeter diagram $\Lambda$ determines a doubly marked diagram by forgetting the vertex labels and edge labels, then choosing $E_m$ to be the collection of edges which had label $\ge 4$ and $E_h$ to be the collection of edges which had label $\ge 6$. 
\end{definition}

\begin{lem}(\cite[Lem 10.17]{huangbestvina})
	\label{lem:shephard to general}
	Suppose $\mathfrak{S}_\Lambda$ is a strongly admissible Shephard group over an extended Coxeter diagram $\Lambda$ with vertex set $S$. Then $(\mathfrak{S}_\Lambda,\{H_s\}_{s\in S})$ is a strongly admissible parabolic system over the marked diagram determined by $\Lambda$, where $H_s$ is the cyclic subgroup of $\mathfrak{S}_\Lambda$ generated by $s$.
\end{lem}

In \cite{huangbestvina} the above lemma is only proved with the word ``strongly admissible'' replaced by ``admissible'', however, the same proof gives the result stated here.

The following is a combination of \cite{AppelSchupp1983}, \cite{lek} and \cite[Lem 2.17]{huangbestvina}.
\begin{thm}
	\label{thm:even Artin}
	Artin groups are strongly admissible.
\end{thm}

A Shephard group has \emph{even order} if its vertex labels are all either even or infinity.

\begin{thm}(\cite{goldman2026})
	\label{lem:even shephard}
	Even order Shephard groups are strongly admissible.
\end{thm}

We will call the coset complex $\Delta_S$ associated with the parabolic system $(\mathfrak S_S,\{H_s\}_{s\in S})$ the \emph{Shephard complex} of the Shephard group $\mathfrak S_\Lambda$.
The following is a direct consequence of the definitions.
\begin{lem}
	\label{lem:nonadj}
	If $\mathfrak{S}_\Lambda$ is an even order Shephard group, then its Shephard complex $\Delta_S$ is firm.
\end{lem}

When the Shephard group is an Artin group $A_\Lambda$, the coset complex $\Delta_S$ associated with the parabolic system $(A_S,\{A_s\}_{s\in S})$ is also called the  \emph{Artin complex}, which was introduced in
\cite{CharneyDavis} and further studied in
\cite{godelle2012k,cumplido2020parabolic}. When the Shephard group is a Coxeter group, its coset complex, denoted $\bC_S$, is called the \emph{Coxeter complex}.
The Coxeter complex $\bC_S$ is the quotient of the Artin complex $\Delta_S$ under the
action of the pure Artin group $PA_\Lambda$.

\begin{thm}[\cite{godelle2012k}, Thm.~3.1]
	\label{thm:kpi1}
	Suppose the Artin group $A_S$ is not spherical. If the Artin complex $\Delta_S$ is contractible and each
	parabolic subgroup $A_{\hat s}$ satisfies the $K(\pi,1)$-conjecture, then
	$A_S$ satisfies the $K(\pi,1)$-conjecture.
\end{thm}

\subsection{Posets}
\label{subsec:posets}
A poset $P$ is called \emph{weakly graded} if there is a \emph{poset map} $r:P\to \mathbb Z$, i.e.
such that for every $x<y$ in $P$, we have $r(x)<r(y)$: the map $r$ is called
a \emph{rank map}. A poset $P$ is \emph{weakly boundedly graded} if there is a rank
map $r:P\to\mathbb Z$ with finite image. 
An \emph{upper bound} for a pair of elements $a,b\in P$ is an element $c\in P$ such
that $a\le c, b\le c$. A \emph{minimal upper bound} for $a,b$ is an upper bound $c$ such
that there does not exist upper bound $c'$ of $a,b$ such that $c'<c$. The \emph{join} of
two elements $a, b$ in $P$ is an upper bound $c$ of them such that for any other
upper bound $c'$ of $a, b$, we have $c\le c'$. We define \emph{lower bound}, \emph{maximal lower
	bound}, and \emph{meet} similarly. In general, the meet or join of two elements in $P$
might not exist. A poset $P$ is a \emph{lattice} if any pair of elements have a meet
and a join. A \emph{quasi-bowtie} $x_1y_1x_2y_2$ consists of elements of $P$ satisfying $x_i<y_j$ for all $i,j=1,2$, and it is a \emph{bowtie} if these elements are distinct, $y_1,y_2$ are minimal upper bounds for $\{x_1,x_2\}$, and $x_1,x_2$ are maximal lower bounds for $\{y_1,y_2\}$.

\begin{definition}
	A \emph{center} for a quasi-bowtie $x_1y_1x_2y_2$ in $P$ is an element $z\in P$ such that $x_i\le z\le y_j$ for all $i,j=1,2$.
	A poset $P$ is \emph{bowtie free} if each quasi-bowtie in $P$ has a center.
\end{definition}

\begin{lem}[{\cite[Prop 1.5]{brady2010braids} and \cite[Lem 2.5]{huang2025353}}]
	\label{lem:posets}
	If $P$ is a bowtie free weakly graded poset, then any nonempty subset $Q\subseteq P$ with a lower bound has the meet, and any nonempty subset $Q\subseteq P$ with an upper bound has the join.
\end{lem}

\begin{definition}
	\label{def:flag}
	A poset $P$ is \emph{upward flag} if any three pairwise upper bounded elements have an upper bound. A poset is \emph{downward flag} if any three pairwise lower bounded elements have a lower bound. A poset is \emph{flag} if it is both upward flag and downward flag.
	
	A poset $P$ is \emph{weakly upward flag} if whenever each pair in $\{x,y,z\}$ have a upper bound in $P$ which is not maximal, then $\{x,y,z\}$ have a common upper bound.
	We define weakly downward flag and weakly flag similarly.
\end{definition}

A weakly graded poset $(P,\le)$   with a rank function $r:P\to \mathbb Z$ taking value between $1$ and $n$ is \emph{$r$-saturated}, if for any $p\in P$ and any integers $m_1,m_2$ with $n\ge m_1>r(p)>m_2\ge 1$, there is $p_1,p_2\in P$ such that $p_1\ge p\ge p_2$ and $r(p_i)=m_i$ for $i=1,2$. The following is a consequence of \cite[Lem 2.23]{hoda2026trees}.
\begin{lem}
	\label{lem:bowtie free criterion0}
	Let $P$ be an $r$-saturated weakly graded poset with its rank function $r$ taking value between $1$ and $n$. Then $P$ is bowtie free under the following additional assumptions:
	\begin{enumerate}
		\item for each $p\in P$ with $r(p)=n$, $P_{<p}=\{q\in P\mid q<p\}$ is bowtie free;
		\item for each $p\in P$ with $r(p)=1$, $P_{>p}$ is bowtie free;
		\item  each quasi-bowtie $x_1y_1x_2y_2$ in $P$ with $1=r(x_1) = r(x_2) < r(y_1) = r(y_2) = n$ has
		a center.
	\end{enumerate}
\end{lem}

Given a poset $P$ and $p,q\in P$, an \emph{admissible path} between $p$ and $q$ is a sequence of elements $p=p_1,p_2,\ldots,p_{k-1},p_k=q$ such that $p_i$ and $p_{i+1}$ are comparable in $P$ for $1\le i\le k-1$.
\begin{lem}
	\label{lem:bowtie free criterion}
	Let $P$ be an $r$-saturated weakly graded poset with its rank function $r$ taking value between $1$ and $n$. Then $P$ is bowtie free under the following additional assumptions:
	\begin{enumerate}
		\item for each $p\in P$ with $r(p)=n$, $P_{<p}$ is bowtie free;
		\item for each $p\in P$ with $r(p)=1$, $P_{>p}$ is bowtie free;
		\item for any two distinct $p_1,p_2\in P$ with $r(p_1)=r(p_2)=1$, any two elements or rank $n$ in $P_{>p_1}\cap P_{>p_2}$ are connected by an admissible path in $P_{>p_1}\cap P_{>p_2}$.
	\end{enumerate}
\end{lem}

\begin{proof}
This is a small variation of \cite[Lem 6.11]{huang2023labeled}. We give a proof here for the convenience of the reader. It suffices to show Lemma~\ref{lem:bowtie free criterion0} (3) holds true. Given $x_1y_1x_2y_2$ as in Lemma~\ref{lem:bowtie free criterion0} (3), and assume $x_1\neq x_2$. Then there exists a sequence $y_1=p_1,p_2,\ldots,p_{k-1},p_k=y_2$ such that $p_i$ and $p_{i+1}$ are comparable in $P$ and $p_i>\{x_1,x_2\}$ for all $i$. By transitivity of $P$, we can assume without loss of generality that $p_1> p_2< p_3> p_4< \cdots >p_{k-1}< p_k$. Note that $x_1p_2x_2p_4$ is a quasi-bowtie in $P_{<p_3}$. As $P$ is $r$-saturated, there is $p\in P$ with $p_3\le p$ and $r(p)=n$. So $x_1p_2x_2p_4$ is a quasi-bowtie in $P_{<p}$. By Assumption 1, $x_1p_2x_2p_4$ has a center $p'_3$ with $\{x_1,x_2\}\le p'_3\le \{p_2,p_4\}$. As $x_1\neq x_2$, we have $p'_3>x_1$ and $p'_3>x_2$. As $p_1>p_2\ge p'_3$, this allows us to shorten the admissible path from $p_1$ to $p_k$. Repeating this procedure gives the desired center of $x_1y_1x_2y_2$.
\end{proof}

\begin{lem}(\cite[Lem 2.25]{hoda2026trees})
	\label{lem:upward flag criterion}
	Let $P$ be an $r$-saturated weakly graded poset with its rank function $r$ taking value between $1$ and $n$.	 Suppose that
	\begin{enumerate}
		\item $P$ is bowtie free;
		\item for each $p\in P$ with $r(p)=1$, $P_{>p}$ is upward flag;
		\item each pairwise upper bounded rank 1 triple have a common upper bound.
	\end{enumerate}
	Then $P$ is upward flag.
\end{lem}

\subsection{Poset properties of simplicial complexes of type \texorpdfstring{$S$}{S}}
\label{subsec:contractible}

Let $\Delta_S$ be a simplicial complex of type $S$ modeled on a diagram $\Lambda$. Let $\Lambda'\subseteq\Lambda$ be a linear induced subdiagram. Choose a linear order of the vertices $\{s_i\}_{i=1}^n$ of $\Lambda'$, and define a relation on $\Delta^0_{\Lambda,\Lambda'}$ by $v<w$ if $v$ and $w$ are adjacent and their types $\hat s_i,\hat s_j$ satisfy $i<j$. This relation depends on the choice of the linear order on $\Lambda'$.

\begin{definition}
	\label{def:admissible}
We say an induced subdiagram $\Lambda'$ of $\Lambda$ is \emph{admissible}, if for any vertex $s\in \Lambda'$, if $s_1,s_2\in \Lambda'$ are vertices in different connected components of $\Lambda'\setminus\{s\}$, then they are in different components of $\Lambda\setminus\{s\}$. By Lemma~\ref{lem:transitive}, if $\Lambda'$ an admissible linear subdiagram of $\Lambda$, then for any choice of the linear order on $\Lambda'$, the associated relation on $\Delta^0_{\Lambda,\Lambda'}$ is a poset. 
\end{definition}

\begin{definition}[{\cite[Def 6.8]{huang2023labeled}}]
	\label{def:bowtie free}
	Let $\Delta_S$ be a simplicial complex of type $S$ modeled on a diagram $\Lambda$.
	Suppose $\Lambda'$ is an admissible linear subdiagram of $\Lambda$. We say $\Delta_{\Lambda,\Lambda'}$ is \emph{bowtie free} if the poset defined on its vertex set as above is bowtie free. The property of being bowtie free does not depend on the choice of one of the two linear orders on $\Lambda'$. Similarly, $\Delta_{\Lambda,\Lambda'}$ is \emph{2-sided flag} or \emph{weakly flag}, if the poset defined on its vertex set is flag or weakly flag.
\end{definition}

\begin{remark}
	\label{rmk:bowtie free}
	Let $\Delta_\Lambda$ be modeled on a diagram $\Lambda$. Let $\sigma\in \Delta_\Lambda$ be a simplex of type $\widehat{T}$ such that $\Lambda\setminus T$ has only one connected component which is a path $P$. Suppose $\lk(\sigma,\Delta_\Lambda)=\Delta^\sigma_{P}$ is bowtie free. Then for any connected subpath $Q\subseteq P$, $\Delta^\sigma_{P,Q}$ is bowtie free. Moreover, for any simplex $\tau\subseteq \Delta^\sigma_P$ of type $\hat R$ with $R\cap Q=\varnothing$, $\Delta^{\sigma\cup\tau}_{P\setminus R, Q}$ is bowtie free.
\end{remark}

\begin{definition}
	\label{def:order}
	Let $X$ be a simplicial complex of type $S$.
	We put a total order on $S$, and define a relation $<$ on the vertex set $X^0$ of $X$ induced by this total order as follows: $x<y$ if $x$ and $y$ are adjacent and $\type(x)<\type(y)$. As is standard, we write $x \leq y$ if $x < y$ or $x = y$.
\end{definition}

\begin{definition}
	\label{def:labeled 4-wheel}
	Let $\Lambda$ be a forest diagram with vertex set $S$. Let $Z$ be a simplicial complex of type $S$ modeled on $\Lambda$.
	We say $Z$ satisfies the \emph{labeled 4-cycle condition} if for any induced 4-cycle in $Z^1$ with consecutive vertices being $\{x_i\}_{i=1}^4$ and their types being $\{\hat s_i\}_{i=1}^4$, there exists a vertex $x\in Z$ adjacent to each of $x_i$ such that the type $\hat s$ of $x$ satisfies that  $s$ is in the smallest subtree of $\Lambda'$ containing all of $\{s_i\}_{i=1}^4$.
\end{definition}

\begin{remark}
	\label{rmk:inherit}
	As an immediate consequence of the definition, suppose $\Lambda'$ is a tree induced subdiagram of $\Lambda$ and $\Lambda''\subseteq \Lambda'$ is a subtree. If $\Delta_{\Lambda,\Lambda'}$ satisfies the labeled 4-cycle condition, then $\Delta_{\Lambda,\Lambda''}$ satisfies the labeled 4-cycle condition.
\end{remark}

\begin{lem}(\cite[Lem 10.11]{huangbestvina})
	\label{lem:subdiagramsgeneral}
	Let $\Delta_S$ be a simplicial complex of type $S$ modeled on a diagram $\Lambda$. Suppose $\Delta_S$ satisfies condition C$_4$. Let $\Lambda',\Lambda_1,\Lambda'$ be connected induced subdiagrams of $\Lambda$ with $\Lambda'_1\subseteq\Lambda_1$, $\Lambda'_1\subseteq \Lambda'$ and $\Lambda'$ being an admissible linear subdiagram of $\Lambda$. Suppose $\Delta_{\Lambda,\Lambda'}$ is bowtie free. Then $\Delta^\sigma_{\Lambda_1,\Lambda'_1}$ is bowtie free for any simplex $\sigma$ of type $\widehat{T}$ with $T\cap \Lambda_1=\varnothing$.
\end{lem}
Note that $T\cap \Lambda_1=\varnothing$ guarantees that $\Delta^\sigma_{\Lambda_1,\Lambda'_1}$ is well-defined (Remark~\ref{rmk:notation}).

The following is proven for Artin complexes in \cite[Lem 6.14 and Prop 6.17]{huang2023labeled}. However, the same proof generalizes to simplicial complexes of type $S$.
\begin{lem}
	\label{lem:4wheel}
	Suppose $\Delta_\Lambda$ is modeled on a diagram $\Lambda$ and $\Delta_\Lambda$ satisfies condition C$_4$.
	Suppose $\Lambda'$ is an admissible tree subdiagram of $\Lambda$. Then the relative complex $\Delta_{\Lambda,\Lambda'}$ satisfies the labeled 4-cycle condition if and only if for all maximal linear subdiagram $\Lambda''\subseteq \Lambda'$, $\Delta_{\Lambda,\Lambda''}$ is bowtie free.
\end{lem}

\begin{lem}(\cite[Lem 2.34]{hoda2026trees})
	\label{lem:tripod}
	Suppose $\Delta_\Lambda$ is modeled on $\Lambda$ and satisfies condition C$_4$.
	Suppose $\Lambda'$ is an admissible tree subdiagram such that $\Delta=\Delta_{\Lambda,\Lambda'}$ satisfies the labeled 4-cycle condition. Let $x_1x_2x_3x_4$ be an embedded 4-cycle in $\Delta$. Suppose $x_i$ has type $\hat a_i$ with $a_i\in \Lambda'$ such that $\{a_1,a_2,a_3\}$ are the valence one vertices of a tripod subdiagram $\Lambda''$ of $\Lambda'$, and $a_2=a_4$.
	
	Then either $x_1$ is adjacent to $x_3$, or there is a vertex $y\in\Delta$ adjacent to each $x_i$ such that $y$ has type $\hat a$ with $a$ contained in the linear subdiagram of $\Lambda''$ from the valence three vertex of $\Lambda''$ to $a_2$.
\end{lem}

\section{\texorpdfstring{$\wtC$}{tilde C}-like complexes, convexity, and normal forms}
\label{sec:nf}

In this section, we recall the definition of $\wtC$-like complexes, which belongs to a bigger class of complexes introduced in \cite{haettel2022link}. We also discuss several important properties of these complexes established in \cite{hoda2026trees}, including normal forms, combinatorial notion of convexity and a form of the Bestvina inequality.

\subsection{\texorpdfstring{$\wtC$}{tilde C}-like complexes}
\label{subsec:subdiv} ~

Given a simplicial graph $\Gamma$ endowed with the path metric such that each edge has length $1$, a \emph{combinatorial ball} in $\Gamma$ is the collection of vertices in the metric ball $B(x,r)$ of radius $r$ centered at a vertex $x$. The graph $\Gamma$ is \emph{Helly} if every collection of combinatorial balls in $\Gamma$ which non-empty pairwise intersection also have common total intersection. %

Endow $S=\{s_1,\ldots,s_n\}$ with a fixed total order $s_1<s_2<\cdots<s_n$. This gives a relation on the vertex set of a simplicial complex of type $S$ as in Definition~\ref{def:order}. 

\begin{definition}
\label{def:wtClike}
    Let $X$ be a simplicial complex of type $S$. For vertices $x$ of $X$, let $X^0_{\ge x}$ (resp. $X^0_{\le x}$) be the collection of vertices that is $\ge x$ (resp. $\le x$).
    We say that $X$ is \emph{$\widetilde C$-like} if it satisfies each of the following:
    \begin{enumerate}
        \item $X$ is simply connected;
		\item the relation $\leq$ on the vertex set $X^0$ of $X$ is a partial order;
		\item for each $x\in X^0$, $X^0_{\ge x}$ is bowtie free and upward flag; and
		\item for each $x\in X^0$, $X^0_{\le x}$ is bowtie free and downward flag.
	\end{enumerate}
\end{definition}

Examples of $\widetilde C$-like complexes include Coxeter complexes, Euclidean buildings, and Artin complexes of type $\widetilde C_n$ \cite{haettel2021lattices}.

\begin{lem}[{\cite[Lem 5.1]{huang2024}}]
	\label{lem:big lattice}
	Suppose $X$ and $(X^0,\le)$ 
    are $\wtC$-like.
	Then $(X^0,\le)$ is bowtie free and flag.
\end{lem}

The following is a consequence of work of Haettel \cite[Thm 1.15]{haettel2021lattices}, \cite[\S 7]{haettel2021lattices} and \cite[Sec 4.3, Thm B]{haettel2022link}.

\begin{thm}	
	\label{thm:contractibleII}
	If $X$ is $\widetilde C$-like, then $X$ is contractible. 
    
\end{thm}

The graph $\Y$ in the above theorem is called the \emph{thickening} of $X$. 

In \cite[Sec 4.3, Thm B]{haettel2022link}, it is required that $X$ is locally finite. However, for conclusion of the above theorem, the locally finite assumption can be dropped by repeating \cite[\S 7]{haettel2021lattices}, see \cite[Rmk 2.39]{hoda2026trees} for more details.

\subsection{Normal forms on orthoscheme complexes}
Let $X$ be a simplicial complex of type $S$ such that the relation on $X^0$ in Definition~\ref{def:order} is a partial order.
We say that $X$ is \emph{locally determined} if for any pair of vertices $x<y$ in $X$, 
\begin{itemize}
    \item there is a maximal $y'$ 
with $x<y'$ such that $y'$ and $y$ are not comparable; and
\item there is a minimal vertex $x'$ with $x'<y$ such that $x'$ and $x$ are not comparable.
\end{itemize}
The meaning of locally determined is justified by the following lemma, which is an immediate consequence of the definition and Lemma~\ref{lem:posets}. 
\begin{lem}
	\label{lem:locally determined}
	Suppose $(X^0,\leq)$ is bowtie free (this holds for example when $X$ is $\wtC$-like by Lemma~\ref{lem:big lattice}). If $X$ is locally determined, then for each vertex $x\in X$, $x$ is the meet of all type $\hat s_n$ elements of $X^0_{\ge x}$, and $x$ is the join of all type $\hat s_1$ elements in $X^0_{\leq x}$.
\end{lem}

For each vertex $x$, the \emph{lower link} (resp. \emph{upper link}) of $x$ in $X$, denoted by $\lk^-(x,X)$ (resp. $\lk^+(x,X)$), is the full subcomplex of $\lk(x,X)$ spanned by vertices of $X$ that are $<x$ (resp. $>x$). 

An \emph{up-down} path in $X$ is an edge path $x_1x_2\ldots x_n$ in $X$ such that $x_i$ and $x_{i+1}$ are adjacent vertices for $1\le i\le n-1$, and for each $2\le i\le n-1$, $x_{i-1}<x_i$ implies $x_i>x_{i+1}$ and $x_{i-1}>x_i$ implies $x_{i}<x_{i+1}$. This path is \emph{tight}, if $x_{i-1}<x_i>x_{i+1}$ implies that $x_i$ is the join of $x_{i-1}$ and $x_{i+1}$, and $x_{i-1}>x_i<x_{i+1}$ implies that $x_i$ is the meet of $x_{i-1}$ and $x_{i+1}$.

\begin{definition}(\cite[Def 3.9]{hoda2026trees})
	\label{def:local normal}
	Let $\omega=x_1\ldots x_n$ be an up-down path in $X$. We say $\omega$ is a \emph{local normal form path from $x_1$ to $x_n$} if for each $2\le i\le n-1$ the following hold:
	\begin{enumerate}
		\item if $x_{i-1}<x_i>x_{i+1}$, then there does not exist a sequence of vertices $a_1=x_{i-1},a_2,a_3,a_4=x_{i+1}$ in $\lk^-(x_{i},X)$ with $a_1\le a_2\ge a_3\le a_4$; and
		\item if $x_{i-1}>x_i<x_{i+1}$, then there does not exist a sequence of vertices $a_1=x_{i-1},a_2,a_3,a_4=x_{i+1}$ in $\lk^+(x_{i},X)$ with $a_1\ge a_2\le a_3\ge a_4$.
	\end{enumerate}
\end{definition} 

In the case $n=2$ and $\omega$ is a single edge, $\omega$ is automatically a local normal form from $x_1$ to $x_2$ as both two requirements above do not apply.

\begin{definition}(\cite[Def 3.11]{hoda2026trees})
	\label{def:normal}
	Let $\omega=x_1\ldots x_n$ be an up-down path in $X$. Let $d$ be the path metric on $X^1$ with unit edge length. We say $\omega$ is a \emph{normal form path} from $x_1$ to $x_n$, if $\omega$ is geodesic in $X^1$, and for each $1\le i\le n-1$ and any vertex $y$ of $X$ adjacent to $x_i$ with $d(y,x_n)=n-i-1$, we have either $x_i<x_{i+1}\le y$ or $x_i>x_{i+1}\ge y$. 
\end{definition}

\begin{lem} \textup{(\cite[Lem 3.14]{hoda2026trees})}
	\label{lem:strip}
	Suppose $X$ is a simplicial complex of type $S$ which is $\widetilde C$-like and locally determined. Let $\omega=x_n\ldots x_1$ and $\omega'=y_m\ldots y_1$ be normal form paths from $x_n$ to $x_1$ and $y_m$ to $y_1$ respectively. Suppose $x_1=y_1$ is extremal, $n\le m$ and $x_n$ and $y_m$ are adjacent in $X$. Then  either $x_i\le y_i$ for $1\le i\le n$ or $x_i\ge y_i$ for $1\le i\le n$.
\end{lem}

\begin{prop}  \textup{(\cite[Prop 3.13]{hoda2026trees})}
	\label{prop:existence and uniqueness}
	Suppose $X$ is $\widetilde C$-like and locally determined. Then for any vertices $x,y\in X$ such that $y$ is extremal, there is a tight up-down path from $x$ to $y$ which is both a  local normal form path from $x$ to $y$ and a normal form path from $x$ to $y$. Moreover, such a path is unique.
\end{prop}

\subsection{Combinatorial convexity in \texorpdfstring{$\wtC$}{tilde C}-like complexes}

\begin{prop}
	\label{prop:bestvina} \textup{(\cite[Prop 3.15]{hoda2026trees})}
	Suppose $X$ is a simplicial complex of type $S$ which is $\widetilde C$-like and locally determined.
	Let $\omega=x_1\ldots x_n$ be a local normal form path in $X$ from $x_1$ to $x_n$. Let $z$ be an extremal vertex in $X$. Then the function $f(i)=d(z,x_i)$ first decreases, then strictly increases. 
\end{prop}	
The decreasing part of $f$ is not necessarily strict. Also, one of the decreasing or increasing parts of $f$ could be trivial. 

\begin{remark}
\label{rmk:bestvina}
It follows from Proposition~\ref{prop:bestvina} that if instead $\omega$ is directed from $x_n$ to $x_1$, then $f(i)$ first strictly deceases, then increases (not necessarily strictly).
\end{remark}

\begin{definition}(\cite[Def 3.16]{hoda2026trees})
	\label{def:local convex}
	Let $X$ be a simplicial complex of type $S=\{s_1,\ldots,s_n\}$ which is $\widetilde C$-like and locally determined. We say a full subcomplex $Y\subset X$ is \emph{locally convex}, if 
	\begin{enumerate}
		\item $Y$ is also a simplicial complex of type $S$;
		\item for any vertex $y\in Y$, any tight up-down edge path of length $2$ in $\lk^+(y,X)$ with endpoints in $\lk^+(y,Y)$ is contained in $\lk^+(y,Y)$, and any tight up-down edge path of length $2$ in $\lk^-(y,X)$ with endpoints in $\lk^-(y,Y)$ is contained in $\lk^-(y,Y)$; and
		\item for any vertex $y\in Y$, any tight up-down edge path $a_1<a_2>a_3<a_4$ in $\lk^-(y,X)$ with $a_1,a_4\in\lk^-(y,Y)$ is contained in $\lk^-(y,Y)$, and any tight up-down edge path $a_1>a_2<a_3>a_4$ in $\lk^+(y,X)$ with $a_1,a_4\in \lk^+(y,Y)$ is contained in $\lk^+(y,Y)$.
	\end{enumerate}
\end{definition}

\begin{prop}(\cite[Prop 3.17]{hoda2026trees})
	\label{prop:convex subcomplex}
	Let $X$ be a simplicial complex of type $S=\{s_1,\ldots,s_n\}$ which is $\widetilde C$-like and locally determined. Let $Y\subset X$ be a connected locally determined locally convex subcomplex. Then $Y$ is $\widetilde C$-like. Moreover, if $y_1,y_2$ are vertices of $Y$ with a local normal form path $\omega\subset X$ from $y_1$ to $y_2$ with $y_2$ extremal, then $\omega\subset Y$.
\end{prop}

\subsection{Subdivision of some relative complexes}
\label{sec:subdivision}
We review the subdivision of certain types of relative complexes from \cite{hoda2026trees}, which is an adaptation of \cite{huang2024,haettel2021lattices}.

Let $\Lambda$ be a doubly marked diagram.
For $n\ge 2$, a \emph{$\widetilde C_n$-like subdiagram} $\Lambda'$ of  $\Lambda$ is an induced linear subdiagram $s_1s_2\cdots s_{n+1}$ such that the edges $s_1s_2$ and $s_ns_{n+1}$ are marked. These two edges are called \emph{anchor edges} of $\Lambda'$. A \emph{$D_{n+1}$-like} subdiagram $\Lambda'$ of $\Lambda$ is an induced subdiagram which is a copy of the Coxeter diagram of type $D_{n+1}$ (see Figure~\ref{fig:BD} left); its edges can be either marked or plain. For $n\ge 3$, a {$D_{n+1}$-like subdiagram is \emph{$\widetilde B_{n}$-like}, if the edge $b_nb_{n+1}$ is marked. This edge is called the \emph{anchor edge} of the $\widetilde B_n$-like subdiagram $\Lambda'$.
For $n\ge 1$, a \emph{$\widetilde D_{n+3}$-like} subdiagram $\Lambda'$ of $\Lambda$ is an induced subdiagram that is a copy of the Coxeter diagram of type $\widetilde D_{n+3}$ (see Figure~\ref{fig:BD} right), with edges being either marked or plain.
\begin{definition}
	\label{def:subdivision}
	Let $\Lambda$ be a doubly marked diagram with an induced $D_{n+1}$-like subdiagram $\Lambda'$. Let $\{b_i\}_{i=1}^n$ be vertices of $\Lambda'$ as in Figure~\ref{fig:BD} (left). Let $\Delta_\Lambda$ be a regular simplicial complex of type $S=\Lambda^0$ modeled on $\Lambda$. 
	
	Let $\Delta=\Delta_{\Lambda,\Lambda'}$ be the associated relative complex. We subdivide each edge of $\Delta$ connecting a vertex of type $\hat b_1$ and a vertex of type $\hat b_2$. We say the middle point of such edge is of type $m$. Cut each top dimensional simplex in $\Delta$ into two simplices along the codimensional 1 simplex spanned by vertices of type $m$ and $\{\hat b_i\}_{i=3}^{n+1}$. This gives a new simplicial complex, which we denoted by $\Delta'$. Define a map $\tau$ from the vertex set $(\Delta')^0$ of $\Delta'$ to $\{1,2,\ldots,n,n+1\}$ by sending vertices of type $\hat b_1,\hat b_2$ to $1$, vertices of type $m$ to $2$, vertices of type $\hat b_i$ to $i$ for $i\ge 3$. We then view $\Delta'$ as a simplicial complex of type $S=\{1,2,\ldots,n+1\}$ and define a relation $<$ on $(\Delta')^0$ as follows. For $x,y\in (\Delta')^0$, $x<y$ if $x$ and $y$ are adjacent and $\tau(x)<\tau(y)$. The simplicial complex $\Delta'$, together with the relation $<$ on its vertex set, is called the \emph{$(b_1,b_2)$-subdivision of $\Delta_{\Lambda,\Lambda'}$}. 
\end{definition}

\begin{figure}[h]
	\centering
	\includegraphics[scale=1]{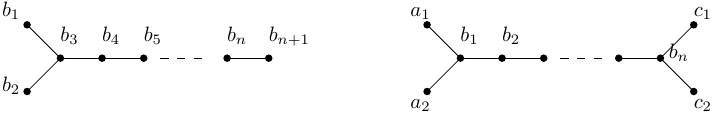}
	\caption{$\widetilde B$-like and $\widetilde D$-like subdiagrams.}
	\label{fig:BD}
\end{figure}

When  $\Lambda'$ is an admissible subdiagram of $\Lambda$ (in the sense of Definition~\ref{def:admissible}), the relation $\leq$ is a partial order \cite[Lem 8.2]{huang2024}.
The $(b_1,b_2)$-subdivision $\Delta'$ of $\Delta$ is \emph{upward flag, downward flag, or bowtie free} (resp.), if $((\Delta')^0,\le)$ is a poset which is upward flag, downward flag, or bowtie free (resp.).

\begin{lem}\textup{(\cite[Lem 4.2]{hoda2026trees})}
	\label{lem:subdivision bowtie free}
	Let $\Lambda'$ be an induced admissible $D_{n+1}$-like subdiagram of $\Lambda$. If $\Delta_{\Lambda,\Lambda'}$ satisfies the labeled 4-cycle condition, then the $(b_1,b_2)$-subdivision of $\Delta_{\Lambda,\Lambda'}$ is bowtie free.
\end{lem}

\begin{lem}\textup{(\cite[Lem 4.3]{hoda2026trees})}
	\label{lem:weakly flag equivalent}
	Let $\Lambda'=b_1b_3b_2$ be an admissible $D_3$-like subdiagram of $\Lambda$.
If $\Delta_{\Lambda,\Lambda'}$ is bowtie free, then $\Delta_{\Lambda,\Lambda'}$ is weakly flag (Definition~\ref{def:flag}) if and only if the $(b_1,b_2)$-subdivision of $\Delta=\Delta_{\Lambda,\Lambda'}$ is downward flag.
\end{lem}

\begin{lem}\textup{(\cite[Lem 4.4]{hoda2026trees})}
	\label{lem:d3 upward flag}
	Let $\Lambda'=b_1b_3b_2$ be a $D_3$-like subdiagram of a tree diagram $\Lambda$. Suppose $(\Delta_{\Lambda,\Lambda'})^0$ with the partial order induced by $\hat b_1<\hat b_3<\hat b_2$ is bowtie free and upward flag.
	Then the $(b_1,b_2)$-subdivision of $\Delta_{\Lambda,\Lambda'}$ is bowtie free and downward flag.
\end{lem}

\begin{prop}\textup{(\cite[Prop 4.5]{hoda2026trees})}
	\label{prop:ori link0}
	Suppose $\Delta_\Lambda$ is a regular simplicial complex 
    modeled on a doubly marked diagram $\Lambda$.
	Let $\Lambda'$ be an admissible $\widetilde B_n$-like subdiagram, with $\{b_i\}_{i=1}^{n+1}$ vertices of $\Lambda'$ as in Figure~\ref{fig:BD} (left). Suppose $n\ge 3$.
	For $i=1,2,n+1$, let $\Lambda_{i}$ (resp. $\Lambda'_{i}$) be the connected component of $\Lambda\setminus\{b_i\}$ (resp. $\Lambda'\setminus\{b_i\}$) that contains $b_3$. 
	Suppose that the following holds:
	\begin{enumerate}
		\item for each vertex $v$ of type $\hat b_{n+1}$, the $(b_1,b_2)$-subdivision of the relative complex $\Delta^v_{\Lambda_{n+1},\Lambda'_{n+1}}$ is bowtie free and downward flag;
		\item for $i=1,2$ and each vertex $v$ of type $\hat b_i$, the vertex set of the relative complex $\Delta^v_{\Lambda_{i},\Lambda'_{i}}$, endowed with the partial order induced from $b_i<b_3<b_4<\cdots<b_{n+1}$ is bowtie free and upward flag.
	\end{enumerate}
	Then the $(b_1,b_2)$-subdivision of $\Delta_{\Lambda,\Lambda'}$, viewed as a simplicial complex of type $S$ with $S=\{1,\ldots,n+1\}$, is $\wtC$-like (Definition \ref{def:wtClike}). In particular $\Delta_{\Lambda,\Lambda'}$ is contractible (Theorem~\ref{thm:contractibleII}).
\end{prop}

\begin{prop}[{\cite[Prop 4.6]{hoda2026trees}}]
	\label{prop:propagation}
	Let $\Lambda,\Lambda',\Lambda_i,\Lambda'_i,\{b_i\}_{i=1}^{n+1}$ be as in Proposition~\ref{prop:ori link0}. Suppose all the assumptions in Proposition~\ref{prop:ori link0} hold, and suppose $\Delta_\Lambda$ satisfies C$_4$. Then the following hold:
	\begin{enumerate}
		\item For $i=1,2$, the vertex set of the relative  complex $\Delta_{\Lambda,\Lambda'_i}$, endowed with the order induced from $b_{3-i}<b_3<\cdots<b_{n+1}$, is a bowtie free, upward flag poset.
		\item The $(b_1,b_2)$-subdivision of $\Delta_{\Lambda,\Lambda'_{n+1}}$ is bowtie free and downward flag.
		\item Assume in addition that $\Delta^v_{\Lambda_{n+1},\Lambda'_{n+1}}$ satisfies the labeled 4-cycle condition for each vertex $v$ of type $\hat b_{n+1}$. Then $\Delta_{\Lambda,\Lambda'}$ satisfies the labeled 4-cycle condition.
	\end{enumerate}
\end{prop}

\begin{definition}
	\label{def:subdivisionD}
	Let $\Lambda$ be a doubly marked diagram with a $\widetilde D_m$-like subdiagram $\Lambda'$ such that $m\ge 4$.
	Let $a_1,a_2,\{b_i\}_{i=1}^n,c_1,c_2$ be vertices of $\Lambda'$ as in Figure~\ref{fig:BD} right. Let $\Delta_\Lambda$ be a regular simplicial complex modeled on $\Lambda$.
	Let $\Delta=\Delta_{\Lambda,\Lambda'}$ be the associated relative subcomplex. We add midpoint to each edge of $\Delta$ of type $\hat a_1\hat a_2$ or type $\hat c_1\hat c_2$, and define the midpoint to be of type $\hat a$ or $\hat c$ respectively.
	Cut each top dimensional simplex in $\Delta$ into four simplices whose vertex set is of type $\{\hat a_i,\hat a,\hat b_1,\ldots,\hat b_n,\hat c,\hat c_j\}_{1\le i,j\le 2}$. This gives a new simplicial complex $\Delta'$. Define a map $\tau$ from the vertex set $(\Delta')^0$ of $\Delta'$ to $\{1,\ldots,n+4\}$ by sending vertices of type $\hat a_i,\hat a,\hat b_1,\ldots,\hat b_n,\hat c,\hat c_j$ to $1,2,3,\ldots,n+2,n+3,n+4$ respectively.  We will then view $\Delta'$ as a simplicial complex of type $S=\{1,\ldots,n+4\}$. We define a relation $<$ on $(\Delta')^0$ as follows. For $x,y\in (\Delta')^0$, $x<y$ if $x$ and $y$ are adjacent and $\tau(x)<\tau(y)$. $((\Delta')^0,\le)$ is a poset, under the additional assumption that $\Lambda'$ is admissible in $\Lambda$.
\end{definition}

\begin{lem}
	\label{lem:4cycle diagonal}
	Let $\Delta_\Lambda$ be a regular simplicial complex of type $S=\Lambda^0$ modeled on a doubly marked diagram $\Lambda$ satisfying condition C$_4$.
Let $\Lambda'$ be an admissible subdiagram of $\Lambda$. Let $\mathcal P$ be the associated poset defined in either Definition~\ref{def:subdivision} or Definition~\ref{def:subdivisionD}.  Take $x_1,x_2,x_3\in \mathcal P$ such that $x_2$ is either the join or meet of $x_1$ and $x_3$, and vertex $x\in \Delta'_{\Lambda}$ such that $x\sim\{x_1,x_3\}$. Then $x\sim x_2$. 
\end{lem}

\begin{proof}
	We only consider the case when $x_2$ is the join of $x_1$ and $x_3$, the other case is similar.
	By C$_4$ applied to $x_1x_2x_3x$, we find $x'_2$ with the same type as $x_2$ such that $x'_2\sim\{x_1,x_3,x\}$. Then $x'_2$ is a common upper bound of $\{x_1,x_3\}$. As $x_2$ is the join, we have $x_2\le x'_2$. As $x_2$ and $x'_2$ have the same type, $x_2=x'_2$ and the lemma follows.
\end{proof}

\begin{remark}
	\label{rmk:4cycle diagonal}
	The following can be proved in the same way as Lemma~\ref{lem:4cycle diagonal}.	
	Let $\Lambda$ be an arbitrary doubly marked diagram with an admissible induced linear subdiagram $\Lambda'$ such that $\Delta_{\Lambda,\Lambda'}$ is bowtie free and $\Delta_\Lambda$ satisfies C$_4$.
	Suppose $x_1x_2x_3x_4$ is a generalized 4-cycle in $\Delta'_{\Lambda}$ with types of $x_1,x_2,x_3$ being vertices of $\Lambda_0$ and $x_2$ is the meet or join of $\{x_1,x_3\}$ in $(\Delta^0_{\Lambda,\Lambda_0},\leq)$. Then $x_2\sim x_4$. 
\end{remark}

\begin{prop}[{\cite[Prop 2.26]{huang2024}}]
	\label{prop:ori link2}
	Suppose $\Delta_\Lambda$ is a regular simplicial complex of type $\Lambda^0$ modeled on a doubly marked diagram $\Lambda$.
	Let $\Lambda'$ be a $\widetilde D_m$-like admissible subdiagram with $m\ge 4$. Let $a_1,a_2,\{b_i\}_{i=1}^n,c_1,c_2$ be vertices of $\Lambda'$ as in Figure~\ref{fig:BD} right.
	Let $\Lambda_{a_i}$ (resp. $\Lambda'_{a_i}$) be the connected component of $\Lambda\setminus\{a_i\}$ (resp. $\Lambda'\setminus\{a_i\}$) that contains $\{b_i\}_{i=1}^n$. Similarly we define $\Lambda_{c_i}$ and $\Lambda'_{c_i}$. 
	Suppose that the following holds for $i=1,2$:
	\begin{enumerate}
		\item for each vertex $v$ of type $\hat c_i$, the $(a_1,a_2)$-subdivision of $\Delta^v_{\Lambda_{c_i},\Lambda'_{c_i}}$ is bowtie free and downward flag;
		\item for each vertex $v$ of type $\hat a_i$, the $(c_1,c_2)$-subdivision of $\Delta^v_{\Lambda_{a_i},\Lambda'_{a_i}}$ is bowtie free and downward flag.
	\end{enumerate}
	Then the simplicial complex $\Delta'$ in Definition~\ref{def:subdivisionD}, viewed as a simplicial complex of type $S$ with $S=\{1,\ldots,n+4\}$, is $\wtC$-like. In particular $\Delta_{\Lambda,\Lambda'}$ is contractible.
\end{prop}
\begin{prop}[{\cite[Prop 9.2]{huang2024}}]
	\label{prop:propagation2}
	Let $\Lambda,\Lambda',\{\Lambda_{a_i}\}_{i=1}^2,\{\Lambda_{c_i}\}_{i=1}^2$, $\{\Lambda'_{a_i}\}_{i=1}^2$, $\{\Lambda'_{c_i}\}_{i=1}^2$ be as in Proposition~\ref{prop:ori link2}. Suppose all the assumptions in Proposition~\ref{prop:ori link2} holds true, and suppose $\Delta_\Lambda$ satisfies C$_4$.
	Then the following holds true.
	\begin{enumerate}
		\item The $(a_1,a_2)$-subdivision of $\Delta_{\Lambda,\Lambda'_{c_i}}$ is bowtie free and downward flag ($i=1,2$).
		\item The $(c_1,c_2)$-subdivision of $\Delta_{\Lambda,\Lambda'_{a_i}}$ is bowtie free and downward flag ($i=1,2$).
		\item Assume in addition that for $i=1,2$, $\Delta^v_{\Lambda_{c_i},\Lambda'_{c_i}}$ and $\Delta^w_{\Lambda_{a_i},\Lambda'_{a_i}}$ satisfy the labeled 4-cycle condition for each vertex $v$ of type $\hat c_i$ and each vertex $w$ of type $\hat a_i$. Then $\Delta_{\Lambda,\Lambda'}$ satisfies the labeled 4-cycle condition.
	\end{enumerate}
\end{prop}

\subsection{\texorpdfstring{$\widetilde C$}{tilde C}-cores and a Helly-type property}
\label{subsec:wtC core}
\begin{definition}
	\label{def:widetilde C core}
	An induced subdiagram $\Lambda'$ of a doubly marked diagram $\Lambda$ is a \emph{$\widetilde C$-core}, if $\Lambda'$ is either $\widetilde B_n$-like, or $\widetilde C_n$-like or $\widetilde D_n$-like. Write $\bar\Delta_{\Lambda,\Lambda'}$ for its subdivision from Definition~\ref{def:subdivision} or \ref{def:subdivisionD} in the first or third case, and for $\Delta_{\Lambda,\Lambda'}$ in the second case.
	In each case the vertex set of $\bar\Delta_{\Lambda,\Lambda'}$ is endowed with a partial order and we let $\tau(x)$ be defined as in Definition~\ref{def:subdivision} and Definition~\ref{def:subdivisionD} (if $\Lambda'=s_1\ldots s_{n+1}$ is $\widetilde C_n$-like, then $\tau(x)=i$ if $x$ is of type $\hat s_i$). An \emph{admissible partial order} on $(\bar\Delta_{\Lambda,\Lambda'})^0$ is either such a partial order, or the reverse of this partial order (in which case the $\tau$ value is also reversed). If one of the admissible partial orders on $(\bar\Delta_{\Lambda,\Lambda'})^0$ satisfies the conditions of Definition~\ref{def:wtClike}, so does the other.
	
	Given a vertex $s\in \Lambda'$, note that all vertices in $\Delta_{\Lambda,\Lambda'}$ of type $\hat s$ have the same $\tau$-value, which we defined to be $\tau(s)$.
	A vertex of $\bar\Delta_{\Lambda,\Lambda'}$ is \emph{fake}, if it is not a vertex of $\Delta_{\Lambda,\Lambda'}$, otherwise this vertex is \emph{real}. Fake vertices of $\bar\Delta_{\Lambda,\Lambda'}$ are barycenters of edges in $\Delta_{\Lambda}$, hence we can define their types as in Section~\ref{subsec:rel Artin complex}.
	
	Given a $\widetilde C$-core $\Lambda'\subset\Lambda$, a vertex $s\in \Lambda$ is \emph{$\Lambda'$-extremal} if the vertex $t\in \Lambda'$ closest to $s$ is a leaf vertex of $\Lambda'$. Such $s$ is  \emph{$\Lambda'$-maximal} (resp. \emph{$\Lambda'$-minimal}) if $\tau(t)$ achieves maximal (resp. minimal) value. The notion of $\Lambda'$-maximal or minimal depends on the choice of admissible partial order on $(\bar\Delta_{\Lambda,\Lambda'})^0$.
\end{definition}

A $\widetilde C$-core $\Lambda'$ of $\Lambda$ is \emph{robust} with respect to $\Delta_\Lambda$, if 
$\bar\Delta_{\Lambda,\Lambda'}$ is $\widetilde C$-like. If $\Delta_\Lambda$ is firm, then $\bar\Delta_{\Lambda,\Lambda'}$ is also locally determined (\cite[Lem 5.3]{hoda2026trees}). 

\begin{prop} (\cite[Prop 6.12]{hoda2026trees})
	\label{prop:3 convex sets}
Let $\Delta_\Lambda$ be a simplicial complex of type $S$ which is firm, regular, modeled on a doubly marked tree diagram $\Lambda$, and satisfies C$_5$. Let $\Lambda'$ be a $\wtC$-core that is robust with respect to $\Delta_\Lambda$, and fix an admissible partial order on $(\bar\Delta_{\Lambda,\Lambda'})^{(0)}$. Let $L\subseteq\Lambda$ be a linear subdiagram with $L\cap\Lambda'=\{t_1\}$ where $t_1$ is $\Lambda'$-minimal. Let $\alpha_1,\alpha_2,\alpha_3$ be vertices of $L\setminus\Lambda'$. Let $t'_1$ be the second $\Lambda'$-minimal vertex of $\Lambda'$, if it exists. Define a $B_m$-like or $D_m$-like subdiagram
	\[
	\Gamma'=
	\begin{cases}
		(\Lambda'\cup L)\setminus\{t'_1\}, & \text{if $t'_1$ exists},\\
		\Lambda'\cup L, & \text{otherwise}.
	\end{cases}
	\]
	Let $\Gamma$ be the component of $\Lambda\setminus\{t'_1\}$ containing $\Gamma'$. We require that $(\bar\Delta^*_{\Gamma,\Gamma'})^0$ is upward flag for each vertex $*$ of type $\hat t'_1$, with its partial order compatible with the partial order on $(\bar \Delta_{\Lambda,\Lambda'})^0$. If $t'_1$ does not exist, this additional assumption is empty. 
	
	For $1\leq i\leq 3$, let $x_i\in\Delta_\Lambda$ be a vertex of type $\hat\alpha_i$, and let $X_i$ be the full subcomplex of $\Delta_{\Lambda,\Lambda'}$ on vertices adjacent or equal to $x_i$. Suppose that, for every $i\in\mathbb Z/3\mathbb Z$, $X_i\cap X_{i+1}$ contains a vertex of $\bar\Delta_{\Lambda,\Lambda'}$, chosen not of type $\hat t'_1$ if $t'_1$ exists. Then
	\[
	X_1\cap X_2\cap X_3\neq\varnothing.
	\]
	 \end{prop}

\subsection{Convexity of certain subcomplexes}
\label{subsec:convex}

\begin{lem}(\cite[Lem 5.4]{hoda2026trees})
	\label{lem:5cycle}
	Let $\Delta_\Lambda$ be a simplicial complex of type $S$ modeled on a doubly marked  diagram $\Lambda$ which satisfies C$_5$. Let $\Lambda_0$ be  a $D_{n+1}$-like subdiagram with its vertices labeled as Figure~\ref{fig:BD} left. 
	
	Let $\bar\Delta_{\Lambda,\Lambda_0}$ be the $(b_1,b_2)$-subdivision of $\Delta_{\Lambda,\Lambda_0}$ and assume $(\bar\Delta_{\Lambda,\Lambda_0})^0$ is endowed with the partial order in Definition~\ref{def:subdivision} such that vertices of type $\hat b_1$ and $\hat b_2$ are minimal. 
	Assume $((\bar\Delta_{\Lambda,\Lambda_0})^0,\leq)$ is bowtie free and downward flag.
	
	Let $s$ be a vertex in $\Lambda$ such that $b_1$ is the vertex in $\Lambda_0$ that is closest to $s$. Let the vertex $x\in \Delta_\Lambda$ be of type $s$ and choose vertices $x_1\le x_2\ge x_3\le x_4$ in $\bar\Delta_{\Lambda,\Lambda_0}$. Assume $x\sim\{x_1,x_4\}$. Then either $x_1$ and $x_4$ are equal or adjacent in $\bar\Delta_{\Lambda,\Lambda_0}$, or $x\sim x_2$. 
\end{lem}

Recall that $x\sim y$ means $x$ and $y$ are contained in the same simplex of $\Delta_\Lambda$. For $x,y\in \bar\Delta_{\Lambda,\Lambda_0}$, $x\sim y$ does not necessarily mean they are adjacent in $\bar\Delta_{\Lambda,\Lambda_0}$. Also note that $s=b_1$ is allowed in the lemma.

\begin{lem}(\cite[Lem 5.5]{hoda2026trees})
	\label{lem:convex}
		Let $\Delta_\Lambda$ be a simplicial complex of type $S$ which is firm, regular, modeled on a doubly marked tree diagram $\Lambda$, and satisfies C$_5$. Let $\Lambda'$ be a $\widetilde C$-core that is robust with respect to $\Delta_\Lambda$. Let $s\in \Lambda$ be a vertex that is $\Lambda'$-extremal. Let $x\in \Delta_{\Lambda}$ be a vertex of type $\hat s$ and let $X$ be the full subcomplex of $\Delta_{\Lambda,\Lambda'}$ spanned by vertices that are adjacent or equal to $x$. Let $\bar X$ be the subcomplex of $\bar\Delta_{\Lambda,\Lambda'}$ corresponding to $X$. 

Then for any vertex $y\in \bar X$ with $x_1\le x_2\ge x_3\le x_4$ in $\lk^-(y,\bar\Delta_{\Lambda,\Lambda'})$ (or $\lk^+(y,\bar\Delta_{\Lambda,\Lambda'})$) such that $x_1,x_4$ are distinct non-adjacent vertices in $\bar X$, we have $x_3\in \bar X$ if $s$ is $\Lambda'$-maximal and $x_2\in \bar X$ if $s$ is $\Lambda'$-minimal.
\end{lem}

\begin{cor}(\cite[Cor 5.6]{hoda2026trees})
	\label{cor:convex}
	The following hold under the same assumptions as Lemma~\ref{lem:convex}:
	\begin{enumerate}
		\item  $\bar X$ is locally convex in $\bar \Delta_{\Lambda,\Lambda'}$ in the sense of Definition~\ref{def:local convex};
		\item if $y_1,y_2$ are vertices of $\bar X$ with a local normal form path $\omega$ in $\bar\Delta_{\Lambda,\Lambda'}$ from $y_1$ to $y_2$ with $y_2$ extremal, then $\omega\subset \bar X$;
		\item if $y_1,y_2$ are vertices of $\bar X$ such that $y_1$ and $y_2$ have a common upper bound (resp. lower bound) in $\bar\Delta_{\Lambda,\Lambda'}$, then the join (resp. meet) of $y_1$ and $y_2$ in $\bar\Delta_{\Lambda,\Lambda'}$ is contained in $\bar X$. 
	\end{enumerate}
\end{cor}

\section{BD-robust}
\label{sec:bd}

In this section we discuss a condition called BD-rosbut from \cite{hoda2026trees} and prove a key propagation property (Theorem~\ref{thm:BD-robust}).

\begin{definition}(\cite[Def 5.1]{hoda2026trees})
	\label{def:good}
	Let $\Lambda$ be a doubly marked diagram with $\Delta_\Lambda$ a complex modeled on $\Lambda$. We say $\Delta_\Lambda$ is \emph{BD-robust} if the following two conditions hold simultaneously for all $n\ge 2$:
	\begin{enumerate}
		\item (\emph{B}-robust) for any $B_n$-like subdiagram $\Lambda'$ with consecutive vertices $s_1\ldots s_n$ and $s_{n-1}s_n$ marked, $\Delta_{\Lambda,\Lambda'}$ is bowtie free and upward flag, where the partial order on vertices of $\Delta_{\Lambda,\Lambda'}$ is induced by $s_1<s_2<\cdots<s_n$.
		\item (\emph{D}-robust) for any $D_{n+1}$-like subdiagram $\Lambda'$ with $b_1,b_2\in \Lambda'$ as in Figure~\ref{fig:BD} left, the $(b_1,b_2)$-subdivision of $\Delta_{\Lambda,\Lambda'}$ is bowtie free and downward flag with respect to the partial order in Definition~\ref{def:subdivision}. Moreover, $\Delta_{\Lambda,\Lambda'}$ satisfies the labeled 4-cycle condition.
	\end{enumerate} 
\end{definition}

We say the diagram $\Lambda$ is \emph{$\widetilde C$-free} if it does not contain a $\widetilde C$-core.

\begin{thm}
	\label{thm:BD-robust}
	Let $\Delta_\Lambda$ be a simplicial complex modeled on  a doubly marked tree diagram $\Lambda$ which is firm, regular,  and satisfies C$_5$. Suppose that the following hold for each nonempty simplex $\sigma\subset \Delta_\Lambda$:
	\begin{enumerate}
		\item $\lk(\sigma,\Delta_\Lambda)$ is BD-robust;
		\item $\lk(\sigma,\Delta_\Lambda)$ satisfies the labeled 4-cycle condition.
	\end{enumerate}
Then $\Delta_\Lambda$ is BD-robust.
\end{thm}

\begin{proof}
By Proposition~\ref{prop:ori link0} and Proposition~\ref{prop:ori link2},
the assumptions of the theorem imply that every $\widetilde C$-core of
$\Lambda$ is robust. Let $\Phi_\Lambda$ denote the collection consisting of
all vertices of $\Lambda$ of valence at least $3$ and all marked edges. Since $\Lambda$ is not $\wtC$-free, we have
$\Phi_\Lambda \neq \emptyset$. 

\medskip
\noindent
\underline{Case 1}: Let $\Lambda_0=s_1\ldots s_n$ be a $B_n$-like subdiagram with $s_{n-1}s_n$ marked. We will show Definition~\ref{def:good} (1) holds. 
 As $\Lambda$ is not $\wtC$-free, $\Phi_\Lambda$ contains an element different from the edge $s_{n-1}s_n$.

We claim that there exists a $\wtC$-core $\Lambda' \subset \Lambda$ of type
$\wtC_n$ or $\widetilde B_n$, with anchor edge $s_{n-1}s_n$, such that either
$\Lambda_0 \subset \Lambda'$ or $s_1$ is $\Lambda'$-extremal.
Indeed, suppose first that $\Lambda_0$ contains another marked edge $e$. Then we take $\Lambda'$ to be the smallest subtree containing both
$e$ and $s_{n-1}s_n$. Next, suppose that $\Lambda_0$ contains no such edge but
contains an interior vertex $s$ whose valence in $\Lambda$ is at least $3$.
Let $B$ be the union of two edges incident to $s$: one lying on the path
$\Lambda_{ss_1}$ from $s$ to $s_1$, and the other containing a vertex outside
$\Lambda_0$. We then take $\Lambda'$ to be the smallest subtree containing
$B$ and $s_{n-1}s_n$.
Finally, suppose that $\Lambda_0$ contains no interior vertex of valence at
least $3$ in $\Lambda$ and contains exactly one marked edge.
Let $A \in \Phi_\Lambda$ be closest to the edge $s_{n-1}s_n$. If $A$ is an
edge, take $\Lambda'$ to be the smallest subtree containing $A$ and
$s_{n-1}s_n$. If $A$ is a vertex, choose vertices $t_1,t_2$ adjacent to $A$
such that
\[
d(t_i,s_{n-1}s_n)>d(A,s_{n-1}s_n), \qquad i=1,2,
\]
and take $\Lambda'$ to be the smallest subtree containing $t_1$, $t_2$, and
$s_{n-1}s_n$.

Let $\mathcal P$ be $\Delta^0_{\Lambda,\Lambda_0}$ equipped with the partial order such that vertices of type $\hat s_n$ are maximal. If $\Lambda_0\subset \Lambda'$, then $\mathcal P$ is bowtie free and upward flag by Lemma~\ref{lem:big lattice}. Now assume $s_1$ is $\Lambda'$-extremal. Assume without loss of generality that $s_1$ is $\Lambda'$-minimal. See Figure~\ref{fig:bd robust} (I) - (IV) for all possibilities of positions of $\Lambda_0$ and $\Lambda'$, with the thickened subdiagrams being $\Lambda'$ and edge labeled by ``$\ge 4$'' are marked.
	
		\begin{figure}[h]
		\centering
		\includegraphics[scale=0.9]{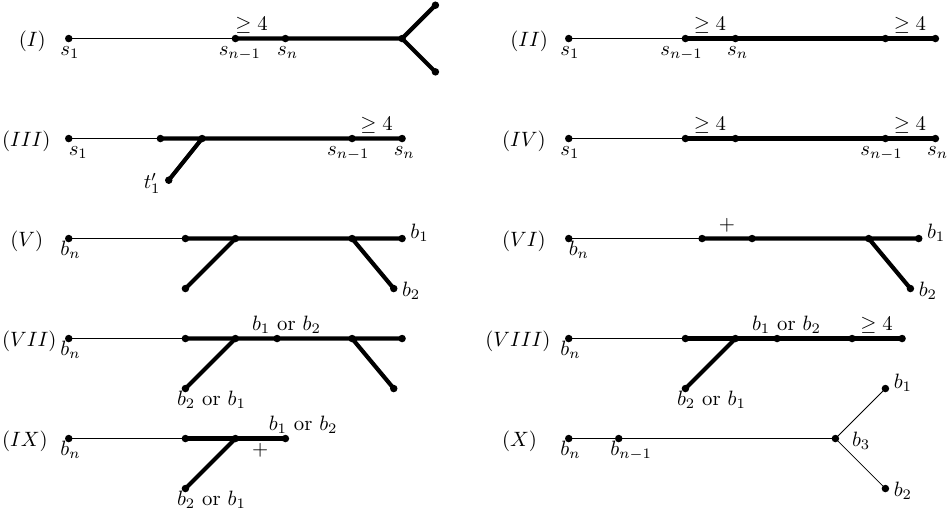}
		\caption{The thickened subdiagram is $\Lambda'$. In (I)-(IV), we allow $s_1$ to be a terminal vertex of $\Lambda'$. In (V)-(IX), we allow $b_n$ to be a terminal vertex of $\Lambda'$.}
		\label{fig:bd robust}
	\end{figure}
	
We now show $\mathcal P$ is bowtie free. We first treat the cases of Figure~\ref{fig:bd robust} (III) and (IV). We will verify $\mathcal P$ satisfies the assumptions of Lemma~\ref{lem:bowtie free criterion}. Indeed, the first two assumptions of this lemma follows from Assumption 2, Lemma~\ref{lem:4wheel} and Lemma~\ref{lem:link}. Given $p,q\in \mathcal P$ of type $\hat s_1$, let $X_p$ and $X_q$ be the full subcomplexes spanned by vertices of $\Delta_{\Lambda,\Lambda'}$ that are adjacent or equal to $p$ and $q$. Given maximal elements $z_1,z_2$ of $\mathcal P$ in $X_p\cap X_q$. Let $\bar\Delta_{\Lambda,\Lambda'}$ be as in Section~\ref{subsec:wtC core}. Then $z_1$ and $z_2$ are also maximal vertices of $\bar\Delta_{\Lambda,\Lambda'}$.
Corollary~\ref{cor:convex}, Proposition~\ref{prop:existence and uniqueness} and Proposition~\ref{prop:convex subcomplex} imply that the normal form path $\omega$ in $\bar\Delta_{\Lambda,\Lambda'}$ from $z_1$ and $z_2$ is contained in $X_p\cap X_q$. If $\omega$ does not contain vertices of type $\hat t'_1$, with $t'_1$ as in Figure~\ref{fig:bd robust} (III), then $\omega$ gives the desired admissible path in Lemma~\ref{lem:bowtie free criterion} (3). If $z_i\in\omega$ is of type $\hat t'_1$, then we view $pz_{i-1}q z_{i+1}$ as in $\Delta^{z_i}_{\Lambda\setminus\{t'_1\}}$. As $\Delta^{z_i}_{\Lambda\setminus\{t'_1\}}$ satisfies labeled 4-cycle condition, by Lemma~\ref{lem:4wheel}, we can replace $z_i$ by $z'_i\in \mathcal P$ such that $z'_i\sim\{p,q\}$ and $z'_i$ is comparable to $\{z_{i-1},z_{i+1}\}$ in $\mathcal P$. After all such replacements, Lemma~\ref{lem:bowtie free criterion} (3) is satisfied.

If we are in Figure~\ref{fig:bd robust} (I) or (II), then $\Lambda_0$ is contained in a longer linear subdiagram $\Lambda^+_0$ from $s_1$ to a maximal vertex of $\Lambda'$. The argument in previous paragraph shows that $\Delta_{\Lambda,\Lambda^+_0}$ is bowtie free, hence $\Delta_{\Lambda,\Lambda_0}$ is bowtie free.

It remains to show $\mathcal P$ is upward flag. By Lemma~\ref{lem:upward flag criterion} and Assumption 1, it suffices to verify Lemma~\ref{lem:upward flag criterion} (3). Given $\{x_1,x_2,x_3\}\subset\mathcal P$ which is pairwise upper bounded, let $x_{ij}$ be a upper bound for $x_i$ and $x_j$ in $\mathcal P$. We can assume $x_{ij}$ is a maximal element in $\mathcal P$. Let $X_i$ be the full subcomplex of $\Delta_{\Lambda,\Lambda'}$ spanned by vertices that are adjacent or equal to $x_i$. Then Proposition~\ref{prop:3 convex sets} implies $X_1\cap X_2\cap X_3\neq\emptyset$.  Take a vertex $z$ of $\Delta_\Lambda$ in such intersection. If $z\in \mathcal P$, then we are done. If $z\notin \mathcal P$, by considering $x_ix_{ij}x_jz$ ($i\neq j$) and apply C$_4$, there is a vertex $x'_{ij}$ of the same type as $x_{ij}$ with $x'_{ij}\sim \{x_i,x_j,z\}$. Suppose $z$ has type $\hat s_z$. So $\{x_1,x_2,x_3\}$ are pairwise upper bounded in $\Delta^z_{\Lambda\setminus\{s_z\},\Lambda_0}$, hence they have a common upper bound in $\mathcal P$ by Assumption 1.

\medskip
\noindent
\underline{Case 2: 	$\Lambda_0$ is a $D_n$-like subdiagram with its vetices labeled as Figure~\ref{fig:bd robust} (X).} \linebreak
We now show Definition~\ref{def:good} (2) holds.
We first treat $n=3$. If $b_1b_3$ and $b_2b_3$ are plain edges, then $\Lambda_0$ is a $\Lambda$-atomic $D_3$-like subdiagram in the sense defined in the beginning of \cite[Sec 5.1]{hoda2026trees}. By \cite[Thm 5.15 and Def 5.1]{hoda2026trees}, Definition~\ref{def:good} (2) holds for $\Lambda_0$. If one edge of $\Lambda_0$ is marked, then $\Lambda_0$ is also $B_3$-like, and Definition~\ref{def:good} (2) holds by Case 1 and Lemma~\ref{lem:d3 upward flag}. 

Now assume $n=4$. Due to the symmetry of the diagram $\Lambda_0$, we need to check Definition~\ref{def:good} (2) on $(b_1,b_2)$-subdivision, $(b_1,b_3)$-subdivision, and $(b_2,b_3)$-subdivision of $\Delta_{\Lambda,\Lambda_0}$. If all edges of $\Lambda_0$ are plain, then $\Lambda_0$ is a $\Lambda$-atomic $D_4$-like subdiagram in the sense defined in the beginning of \cite[Sec 5.1]{hoda2026trees}. By \cite[Thm 5.15 and Def 5.1]{hoda2026trees}, Definition~\ref{def:good} (2) holds for $\Lambda_0$. 

It remains to consider either  $n=4$ and one of  $b_3b_1,b_3b_2,b_3b_4$ are marked, or $n\ge 5$. In the latter case the symmetry in the previous paragraph does not present.  We first choose a $\wtC$-core $\Lambda'$ as follows. If one of $b_3b_1,b_3b_2,b_3b_4$ are marked, then $\Lambda'$ is defined to be the $\widetilde B_3$-like subdiagram which is the union of these three edges. There are two situations, depending on the relative position between $b_n$ and the anchored edge of $\Lambda'$, see Figure~\ref{fig:bd robust} (IX) and (VI), where the edge labeled $+$ are anchored (when $n=4$, the symmetry mentioned above is accounted for by considering both possibilities). Now assume these three edges are plain, in which case $n\ge 5$. If $b_3$ has valence $\ge 4$ in $\Lambda$, let $\Lambda'$ be the $\widetilde D_4$-like subdiagram which is a union of these three edges together with one extra edge incident to $b_3$, see Figure~\ref{fig:bd robust} (V) (the segment between the two branching vertices is allowed to be trivial). If $b_3$ has valence $3$, then there is another element $\Phi_\Lambda$ which is different from $b_3$. By a similar argument as the claim in Case 1, we can find a $\wtC$-core $\Lambda'$ such that either $\Lambda_0\subset \Lambda'$, or $\Lambda_0\cap \Lambda'$ contain a tripod and $b_1$ is $\Lambda'$-extremal. In the former case, due to the lack of symmetry in $n\ge 5$, Definition~\ref{def:good} (2) follows from Proposition~\ref{prop:propagation} and Proposition~\ref{prop:propagation2}. 
The latter case corresponds to Figure~\ref{fig:bd robust} (V)-(VIII). In summary, it remains to consider Figure~\ref{fig:bd robust} (V)-(IX).

Let $\mathcal P$ be the vertex set of the $(b_1,b_2)$-subdivision of
$\Delta_{\Lambda,\Lambda_0}$, equipped with the partial order opposite to
that of Definition~\ref{def:subdivision}. It suffices to prove that
$\mathcal P$ is bowtie free and upward flag. Indeed, this implies that
$\Delta_{\Lambda,\Lambda_{b_1b_n}}$ and
$\Delta_{\Lambda,\Lambda_{b_2b_n}}$ are bowtie free, where
$\Lambda_{b_ib_n}$ denotes the path from $b_i$ to $b_n$. Moreover,
$\Delta_{\Lambda,b_1b_3b_2}$ is bowtie free by the $D_3$-like case discussed above.
Lemma~\ref{lem:4wheel} therefore implies that
$\Delta_{\Lambda,\Lambda_0}$ satisfies the labeled $4$-cycle condition.

The cases corresponding to Figure~\ref{fig:bd robust}(V) and (VI) are
almost identical to Case~1. The only difference arises in 
bowtie freeness of $\mathcal P$: when replacing $z_i$ by $z_i'$, we use Lemma~\ref{lem:subdivision bowtie free} to conclude that the portion
of $\mathcal P$ contained in
$\Delta_{\Lambda\setminus\{t_1'\}}$ is bowtie free.

The cases corresponding to Figure~\ref{fig:bd robust}(VII)--(IX) require a
different argument. In these cases, Proposition~\ref{prop:3 convex sets}
does not apply, because it assumes that $X_i\cap X_j$ contains a vertex  type is different from $\hat t_1'$ whenever $t_1'$ exists. However,
Figure~\ref{fig:bd robust}(VII)--(IX) correspond to
\cite[Figure~3 (3)-(5)]{hoda2026trees} under
\cite[Assumption~5.7]{hoda2026trees}. It follows from
\cite[Cor~5.12]{hoda2026trees} that $\mathcal P$ is bowtie free and
upward flag. That corollary relies on
\cite[Prop~5.10]{hoda2026trees}, which is a variant of
Proposition~\ref{prop:3 convex sets}.
\end{proof}

\section{\'Etendard conditions}

\label{sec:etendard}

In this section we introduce the \'etendard conditions and prove basic properties.

\begin{definition}
    \label{def:almost colinear}
    We say an ordered triple of vertices $(t_1,t_2,t_3)$ of a forest diagram $\Lambda$ is \emph{almost colinear} if $t_1\neq t_i$ for $i=2,3$ and one of the following hold:
    \begin{enumerate}
        \item $t_2$ lies on the path $\Lambda_{t_1t_3}$ from $t_1$ to $t_3$; or,
        \item $t_2\notin \Lambda_{t_1t_3}$, but $t_2$ is adjacent to a vertex in $\Lambda_{t_1t_3}\setminus\{t_3\}$.
    \end{enumerate}
    In the first case, let $t_2' = t_2$.
    In the second case, let $t_2'$ be the (unique) vertex of $\Lambda$ on the path from $t_1$ to $t_3$ with $d(t_2,t_2') = 2$ and $d(t_3,t_2') < d(t_3,t_2)$.
\end{definition}

We do not exclude $t_2=t_3$ in Definition~\ref{def:almost colinear}.

\begin{definition} \label{def:etendard}
    Suppose $\Lambda$ is a forest diagram, with an almost colinear triple $T = (t_1,t_2,t_3)$ of vertices of $\Lambda$. Let $\Lambda'$ be the smallest subtree of $\Lambda$ containing $\{t_1,t_2,t'_2\}$. Then $\Lambda'$ is either a linear subdiagram (when $t_2=t'_2$) or a $D_m$-like subdiagram for $m\ge 3$.
    Define $\bar\Delta_{\Lambda,\Lambda'}$ to be $\Delta_{\Lambda,\Lambda'}$ in the former case and endow $(\bar\Delta_{\Lambda,\Lambda'})^0$ with the partial order such that vertices of type $\hat t_1$ are minimal; and define $\bar\Delta_{\Lambda,\Lambda'}$ to be the $(t_2,t'_2)$-subdivision of $\Delta_{\Lambda,\Lambda'}$ in the latter case and endow $(\bar\Delta_{\Lambda,\Lambda'})^0$ with the partial order which is opposite to Definition~\ref{def:subdivision}. Let $\mathcal P=((\bar\Delta_{\Lambda,\Lambda'})^0,\leq)$.
    We say that $\Delta_\Lambda$ is \emph{$T$-\'etendard} if for every triple of vertices $\{v_1,v_2,v_3\} \subseteq \bar\Delta_{\Lambda,\Lambda'}$ such that
    \begin{enumerate}
        \item the pair $\{v_1,v_2\}$ and the pair $\{v_2,v_3\}$ admit common upper bounds in $\mathcal P$, and
 \item there exists a vertex $u$ satisfying one of the following:
        \begin{enumerate}
            \item[(a)] $u\in\mathcal P$ is a common upper bound of
            $\{v_1,v_3\}$; or
            \item[(b)] $u\in\Delta_\Lambda$ has type $\hat t$ for some
            $t\in\Lambda_{t_1t_3}\setminus\Lambda'$ and
            $u\sim\{v_1,v_3\}$,
        \end{enumerate}
    \end{enumerate}
then either  $u\sim v_2$ or $\{v_1,v_2,v_3\}$ have a common upper bound in $\mathcal P$.

We say $\Delta_\Lambda$ is \emph{weakly $T$-\'etendard} if the above condition is only required to hold when all of $v_1,v_2,v_3$ are vertices of type $\hat t_1$.
\end{definition}

\begin{remark}
    \label{rmk:component etendard}
In Definition~\ref{def:etendard}, note that $t_1$, $t_2$, and $t_3$ are contained in the same connected component $\Gamma$ of $\Lambda$. Suppose $\Delta_\Lambda$ is modeled on $\Lambda$. Then \eqref{eq:join} implies that $\Delta_\Lambda$ is $T$-\'etendard if and only if the join factor $\Delta_{\Lambda,\Gamma}$ is $T$-\'etendard.
\end{remark}

\begin{remark}
    \label{rmk:upward flag}
If $\Delta_\Lambda$ is $T$-\'etendard, then $\mathcal P$ in Definition~\ref{def:etendard} is upward flag.
\end{remark}

\begin{definition}
    \label{def:leq}
Let $\Lambda$ be a forest diagram. Given two almost colinear triples $(t_1,t_2,t_3)$ and $(s_1,t_2,s_3)$, we define $(s_1,t_2,s_3)\le (t_1,t_2,t_3)$ if $t_1\le s_1\le t'_2\le s_3\le t_3$ with respect to the linear order on $\Lambda_{t_1t_3}$ with $t_1$ minimal and $t_3$ maximal and $t'_2$ as in Definition~\ref{def:almost colinear}. Note that if $\Delta_\Lambda$ is $(t_1,t_2,t_3)$-\'etendard, then $\Delta_\Lambda$ is $(s_1,t_2,s_3)$-\'etendard.
\end{definition}

\begin{lem}
    \label{lem:5cycle etendard}
    Let $\Lambda,\Lambda',t'_2,\mathcal P$ and $T=(t_1,t_2,t_3)$ be as in Definition \ref{def:etendard}. Suppose $t_2\neq t'_2$. Let $t_4$ be a vertex in $\Lambda$ such that $t_2$ is contained in the path from $t_1$ to $t_4$, see Figure~\ref{fig:56} (I). Let $x_1x_2y_3y_4y_5$ be a generalized 5-cycle in $\Delta_\Lambda$ such that $x_1$ is of type $\hat t_4$, $x_2$ is of type $\hat t_3$, and $y_3,y_4,y_5$ are elements of $\mathcal P$ with $y_3\le y_4\ge y_5$. 
    Suppose $\Delta_\Lambda$ is modeled on $\Lambda$ and satisfies C$_5$.
    
    Suppose $\Lambda$ is $T$-\'etendard and $\mathcal P$ is bowtie free. Then either $x_1\sim y_3$ or $x_2\sim y_5$. 
\end{lem}

    \begin{figure}[h]
    \centering
    \includegraphics[scale=0.96]{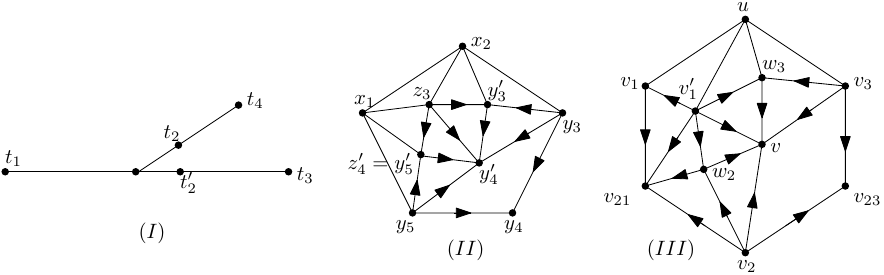}
    \caption{}
    \label{fig:56}
\end{figure}

\begin{proof}
    Let $\tau$ be the rank function on $\mathcal P$. See Figure~\ref{fig:56} (II) for the following discussion.
We argue by contradiction, assuming we can find a counterexample which maximizes the value of $\tau(y_3)+\tau(y_5)$.  By C$_5$, there is a generalized 6-cycle $x_2y_3y_4y_5z_4z_3$ such that $x_1\sim\{z_4,z_3\}$ and $z_i$ has the same type as $y_i$ for $i=3,4$. In particular, $y_3\le y_4\ge y_5\le z_4\ge z_3$ in $\mathcal P$. Let $z'_4$ be the join of $\{y_5,z_3\}$ in $\mathcal P$. Then $z'_4\sim x_1$ by Lemma~\ref{lem:4cycle diagonal} applied to $x_1z_3z'_4y_5$.  

As $\Delta_\Lambda$ is $T$-\'etendard, either $x_2\sim y_5$ which is impossible by our choice of $y_3,y_5$, or there exists $y'_4\in \mathcal P$ which is a common upper bound for $\{y_5,z_3,y_3\}$. As $z'_4$ is the join of $\{z_3,y_5\}$ in $\mathcal P$, $y'_4\ge z'_4$. Let $y'_3$ be the join of $\{z_3,y_3\}$ in $\mathcal P$. Then $y'_3\le y'_4$. By the same argument as before using Lemma~\ref{lem:4cycle diagonal}, we have $y'_3\sim x_2$. Define $y'_5=z'_4$. Then $x_1x_2y'_3y'_4y'_5$ is again a generalized 5-cycle satisfying the assumptions of the lemma. By construction $\tau(y'_i)\ge \tau(y_i)$ for $i=3,5$. If $y'_3=y_3$, as $z_3$ and $y_3$ have the same type, we have $z_3=y'_3=y_3$, hence $x_1\sim y_3$, contradiction. Assume $y'_3\neq y_3$, hence $\tau(y'_3)+\tau(y'_5)>\tau(y_3)+\tau(y_5)$. By the choice of $\{y_3,y_5\}$, we know that either $x_1\sim y'_3$ or $x_2\sim y'_5$. In the latter case, if $y'_5=z'_4$ is not of type $\hat t_2$, then we deduce from $x_2\sim y'_5\ge y_5$ and Lemma~\ref{lem:transitive} that $x_2\sim y_5$; if $y'_5$ is of type $\hat t_2$, then $y'_4=z'_4$ as $y'_4\ge z'_4$. We deduce from $x_1\sim y'_4\ge y_3$ and Lemma~\ref{lem:transitive} that $x_1\sim y_3$, contradiction. The case of $x_1\sim y'_3$ can be treated similarly.
\end{proof}

\begin{lem}
    \label{lem:etendard reduction}
    Let $\Lambda,\Lambda',t'_2,\mathcal P$, and $T$ be as in Definition \ref{def:etendard}. Let $s$ be the vertex in the path from $t_1$ to $t_3$ that is adjacent to $t_1$. We assume $s\neq t'_2$.
     Suppose that
    \begin{enumerate}
        \item $\mathcal P$ is bowtie free;
        \item $\Delta_\Lambda$ is weakly $T$-\'etendard; and
        \item $\Delta^*_{\Lambda\setminus\{t_1\}}$ is $(s,t_2,t_3)$-\'etendard for each vertex $*$ of type $\hat t_1$.
    \end{enumerate}
If $\Delta_\Lambda$ is modeled on $\Lambda$ and satisfies C$_5$, then $\Delta_\Lambda$ is $T$-\'etendard.
\end{lem}

\begin{proof}
The poset $\mathcal P$ is upward flag by Lemma~\ref{lem:upward flag criterion} and the above assumptions.
Take $\{v_1,v_2,v_3\}$ satisfying conditions 1 and 2 in Definition~\ref{def:etendard}. For $i=1,3$, let $v_{2i}$ be a common upper bound of $\{v_2,v_i\}$ in $\mathcal P$.
It suffices to consider the case that $u$ is of type $\hat t$ with $t\notin \Lambda'$. We will only explain how to reduce from the case where exactly one of $\{v_1,v_2,v_3\}$ is not of type $\hat t_1$ to Assumption 2. The more general case can be treated similarly. We assume without loss of generality that $v_1$ is not of type $\hat t_1$. See Figure~\ref{fig:56} (III) for the following discussion.

If $v_1$ is of type $\hat t_2$ or $\hat t'_2$, then $v_1\ge v_2$ in $\mathcal P$. Hence $v_1\ge v_2\le v_{23}\ge v_3$. By Lemma~\ref{lem:5cycle}, either $v_1\sim v_3$, in which case $v_1$ is a common upper bound for $\{v_1,v_2,v_3\}$, or $u\sim v_2$. Now we assume $v_1$ is not of type $\hat t_2$ or $\hat t'_2$. Let $v'_1$ such that $v_1\sim v'_1$ and $v'_1$ is of type $\hat t_1$. Then $v'_1\le v_1\le v_{21}$. By Lemma~\ref{lem:transitive}, $u\sim v'_1$. We assume $v'_1\neq v_3$, otherwise $v_{21}$ is a common upper bound for $\{v_1,v_2,v_3\}$. We also assume $v'_1\neq v_2$, otherwise $u\sim v_2$.
By Assumption 2, either $u\sim v_2$, or $\{v'_1,v_2,v_3\}$ have a common upper bound $v\in \mathcal P$. We can assume $v$ has type $\hat t_2$ or $\hat t'_2$. For $i=2,3$, let $w_i$ be the join of $v'_1$ and $v_i$ in $\mathcal P$. Then $v_{12}\ge w_2\le v\ge w_3$. By Lemma~\ref{lem:4cycle diagonal}, $w_3\sim u$.

As $v'_1\notin \{v_2,v_3\}$, $v'_1\neq w_i$ for $i=2,3$. So we can view $v_1uw_3vw_2v_{21}$ as in $\Delta^{v'_1}_{\Lambda\setminus\{t_1\}}$. By Assumption 3, either  $\{v_1,w_2,w_3\}$ have a common upper bound in $\mathcal P$, which is also a common upper bound for $\{v_1,v_2,v_3\}$; or $u\sim w_2$. If $w_2$ is not of type $\hat t_2$ or $\hat t'_2$, then Lemma~\ref{lem:transitive} implies $u\sim v_2$. If $w_2$ is of type $\hat t_2$ or $\hat t'_2$, then we deduce from $v_{21}\ge w_2\le v$ that $v_{12}=v$, hence $v$ is a common upper bound for $\{v_1,v_2,v_3\}$.
\end{proof}

Let $T=(t_1,t_2,t_3)$ be as before. Let $t_m$ be the vertex in the path $\Lambda_{t_2t_1}$ from $t_2$ to $t_1$ that is adjacent to $t_2$. We label consecutive vertices in the path $\Lambda_{t_1t_m}$ as $t_1=s_1,s_2,\ldots,s_k=t_m$. It is possible that $t_1=t_m$, in which case $k=1$.

\begin{cor}
    \label{cor:etendard criterion}
Let $\Lambda,\Lambda',T,\mathcal P$ be as in Definition~\ref{def:etendard}. Suppose that
\begin{enumerate}
    \item $\mathcal P$ is bowtie free;
    \item $\Delta_\Lambda$ is weakly $T$-\'etendard;
    \item for any $1\le i<k$, $\Delta^*_{\Lambda\setminus\{s_i\}}$ is weakly $(s_{i+1},t_2,t_3)$-\'etendard for each vertex $*$ of type $\hat s_i$.
\end{enumerate} 
Suppose $\Delta_\Lambda$ is modeled on $\Lambda$ and satisfies C$_5$. Then $\Delta_\Lambda$ is $T$-\'etendard.
\end{cor}

\begin{proof}
Let $\{v_1,v_2,v_3\}$ be as in Definition~\ref{def:etendard}. Let $v_{12}$ (resp. $v_{23}$) be a common upper bound for $v_1$ and $v_2$ (resp. $v_2$ and $v_3$) in $\mathcal P$. Let $u$ be either a common upper bound for $\{v_1,v_3\}$ in $\mathcal P$ or the element in Definition~\ref{def:etendard} (2). We can assume without loss of generality that $v_{12}$ and $v_{23}$ have type $\hat t_2$ or $\hat t'_2$, and $u$ has type $\hat t_2$, $\hat t'_2$ or $\hat t$ with $t\in \Lambda_{t_1t_3}\setminus\Lambda'$.

We claim that each link at a vertex of type $\hat s_{k-1}$ is $(s_k,t_2,t_3)$-\'etendard (when $k=1$, the claim concerns $\Delta_\Lambda$ itself). We only treat the case of $t_2\notin \Lambda_{t_1t_3}$ - the other case is similar and easier. 
Let $\mathcal P_{k-1}$ be the sub-poset of $\mathcal P$ made of all elements that are bigger than a given element of type $\hat s_{k-1}$ (let $\mathcal P_{k-1}=\mathcal P$ when $k=1$). Then $\mathcal P_{k-1}$ is bowtie free by Assumption (1). By Lemma~\ref{lem:upward flag criterion}, $\mathcal P_{k-1}$ is upward flag - indeed, Lemma~\ref{lem:upward flag criterion} (3) holds since $\Delta^*_{\Lambda\setminus\{s_{k-1}\}}$ is weakly $(s_k,t_2,t_3)$-\'etendard, and Lemma~\ref{lem:upward flag criterion} (2) holds since the barycentric subdivision of $\Delta^*_{\Lambda\setminus\{s_{k-1}\},t_2t'_2}$ is a graph of girth 8, implying any 6-cycle in this graph is degenerate.

It remains to consider when $u$ has type $\hat t$. Moreover, by Assumption (3) (or Assumption (2) when $k=1$), we can assume at least one of $\{v_1,v_2,v_3\}$ is of type $\hat t_2$ or $\hat t'_2$ or $\hat t_2\hat t'_2$.

If $v_1$ is of type $\hat t'_2$ or $\hat t_2$, then $v_1=v_{12}$. Hence $v_1\ge v_2\le v_{23}\ge v_3$. As $\mathcal P_{k-1}$ is upward flag and $t\in \Lambda_{t_1t_3}\setminus\Lambda'$, by Lemma~\ref{lem:5cycle} (applied to $uv_1v_2v_{23}v_3$), either $v_3$ and $v_1$ are comparable in $\mathcal P_{k-1}$, which implies $v_1$ is a common upper bound for $\{v_1,v_2,v_3\}$ in $\mathcal P_{k-1}$; or $u\sim v_2$. If $v_1$ is of type $\hat t'_2\hat t_2$, then $v_1$ is the midpoint of an edge of $\Delta_\Lambda$ that contains $v_{12}$. Hence $u\sim v_{12}$. As $v_{12}\ge v_2\le v_{23}\ge v_3$, by Lemma~\ref{lem:5cycle} (applied to $uv_{12}v_2v_{23}v_3$), either $v_3$ and $v_{12}$ are comparable, which implies $v_{12}$ is a common upper bound for $\{v_1,v_2,v_3\}$ in $\mathcal P_{k-1}$; or $u\sim v_2$. By symmetry, the cases of $v_3$ being one of types $\hat t_2,\hat t'_2$ or $\hat t_2\hat t'_2$ are identical.

If $v_2$ is of type $\hat t'_2$ or $\hat t_2$, then $v_{12}=v_2=v_{23}$, hence $v_2$ is a common upper bound for $\{v_1,v_2,v_3\}$ in $\mathcal P_{k-1}$. Suppose $v_2$ is of type $\hat t_2\hat t'_2$. Then either $v_{12}=v_{23}$, which can be handled as before; or $v_{12}\sim v_{23}$ with one having type $\hat t_2$ and another having type $\hat t'_2$. Assume without loss of generality that $v_{12}$ has type $\hat t_2$. As $v_{12}\ge v_1$, the possibilities of types of $v_1$ are $\{\hat t_2,\hat t_2\hat t'_2,\hat s_k\}$. By Lemma~\ref{lem:transitive}, we have $u\sim v_{12}$ in each possibility, and we finish as in the previous paragraph. This finishes the proof of the claim.

The claim implies the $k=1$ case of the corollary, and implies the $k=2$ case by Lemma~\ref{lem:etendard reduction}. Now assume $k>2$.
Next we show  the link of each vertex $w$ of type $\hat s_{k-2}$ is $(s_{k-1},t_2,t_3)$-\'etendard by using Lemma~\ref{lem:etendard reduction} with $\Delta_\Lambda$ in the lemma replaced by $\Delta^w_{\Lambda\setminus\{s_{k-2}\}}$, which still satisfies C$_5$ by Lemma~\ref{lem:C_k link inherit}. Assumptions 1 and 2 of Lemma~\ref{lem:etendard reduction} follows from Assumptions 1 and 3 of this corollary. 
Take $z\in \Delta^w_{\Lambda\setminus\{s_{k-2}\}}$ of type $\hat s_{k-1}$. Let $\Gamma$ is the connected component of $\Lambda\setminus\{s_{k-1}\}$ containing $\{s_k,t_2,t_3\}$. Then $$\lk(z,\Delta^w_{\Lambda\setminus\{s_{k-2}\}})=\lk(w,\Delta^z_{\Lambda\setminus\{s_{k-1}\}}).$$ As $s_{k-1}$ separates  $s_{k-2}$ from $\Gamma$, by \eqref{eq:join}, $\Delta^z_{\Lambda\setminus\{s_{k-1}\},\Gamma}$ is common join factor of $\Delta^z_{\Lambda\setminus\{s_{k-1}\}}$ and $\lk(w,\Delta^z_{\Lambda\setminus\{s_{k-1}\}})$.
By Remark~\ref{rmk:component etendard}, $\Delta^z_{\Lambda\setminus\{s_{k-1}\}}$ is $(s_k,t_2,t_3)$-\'etendard implies that $\lk(z,\Delta^w_{\Lambda\setminus\{s_{k-2}\}})$ is $(s_k,t_2,t_3)$-\'etendard. So Lemma~\ref{lem:etendard reduction} (3) holds. Now the corollary follows by repeatedly applying Lemma~\ref{lem:etendard reduction} in a similar way finitely many times.
\end{proof}

\begin{cor}
    \label{cor:deg ac triple}
Let $\Lambda,\Lambda',T,\mathcal P,t'_2$ be as in Definition~\ref{def:etendard} and Definition~\ref{def:almost colinear} such that $t_2\notin \Lambda_{t_1t_3}$ and $t_2$ and $t_1$ are adjacent. Assume in addition that
    \begin{enumerate}
        \item $\Delta_{\Lambda,\Lambda_{t_2t_3}}$ is bowtie free;
        \item $\mathcal P$ is upward flag;
        \item for any 6-cycle $x_1x_2x_3x_4x_5x_6\subset \Delta_\Lambda$ of type $\hat t_1\hat t'_2\hat t_1\hat t\hat t_1\hat t'_2$ with $t\in \Lambda_{t'_2t_3}\setminus\{t'_2\}$, either $\{x_1,x_3,x_5\}$ have a common upper bound in $\mathcal P$, or $x_1\sim x_4$.
    \end{enumerate}
Suppose $\Delta_\Lambda$ is modeled on $\Lambda$ and satisfies C$_5$. Then $\Delta_\Lambda$ is $T$-\'etendard.
\end{cor}

\begin{proof}
We show the assumptions of Corollary~\ref{cor:etendard criterion} are satisfied for $(t_1,t_2,t_3)$. Note that Corollary~\ref{cor:etendard criterion} (3) is empty in this case. Corollary~\ref{cor:etendard criterion} (1) follows from Lemma~\ref{lem:subdivision bowtie free} and Assumption 1. By Assumption 2, to verify Corollary~\ref{cor:etendard criterion} (2), it suffices to consider a 6-cycle $x_1x_2x_3x_4x_5x_6$ in $\Delta_\Lambda$ with $\{x_1,x_3,x_5\}$ having type $\hat t_1$, $\{x_2,x_6\}$ having type $\hat t_2$ or $\hat t'_2$ and $x_4$ having type $\hat t$ with $t\in \Lambda_{t'_2t_3}\setminus\{t'_2\}$. We need to show either $x_1\sim x_4$, or $\{x_1,x_3,x_5\}$ have a common upper bound in $\mathcal P$. The case of both $x_2$ and $x_6$ having type $\hat t'_2$ follows from Assumption 3. 
 Now assume exactly one of $\{x_2,x_6\}$, say $x_2$, has type $\hat t'_2$. Lemma~\ref{lem:transitive} implies $x_6\sim x_2$ and $x_6\sim x_4$. Let $\mathcal P_{t_3t_2}$ be $\Delta^0_{\Lambda,\Lambda_{t_3t_2}}$, endowed with the partial order such that vertices of type $\hat t_3$ are minimal. Then $x_3$ and $x_6$ are common upper bounds for $\{x_2,x_4\}$ in $\mathcal P_{t_3t_2}$. By Assumption 1 and Lemma~\ref{lem:posets}, $x_2$ and $x_4$ have join $z$ in $\mathcal P_{t_3t_2}$.
 As $x_3$ covers $x_2$ in $\mathcal P_{t_3t_2}$, we have either $z=x_3$, in which case $x_3\sim x_6$ and $x_6$ is a common upper bound for $\{x_1,x_3,x_5\}$; or $z=x_2$, in which case $x_4\sim x_2$, hence $x_4\sim x_1$ by Lemma~\ref{lem:transitive}. Lastly we assume both $\{x_2,x_6\}$ are of type $\hat t_2$. Then $x_4\sim\{x_2,x_6\}$ by Lemma~\ref{lem:transitive}. Then $x_1$ and $x_4$ are common lower bounds for $\{x_2,x_6\}$ in $\mathcal P_{t_3t_2}$. We assume $x_2\neq x_6$ (otherwise we are done). As both $x_2$ and $x_6$ cover $x_1$ in $\mathcal P_{t_3t_2}$, $x_1$ is the meet of $x_2$ and $x_6$ (Lemma~\ref{lem:posets}). So $x_1\sim x_4$.
\end{proof}

\section{Corner Lemmas}
\label{sec:corner}
Throughout this section, $\Delta_\Lambda$ is a firm, regular simplicial complex of type $S$, modeled on a doubly marked tree diagram $\Lambda$, and satisfies C$_5$. We will (implicitly) be using \cite[Lem 5.1]{hoda2026trees}, which states that for each simplex $\sigma$ of type $\widehat T$, $\Delta^{\sigma}_{\Lambda\setminus T}$ is firm, regular, modeled on $\Lambda\setminus T$, and satisfies C$_5$. The same holds for $\Delta^\sigma_\Pi$ where $\Pi$ is any connected component of $\Lambda\setminus T$.

Let $\Lambda'\subset \Lambda$ be a $\wtC$-core.   We fix an admissible partial order on $(\Delta^0_{\Lambda,\Lambda'})^0$. Let $\mathcal P=(\bar\Delta^0_{\Lambda,\Lambda'},\leq)$.

\subsection{Some preparatory lemmas}

\begin{lem}
	\label{lem:simplex}
	Suppose $\Lambda'\subset\Lambda$ be as above. Let $\alpha,\beta$ be two vertices of $\Lambda$ with the former being $\Lambda'$-minimal, and the later being $\Lambda'$-maximal. 	Let $x_\alpha$ and $x_\beta$ be two adjacent vertices in $\Delta_\Lambda$ of type $\hat\alpha,\hat\beta$ respectively.
	
	 Given a vertex $p\in \bar\Delta_{\Lambda,\Lambda'}$ with $p\sim \{x_\alpha,x_\beta\}$. Let $\mathcal P^+(p,x_\beta,x_\alpha)$ be the collection of maximal element $q\in\mathcal P$ such that $q\ge p$ and $q\sim\{x_\beta,x_\alpha\}$. Let $\mathcal P^-(p,x_\beta,x_\alpha)$ be the collection of minimal element $q\in \mathcal P$ such that $q\le p$ and $q\sim\{x_\beta,x_\alpha\}$. Then $\mathcal P^+(p,x_\beta,x_\alpha)\neq\emptyset$ and $\mathcal P^-(p,x_\beta,x_\alpha)\neq\emptyset$. 
\end{lem}

\begin{proof}
The lemma follows by considering a top dimensional simplex in $\Delta_\Lambda$ containing $\{p,x_\alpha,x_\beta\}$.
\end{proof}

\begin{lem}
	\label{lem:4-cycle replace}
		Suppose $\Lambda,\Lambda',\alpha,\beta,x_\alpha$ and $x_\beta$ be as in Lemma~\ref{lem:simplex}.
		Suppose that for each nonempty simplex $\sigma$ of $\Delta_\Lambda$, $\lk(\sigma,\Delta_\Lambda)$ satisfies the labeled 4-cycle condition. Let $z_1,z_2,y$ be vertices of $\bar\Delta_{\Lambda,\Lambda'}$ with $x_\alpha\sim z_1\sim z_2\sim x_\beta$ and $y\sim\{z_1,z_2,x_\alpha,x_\beta\}$. Suppose either $z_1\le z_2<y$ or $y<z_1\le z_2$, then there exists vertex $\bar y\in \bar\Delta_{\Lambda,\Lambda'}$ with $z_1\le \bar y\le z_2$ and $\bar y\sim\{x_\alpha,x_\beta\}$.
\end{lem}

\begin{proof}
	We only treat the case $z_1\le z_2<y$ as the other case is similar. If $y$ is not of type $\hat t'_n$, then Lemma~\ref{lem:transitive} and $x_\beta\sim y>z_2$ implies that $x_\beta\sim z_2$, and the lemma follows by taking $\bar y=z_2$. For the rest of the discussion, we assume $y$ is of type $\hat t'_n$.
	
	We first consider the case that $z_2$ is a vertex of $\Delta_\Lambda$. Let $\Lambda''$ be the linear subdiagram of $\Lambda$ from $\alpha$ to $\beta$ unless $z_1$ is of type $\hat t'_1$, in which case $\Lambda''$ is the linear subdiagram from $t'_1$ to $\beta$. Then we can view $x_\beta$ and $z_2$ as vertices in $\Delta^y_{\Lambda\setminus\{t'_n\},\Lambda''}$. We consider the partial order on $(\Delta^y_{\Lambda\setminus\{t'_n\},\Lambda''})^0$ such that vertices of type $\hat\beta$ are maximal.
	As $\Delta^y_{\Lambda\setminus\{t'_n\}}$ satisfies the labeled 4-cycle condition, $\Delta^y_{\Lambda\setminus\{t'_n\},\Lambda''}$ is bowtie free by Lemma~\ref{lem:4wheel}. The existence of $z_1$ and choice of $\Lambda''$ imply $x_\beta$ and $z_2$ have a common lower bound in $\Delta^0_{\Lambda\setminus\{t'_n\},\Lambda''}$. Lemma~\ref{lem:posets} implies $x_\beta$ and $z_2$ have a meet $\bar y$ in $(\Delta^y_{\Lambda\setminus\{t'_n\},\Lambda''})^0$. Then $\bar y\le z_2$ in $\mathcal P$. By applying Lemma~\ref{lem:4cycle diagonal} to $x_\alpha x_\beta \bar y z_2$, $\bar y\sim x_\alpha$. Similarly, $\bar y\sim z_1$, hence $z_1\le \bar y$ in $\mathcal P$. 
	
	Now assume $z_2$ is not a vertex of $\Delta_\Lambda$. Then either $\tau(z_2)=2$ and $z_2$ is the midpoint of an edge of $\Delta_\Lambda$, in which case $x_\alpha\sim z_1$ and the claim follows by taking $\bar y=z_1$; or $\tau(z_2)=n-1$ and $z_2$ is the midpoint of $yy'$ in $\Delta_{\Lambda}$ with $\tau(y')=n$. We repeat the previous paragraph with the role of $z_2$ replaced by $y'$ to find $\bar y$ with $z_1\le\bar y\le y'$ in $\mathcal P$ and $\bar y\sim\{x_\alpha,x_\beta\}$. As $\bar y\sim y$ by construction, we know $\bar y\le z_2$.
\end{proof}

\begin{assumption}
	\label{assum:corner1}
	Suppose $\Lambda$ is a tree diagram, with a $\widetilde C$-core $\Lambda'\subset\Lambda$.
	Let $\alpha,\beta$ be two vertices of $\Lambda$ with the former being $\Lambda'$-minimal, and the later being $\Lambda'$-maximal (we allow $\alpha$ and $\beta$ to be leaf vertices of $\Lambda'$). For vertices $s,t$ of $\Lambda$, let $\Lambda_{st}$ be the line segment from $s$ to $t$. Suppose $\tau$ takes value between $1$ and $n$. If $\Lambda'\setminus\Lambda_{\alpha\beta}$ has a vertex with $\tau$-value 1 (resp. $n$), then such vertex is unique and is denoted by $t'_1$ (resp. $t'_n$). We define $\bar t_n\in \Lambda$ such that $\bar t_n=t'_n$ if $t'_n$ exists, and $\bar t_n=t_n$ otherwise. Similarly we define $\bar t_1$.
	We assume that
	\begin{enumerate}
		\item for each nonempty simplex $\sigma$ in $\Delta_\Lambda$, $\lk(\sigma,\Delta_\Lambda)$ satisfies the labeled 4-cycle condition and it is BD-robust;
		\item if $t'_1$ exists, then  $\Delta^*_{\Lambda\setminus\{t'_1\}}$ is $(\alpha, \bar t_n,\beta)$-\'etandard for each $\ast$ of type $\hat t'_1$;
		\item if $t'_n$ exists, then  $\Delta^*_{\Lambda\setminus\{t'_n\}}$ to be $(\beta, \bar t_1,\alpha)$-\'etandard for each $\ast$ of type $\hat t'_n$;
		\item for each vertex $*$ of type $\hat t_1$, $\Delta^*_{\Lambda\setminus\{t_1\}}$ is $(t'_1, \bar t_n,\beta)$-\'etandard if $t'_1$ exists, and is $(t_2,\bar t_n,\beta)$-\'etandard with $t_2\in \Lambda'$ otherwise, with $t_2\in \Lambda'$ adjacent to $t_1$;
		\item for each vertex $*$ of type $\hat t_n$, $\Delta^*_{\Lambda\setminus\{t_n\}}$ is $(t'_n, \bar t_1,\alpha)$-\'etandard if $t'_n$ exists, and is $(t_{n-1},\bar t_1,\alpha)$-\'etandard otherwise, with $t_{n-1}\in \Lambda'$  adjacent to $t_n$;
	\end{enumerate}
	
	Let $x_\alpha,x_\beta$ be two adjacent vertices of type $\hat \alpha,\hat \beta$ respectively. Let $X_\alpha$ be the full subcomplex of $\Delta_{\Lambda,\Lambda'}$ spanned by vertices adjacent or equal to $x_\alpha$. Let $\bar X_\alpha$ be the subcomplex of $\bar\Delta_{\Lambda,\Lambda'}$ associated with $X_\alpha$. Similarly we define $\bar X_\beta$ and $X_\beta$. As $x_\alpha$ and $x_\beta$ are adjacent in $\Delta_\Lambda$, by considering a maximal simplex of $\Delta_\Lambda$ containing the edge $x_\alpha x_\beta$, we know that $\bar X_\beta\cap \bar X_\alpha$ contains at least one extremal vertex of $\bar\Delta_{\Lambda,\Lambda'}$.
\end{assumption}

\begin{lem}
	\label{lem:robust}
Under Assumption~\ref{assum:corner1}, the $\widetilde C$-core $\Lambda'$ is robust with respect to $\Delta_\Lambda$. Moreover, $\bar\Delta_{\Lambda,\Lambda'}$ is locally determined.
\end{lem}

\begin{proof}
The first statement a consequence of Assumption~\ref{assum:corner1} (1), Proposition~\ref{prop:ori link0} and Proposition~\ref{prop:ori link2}. The moreover part follows from	\cite[Lem 5.3]{hoda2026trees}.
\end{proof}

If $t'_1$ exists, let $\Lambda_\alpha$ be the smallest subtree of $\Lambda$ containing $\alpha$ and vertices of $\Lambda'\setminus\{t'_1\}$. Then $\Lambda_\alpha$ is either $B_m$-like or $D_m$-like. Let $\mathcal P_\alpha$ be the vertex set of $\Delta_{\Lambda,\Lambda_\alpha}$ or its $(t_n,t'_n)$-subdivision, endowed with the partial order such that vertices of type $\hat \alpha$ are minimal. If $t'_n$ exists, let $\Lambda_\beta$ be the smallest subtree of $\Lambda$ containing $\beta$ and vertices of $\Lambda'\setminus\{t'_n\}$. We define $\mathcal P_\beta$ in a symmetric way such that vertices of type $\hat \beta$ are minimal.

\begin{lem}
	\label{lem:generalized 6-cycle}
Suppose Assumption~\ref{assum:corner1} holds true.
\begin{enumerate}
	\item Take $y\in \mathcal P$ and $\{y_i\}_{i=1}^5$ in $\mathcal P$ such that  $x_\beta\sim\{y_1,y,y_5\}$, $y<y_i$ for $1\le i\le 5$ and $y_1\le y_2\ge y_3\le y_4\ge y_5$.
	Then either $\{y_1,y_3,y_5\}$ have a common upper bound in $\mathcal P$, or $x_\beta\sim y_3$.
	\item Take $y\in \mathcal P$ of type $\hat t'_1$ and $\{y_i\}_{i=1}^5\in \mathcal P_\alpha$ such that  $x_\beta\sim\{y_1,y,y_5\}$, $y\sim y_i$ and $y\neq y_i$ for $1\le i\le 5$, and $y_1\le y_2\ge y_3\le y_4\ge y_5$.
	Then either $\{y_1,y_3,y_5\}$ have a common upper bound in $\mathcal P_\alpha$, or $x_\beta\sim y_3$.
		\item Take $y\in \mathcal P$ and $\{y_i\}_{i=1}^5$ in $\mathcal P$ such that  $x_\alpha\sim\{y_1,y,y_5\}$, $y>y_i$ for $1\le i\le 5$ and $y_1\ge y_2\le y_3\ge y_4\le y_5$.
	Then either $\{y_1,y_3,y_5\}$ have a common lower bound in $\mathcal P$, or $x_\alpha\sim y_3$.
\item 	Take $y\in \mathcal P$ of type $\hat t'_n$ and $\{y_i\}_{i=1}^5$ in $\mathcal P_\beta$ such that  $x_\alpha\sim\{y_1,y,y_5\}$, $y>y_i$ for $1\le i\le 5$ and $y_1\le y_2\ge y_3\le y_4\ge y_5$.
	Then either $\{y_1,y_3,y_5\}$ have a common upper bound in $\mathcal P_\beta$, or $x_\alpha\sim y_3$.
\end{enumerate}
\end{lem}

\begin{proof}
For Assertion 1, if $\tau(y)>1$, take $y'\in \mathcal P$ with $\tau(y')=1$ and $y'<y$. Then Lemma~\ref{lem:transitive} implies assumptions of first assertion hold with $y$ replaced by $y'$. So assume $\tau(y)=1$. Moreover, up to replacing $y_2,y_4$ by bigger elements in $\mathcal P$, we assume $y_2,y_4$ are maximal in $\mathcal P$. In particular, $y_2,y_4$ are not fake vertices of $\bar\Delta_{\Lambda,\Lambda'}$. 

Suppose $y$ is of type $\hat t_1$. If $y_i$ is of type $\hat t_1\hat t'_1$, then let $y'_i$ be the unique vertex of type $\hat t'_1$ in $\Delta_\Lambda$ such that $y_i$ is the midpoint of the edge $yy'_i$. If $y_i$ is not of type $\hat t_1\hat t'_1$, let $y'_i=y_i$. Then we view $y'_1y_2y'_3y_4y'_5$ and $x_\beta$ as vertices or midpoints of edges in $\lk(y,\Delta_\Lambda)= \Delta^y_{\Lambda\setminus \{t_1\}}$. By Assumption~\ref{assum:corner1} (4), either $\{y'_1,y'_3,y'_5\}$ has common upper bound $z\in \mathcal P$, or $x_\beta\sim y'_3$. In the former case, as $z\ge y$, we know $z\ge \{y_1,y_3,y_5\}$; in the latter case, as $x_\beta\sim y$, we know $x_\beta\sim y_3$. If $y$ is of type $\hat t'_1$, then we define $y'_i$ similarly, view $y'_1y_2y'_3y_4y'_5$ and $x_\beta$ as vertices or midpoint of edges in $\lk(y,\Delta_\Lambda)\cong \Delta^y_{\Lambda\setminus \{t'_1\}}$ and apply Assumption~\ref{assum:corner1} (2). This proves Assertion 1. 

Other assertions of the lemma can be proved similarly. Note that Assertions 1 and 2 require only Assumption~\ref{assum:corner1} (1) (2) and (4); and Assertions 3 and 4 require only Assumption~\ref{assum:corner1} (1), (3) and (5).
\end{proof}

\begin{lem}
	\label{lem:2stepin}
Suppose Assumption~\ref{assum:corner1} holds. Let $\bar X=\bar X_\alpha$ or $\bar X_\beta$.
 Let $w_kw_{k-1}\cdots w_1$ be a normal form path in $\bar\Delta_{\Lambda,\Lambda'}$ from $w_k$ to $w_1$ with $w_k,w_1$ being extremal vertices in $\bar X$ and $k\ge 3$. Suppose either $\bar X=\bar X_\alpha$ and $w_k$ is maximal in $\mathcal P$, or $\bar X=\bar X_\beta$ and $w_k$ is minimal in $\mathcal P$. Let $w''_{k''}w''_{k''-1}\cdots w''_1$ be a normal form path in $\bar\Delta_{\Lambda,\Lambda'}$ from $w''_{k''}$ to $w''_1$ with $d(w''_{k''},w_k)\le 2$ and $w''_1=w_1$. Then $w''_{k-2}\in \bar X$.
\end{lem}
\begin{proof}
	We assume $k>3$, otherwise there is nothing to prove. We only treat the case $\bar X=\bar X_\alpha$, $w_k$ is maximal in $\mathcal P$ and $d(w''_{k''},w_k)=2$ -- the other case is similar.
	Let $w'_{k'}$ be a vertex of $\bar\Delta_{\Lambda,\Lambda'}$ that is adjacent to each of $\{w''_{k''},w_k\}$, and let $w'_{k'}w'_{k'-1}\cdots w'_1$ be the normal form path from $w'_{k'}$ to $w'_1$, whose existence is guaranteed by Proposition~\ref{prop:existence and uniqueness}. As $w_k$ is maximal, $w_k>w'_{k'}<w''_{k''}$. By Lemma~\ref{lem:strip}, $w_i\ge w'_i\le w''_i$ whenever these vertices are defined. If $w'_{k-2}=w_{k-2}$, then $x_\alpha\sim w'_{k-2}$. As $w_k>w_{k-1}<w_{k-2}$, we have $w'_{k-1}<w'_{k-2}$, in particular, $w'_{k-2}$ is not type $\hat t'_1$. As $x_\alpha\sim w'_{k-2}\le w''_{k-2}$, Lemma~\ref{lem:transitive} implies that $x_\alpha\sim w''_{k-2}$, as desired. If $w'_{k-2}\neq w_{k-2}$, we consider
	\begin{center}
		$x_\alpha w_{k-1}w'_{k-1}w'_{k-2}w'_{k-3}w_{k-2}$ around $w_{k-2}$.
	\end{center}
	By Lemma~\ref{lem:generalized 6-cycle}, either $x_\alpha\sim w'_{k-2}$ in which case we finish as before, or $\{w_{k-1},w_{k-3}\}$ has a common lower bound $w\in \mathcal P$. Hence $w_k>w_{k-1}\ge w\le w_{k-3}$, contradicting that $w_kw_{k-1}w_{k-2}w_{k-3}$ is geodesic.
\end{proof}

\subsection{The first corner lemma}
\label{subsec:corner1}
\begin{lem}
	\label{lem:corner1}
	Under Assumption~\ref{assum:corner1}, let $(u_1,u_2,u_3)$ be three extremal vertices in $\bar\Delta_{\Lambda,\Lambda'}$ such that $u_1,u_2\in \bar X_\alpha$ and $u_2,u_3\in \bar X_\beta$. Suppose $u_1\notin \bar X_\beta$. Assume that $u_2$ is chosen so as to minimize the quantity
	\begin{equation}
		\label{eq:ds0}
		d(u_1,u_2)+d(u_2,u_3),
	\end{equation}
	among all extremal vertices $u_2\in \bar X_\alpha\cap \bar X_\beta$, where $d$ denotes the path metric on the $1$-skeleton of $\bar\Delta_{\Lambda,\Lambda'}$ with unit edge lengths. 
	
	Let $\omega=y_1y_2\cdots y_k$ be a geodesic path from $u_2$ to $u_3$ contained in $\bar X_\beta$. Then the following hold:
	\begin{enumerate}
		\item If $\tau(u_2)=1$, then either $d(u_1,y_2)>d(u_1,u_2)$, or $k= 3$ and $d(u_1,y_1)=d(u_1,y_2)=d(u_1,y_3)$, or $k\ge 4$ and $d(u_1,y_1)=d(u_1,y_2)=d(u_1,y_3)<d(u_1,y_4)$.
		\item If $\tau(u_2)=n$, then either $d(u_1,y_2)>d(u_1,u_2)$, or $k=2$ and $d(u_1,y_2)< d(u_1,u_2)$, or $k\ge 3$ and $d(y_1,u_1)>d(y_2,u_1)<d(y_3,u_1)$, or $k=3$ and $d(y_1,u_1)=d(y_2,u_1)=d(y_3,u_1)$, or $k\ge 4$ and $d(y_1,u_1)=d(y_2,u_1)=d(y_3,u_1)<d(y_4,u_1)$.
	\end{enumerate}
\end{lem}

	\begin{figure}[h]
	\centering
	\includegraphics[scale=1]{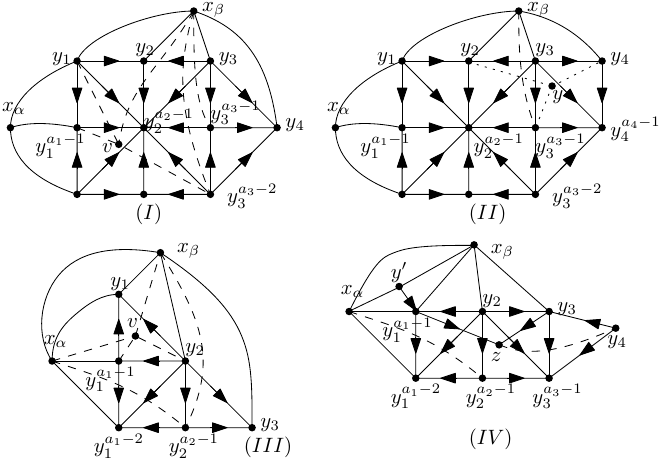}
	\caption{}
	\label{fig:corner1}
\end{figure}

\begin{proof}
	For each $i$, let $y^{a_i}_{i}y^{a_i-1}_{i}\cdots y^1_{i}$ be the local normal form path form $y_i=y^{a_i}_{i}$ to $y^1_{i}=u_1$ ($a_i=d(y_i,u_1)+1$), whose existence is guaranteed by Proposition~\ref{prop:existence and uniqueness} and Lemma~\ref{lem:robust}. This path is also a normal form path, hence is geodesic.

	\medskip
	\noindent
	\underline{Case 1: $\tau(u_2)=1$.} It follows that $y_2>y_1=u_2$. 
	
	\smallskip
	\noindent
	\underline{Case 1.1: $d(u_1,y_2)<d(u_1,u_2)$.} Then $y^{a_1-1}_1\le y_2$ as $y^{a_1}_1y^{a_1-1}_1\cdots y^{1}_1$ is in normal form (Definition~\ref{def:normal}). As $u_2<y^{a_1-1}_1$, $\tau(y^{a_1-1}_1)>1$. By $x_\alpha\sim y^{a_1-1}_1$, $y^{a_1-1}_1\le y_2$ and Lemma~\ref{lem:transitive}, we obtain $x_\alpha\sim y_2$. Take $y'_2\in \mathcal P^+(y_2,x_\alpha,x_\beta)$ (Lemma~\ref{lem:simplex}). Then $y'_2\in \bar X_\alpha\cap\bar X_\beta$. As $y_2>y_3$ and $y_2>y^{a_2-1}_2$ (the latter follows from that $y^{a_1-1}_1$ and $y_2$ are connected to $u_1$ via up-down paths of the same length, $y^{a_1-1}_1>y^{a_1-2}_1$ and $u_1$ is extremal), we know $y'_2>y_3$ and $y'_2>y^{a_2-1}_2$. Hence $d(y'_2,u_3)\le d(u_2,u_3)-1$ and $d(y'_2,u_1)\le d(u_2,u_1)-1$. Thus replacing $u_2$ by $y'_2$ decreases \eqref{eq:ds0}.
	
	\medskip
	\noindent
	\underline{Case 1.2: $d(u_1,y_2)=d(u_1,u_2)$.} As $y_1<y^{a_1-1}_1$, and $y_1,y_2$ are connected to $u_1$ by up-down paths of the same length, we obtain $y_2<y^{a_2-1}_2$. Thus $y_2$ is not extremal and $k\ge 3$. Note that $d(y_3,u_1)=d(y_2,u_1)$ -- indeed, $y_3<y_2<y^{a_2-1}_2$ implies that $d(y_3,u_1)\le d(y_2,u_1)$, and $y_2y^{a_2-1}_2\cdots y^1_2$ being in normal form rules out $d(y_3,u_1)=d(y_2,u_1)-1$.
	We assume $k\ge 4$, hence $y_4$ exists. 
	
See Figure~\ref{fig:corner1} (I) for the following discussion.	If $d(y_4,u_1)<d(y_3,u_1)$, then $y_2<y^{a_2-1}_2\ge y^{a_3-1}_3\le y_4$ by Lemma~\ref{lem:strip}. By looking at $y_2 y^{a_2-1}_2  y^{a_3-1}_3 y_4 x_\beta$ in $\lk(y_3,\Delta_\Lambda)$ and applying Lemma~\ref{lem:5cycle} (and Assumption~\ref{assum:corner1} (1)), we know either $y_2$ and $y_4$ are adjacent in $\bar\Delta_{\Lambda,\Lambda'}$ or $x_\beta\sim y^{a_3-1}_3$. The former is impossible as $\omega$ is geodesic. If $y^{a_3-1}_3=y^{a_2-1}_2$, then $y^{a_2-1}_2\sim \{x_\alpha,x_\beta\}$ and replacing $u_2$ by an element in $\mathcal P^+(y^{a_2-1}_2,x_\alpha,x_\beta)$ decreases \eqref{eq:ds0}. If $y^{a_3-1}_3<y^{a_2-1}_2$, then $y^{a_3-1}_3$ is not of type $\hat t'_n$ and Lemma~\ref{lem:transitive} implies $x_\beta\sim y^{a_3-2}_3$ (note that $y^{a_3-2}_3$ exists as $x_\beta\sim y^{a_3-1}_3$ and we are assuming $u_1\notin \bar X_\beta$). As $y^{a_2-1}_2$ is a common upper bound for $\{u_2,y^{a_3-2}_3\}$, by Lemma~\ref{lem:big lattice}, $\{u_2,y^{a_3-2}_3\}$ has the join $v$ in $\mathcal P$. As $\Lambda'$ is a robust $\wtC$-core with respect to $\Delta_\Lambda$, Lemma~\ref{lem:convex} and Corollary~\ref{cor:convex} (3)  implies that $v\sim x_\beta$. As $d(v,u_1)=d(u_1,u_2)-1$ and $y^{a_1}_1y^{a_1-1}_1\cdots y^{1}_1$ is a normal form, $y^{a_1-1}_1\le v$. So $v\sim \{x_\alpha,x_\beta\}$. Replacing $u_2$ by an element in $\mathcal P^+(v,x_\alpha,x_\beta)$ decreases \eqref{eq:ds0}.

	Now assume $d(y_4,u_1)=d(y_3,u_1)$. See Figure~\ref{fig:corner1} (II) for the following discussion. Then $y_4<y^{a_4-1}_4$, and $y^{a_3-1}_3\le y^{a_4-1}_4$ by Lemma~\ref{lem:strip}. Consider 
	\begin{center}
		$x_\beta y_2y^{a_2-1}_2y^{a_3-1}_3y^{a_4-1}_4y_4$ around $y_3$.
	\end{center}
By Lemma~\ref{lem:generalized 6-cycle}, either $x_\beta\sim y^{a_3-1}_3$, in which case we can decrease \eqref{eq:ds0} as before, or $\{y_2,y_4,y^{a_3-1}_3\}$ has a common upper bound $y$ in  $\mathcal P$. Then $y_1<y_2\le y\ge y_4$, contradicting that $y_1y_2y_3y_4$ is a geodesic. Thus we must have $d(y_4,u_1)>d(y_3,u_1)$.
	
	\medskip
	\noindent
	\underline{Case 2: $\tau(u_2)=n$.}
	
	\smallskip
	\noindent
	\underline{Case 2.1:  $d(u_1,y_2)<d(u_1,y_1)$.} See Figure~\ref{fig:corner1} (III). As $y^{a_1}_1y^{a_1-1}_1\cdots y^1_1$ is a normal form, $y_2\le y^{a_1-1}_1$. Note that $a_1\ge 3$, otherwise $u_1\in \bar X_\beta$. By Lemma~\ref{lem:2stepin},  $x_\alpha\sim y^{a_2-1}_2$. We assume $y_2\neq y^{a_1-1}_1$, otherwise $y_2\sim \{x_\alpha,x_\beta\}$ and we replace $u_2$ by an element in $\mathcal P^-(y_2,x_\alpha,x_\beta)$ to decrease \eqref{eq:ds0}.
	
By Lemma~\ref{lem:4-cycle replace}, there is a vertex $v\in \bar\Delta_{\Lambda,\Lambda'}$ such that $v\sim\{x_\alpha,x_\beta\}$ and $y_2\le v\le y^{a_1-1}_1$. 
Now we replace $y^{a_1-1}_1$ by $v$. It is still true that $y^{a_1-1}_1\sim\{x_\alpha,x_\beta\}$ and $y_2\le y^{a_1-1}_1\le y^{a_1-2}_1$. By previous paragraph, we can still assume $y_2<y^{a_1-1}_1$.

	Suppose $y_3$ exists. 
	Next we prove $d(y_3,u_1)>d(y_2,u_1)$. If $d(y_3,u_1)<d(y_2,u_1)$, then considering $x_\beta y^{a_1-1}_1y^{a_1-2}_1y^{a_2-1}_2y_3$, viewed as in $\lk(y_2,\Delta_\Lambda)$ (note that $y_2\neq y^{a_1-1}_1$), we deduce from Lemma~\ref{lem:5cycle} and Assumption~\ref{assum:corner1} (1) that either $y^{a_1-1}$ and $y_3$ are comparable in $\mathcal P$, or $x_\beta\sim y^{a_2-1}_2$. 
	
	In the former case, $y_3\le y^{a_1-1}$ would imply $y_3\le u_2$, contradicting that $\omega$ is geodesic. If $y_3>y_{a^-1-1}$, then a vertex in $\mathcal P^-(y^{a_1-1},x_\alpha,x_\beta)$ has distance at most $d(u_2,u_1)$ from $u_1$ and at most $d(u_2,u_3)-1$ from $u_3$, contradiction.
	
It remains to consider $x_\beta\sim y^{a_2-1}_2$. 
	Take $w\in \mathcal P^+(y^{a_2-1}_2,x_\alpha,x_\beta)$.
Then $y^{a_2-1}_2\le w$. 
	As $y_2\le y^{a_2-1}_2\ge y^{a_2-2}_2$ by parity,
	$y^{a_2-2}_2\le w$. Thus $d(w,u_1)\le d(u_2,u_1)-2$. On the other hand, $$d(w,u_3)\le d(w,y^{a_2-1}_2)+d(y^{a_2-1}_2,y_3)+d(y_3,y_k)\le d(u_2,u_3).$$ So replacing $u_2$ by $w$ decreases \eqref{eq:ds0}.

	Now suppose $d(y_3,u_1)=d(y_2,u_1)$. See Figure~\ref{fig:corner1} (IV) for the following. Then $y_2<y_3<y^{a_3-1}_3$ (note that $u_1\nsim x_\beta$ implies $y^{a_2-1}_2$ exists, hence $y^{a_3-1}_3$ exists). As $y_3$ is not extremal, $y_4$ exists. By considering 
	\begin{center}
		$y^{a_1-1}_1x_\beta y_3y^{a_3-1}_3y^{a_2-1}_2y^{a_1-2}_1$ around $y_2$
	\end{center}
	(recall that $y^{a_1-1}_1\neq y_2$) and Lemma~\ref{lem:generalized 6-cycle}, we know either $x_\beta\sim y^{a_2-1}_2$, in which case we finish as before; or there is a vertex $z$ of $\bar\Delta_{\Lambda,\Lambda'}$ with $z\ge y_3$ and $z\ge y^{a_1-1}_1$ in $\mathcal P$. Thus $z\ge y_3>y_4$. Take $y'\in \mathcal P^-(y^{a_1-1}_1,x_\alpha,x_\beta)$. Then $y'\le y^{a_1-1}_1\le z$. It follows that $d(y',y_4)\le 2$, hence $d(y',u_3)\le d(u_2,u_3)-1$. On the other hand, $$d(y',u_1)\le d(y',y^{a_1-1}_1)+d(y^{a_1-1}_1,u_1)=1+d(u_1,u_2)-1=d(u_1,u_2).$$ So replacing $u_2$ by $y'$ decreases \eqref{eq:ds0}.
	
	\medskip
	\noindent
	\underline{Case 2.2: $d(y_2,u_1)=d(y_1,u_1)$.}
	As $y_1>y^{a_1-1}_1$, $y_2>y^{a_2-1}_2$. As $y_2$ is not extremal, $y_3$ exists. We argue as the beginning of Case 1.2 to deduce $d(y_3,u_1)= d(y_2,u_1)$. We assume $y_4$ exists, otherwise there is nothing to prove. If $d(y_4,u_1)<d(y_3,u_1)$, then $y_4<y^{a_3-1}_3$. Lemma~\ref{lem:strip} implies that $y^{a_1-1}_1\ge y^{a_2-1}_2\le y^{a_3-1}_3$. As $\tau(y_2)\neq n$, $x_\beta\sim y_2\ge y^{a_2-1}_2$ and Lemma~\ref{lem:transitive} implies $x_\beta\sim y^{a_2-1}_2$.
	We replace $y^{a_3-1}_3$ by the join of $\{y^{a_2-1}_2,y_4\}$ in $\mathcal P$. Then we still have $y_3>y^{a_3-1}_3<y^{a_3-2}_3$, moreover, Corollary~\ref{cor:convex} (3) implies that $x_\beta\sim y^{a_3-1}_3$. Lemma~\ref{lem:transitive} implies that $x_\beta\sim y^{a_1-1}_1$ unless $u_2$ is of type $\hat t'_n$, in which case we can replace $y^{a_1-1}_1$ by $v$ as in the beginning of Case 2.1 so we still have $x_\beta\sim y^{a_1-1}_1$ and $y^{a_2-1}_2\le y^{a_1-1}_1\le y^{a_1-2}_1$. Now we repeat the argument in Case 2.1, with the role of $y_2$ in Case 2.1 replaced by $y^{a_2-1}_2$, to deduce a contradiction. If $d(y_4,u_1)=d(y_3,u_1)$, then $y_3>y_4>y^{a_4-1}_4$. 
	As $\tau(y_4)\neq n$, Lemma~\ref{lem:transitive} implies that $x_\beta\sim y^{a_4-1}_4$, and we deduce a contradiction by the same argument as before, with $y^{a_4-1}_4$ playing the role of $y_4$ in the $d(y_4,u_1)<d(y_3,u_1)$ case. So $d(y_4,u_1)>d(y_3,u_1)$.
\end{proof}

\begin{remark}
	\label{rmk:corner1 exchange}
	Later we might apply Lemma~\ref{lem:corner1} with roles of $\alpha$ and $\beta$ exchanged, in which case the roles of $\tau(u_2)=1$ and $\tau(u_2)=n$ in the conclusion are also exchanged.
\end{remark}

\subsection{The second corner lemma}

\label{subsec:corner2}

\begin{lem}
	\label{lem:corner2}
		Let $\alpha$ be a vertex of $\Lambda$ which is $\Lambda'$-minimal. Let $x_2$ and $x_3$ be two vertices in $\Delta_\Lambda$ of type $\hat \alpha$. Let $X_i$ be the full subcomplex of $\Delta_{\Lambda,\Lambda'}$ spanned by vertices that are adjacent to $x_i$ for $i=2,3$. Let $\bar X_i$ be the subcomplex of $\bar\Delta_{\Lambda,\Lambda'}$ associated with $X_i$. Assume that $\bar X_2\cap \bar X_3$ contains at least one extremal vertex of $\bar\Delta_{\Lambda,\Lambda'}$. We also require all items in Assumption~\ref{assum:corner1} holds true.

Let $(u_1,u_2,u_3)$ be three extremal vertices in $\bar\Delta_{\Lambda,\Lambda'}$ such that $u_1,u_2\in \bar X_2$ and $u_2,u_3\in \bar X_3$. Suppose $u_1\notin \bar X_3$. Assume that $u_2$ is chosen so as to minimize the quantity
	\begin{equation}
		\label{eq:ds1}
		d(u_1,u_2)+d(u_2,u_3),
	\end{equation}
	among all extremal vertices $u_2\in \bar X_2\cap \bar X_3$.
	Let $\omega=y_1y_2\cdots y_k$ be a geodesic path from $u_2$ to $u_3$ contained in $\bar X_3$. Then the following hold:
	\begin{enumerate}
		\item If $\tau(u_2)=1$, then  $d(u_1,y_2)>d(u_1,u_2)$.
		\item If $\tau(u_2)=n$, then either $d(u_1,y_2)>d(u_1,u_2)$, or $k=2$ and $d(u_1,y_2)< d(u_1,u_2)$, or $k\ge 3$ and $d(y_1,u_1)>d(y_2,u_1) <d(y_3,u_1)$ and $y_2$ is of type $\hat t'_1$, or $k= 3$ and $d(y_1,u_1)=d(y_2,u_1)=d(y_3,u_1)$, or $k\ge 4$ and $d(y_1,u_1)=d(y_2,u_1)=d(y_3,u_1)<d(y_4,u_1)$.
	\end{enumerate}
\end{lem}

	\begin{figure}[h]
	\centering
	\includegraphics[scale=1]{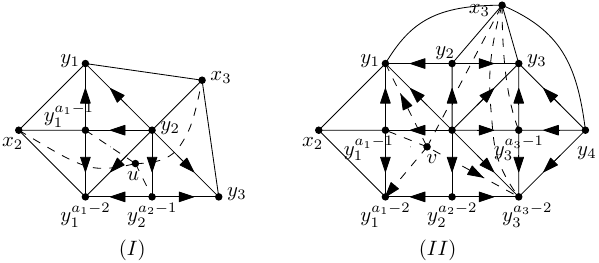}
	\caption{}
	\label{fig:corner2}
\end{figure}

\begin{proof}
	For each $i$, let $y^{a_i}_{i}y^{a_i-1}_{i}\cdots y^1_{i}$ be as the proof of the previous lemma. 
	
	\medskip
	\noindent
	\underline{Case 1: $\tau(u_2)=1$.} Then $y_1<y_2$ and $y_1<y^{a_1-1}_1$. In particular, $y^{a_1-1}_1$ is not of type $\hat t'_1$.
	If $d(y_2,u_1)<d(y_1,u_1)$, then $y^{a_1-1}_1<y_2$. 
	By Lemma~\ref{lem:transitive}, $x_2\sim y_2$. Let $u$ be a maximal vertex of $\mathcal P$ with $y_2\le u$. As $\tau(y_2)\neq 1$ (in particular, $y_2$ is not of type $\hat t'_1$), we deduce from $x_i\sim y_2\le u$ and Lemma~\ref{lem:transitive} that $x_i\sim u$ for $i=2,3$. Then $u\in \bar X_2\cap \bar X_3$. Replacing $u_2$ by $u$ decreases \eqref{eq:ds1}. If $d(y_2,u_1)=d(y_1,u_1)$, then $y_1<y_2<y^{a_2-1}_2$. As $y_2$ is not of type $\hat t'_1$, Lemma~\ref{lem:transitive} implies that $x_3\sim y^{a_2-1}_2$. Now we repeat the previous argument with the role of $y_2$ replaced by $y^{a_2-1}_2$ to deduce a contradiction. So we must have $d(y_2,u_1)>d(y_1,u_1)$.
	
	\medskip
	\noindent
	\underline{Case 2: $\tau(u_2)=n$.} 
	
	\smallskip
	\noindent
	\underline{Case 2.1: $d(y_2,u_1)<d(y_1,u_1)$.} We assume $k\ge 3$, otherwise there is nothing to prove. As $u_1\notin X_3$, $y^{a_2-1}_2$ exists. Then $y^{a_2-1}_2>y_2$ as $y^{a_1-2}_1>y^{a_1-1}_1<y_1$. Moreover, Lemma~\ref{lem:strip} implies that $y^{a_2-1}_2\le y^{a_1-2}_1$.
	If $y_2$ is not of type $\hat t'_1$, then we deduce from Lemma~\ref{lem:transitive} and $x_3\sim y_2<y^{a_2-1}_2\le y^{a_1-2}_1$ that $x_3\sim y^{a_1-2}_1$. Let $u\in \mathcal P$ be an extremal element with $y^{a_1-2}_1\le u$. As $y^{a_1-2}_1$ is not of type $\hat t'_1$, Lemma~\ref{lem:transitive} and $x_i\sim y^{a_1-2}_1\le u$ imply that $x_i\sim u$ for $i=2,3$. As $u\ge y^{a_1-2}_1\ge y^{a_2-1}_2$ and $u\ge y^{a_1-2}_1\ge y^{a_1-3}_1$, we deduce $d(u,u_1)\le d(u_2,u_1)-2$ and $d(u,u_3)\le d(u_2,u_3)$. Thus replacing $u_2$ by $u$ decreases \eqref{eq:ds1}. Thus	if $y_2$ is not of type $\hat t'_1$, then $d(y_2,u_1)<d(y_1,u_1)$ is impossible.
	
	Now assume $y_2$ is of type $\hat t'_1$. See Figure~\ref{fig:corner2} (I) for the following. Then $y^{a_1-1}_1\neq y_2$, otherwise replacing $u_2$ by $y_2$ decreases \eqref{eq:ds1}. We first consider $d(y_3,u_1)<d(y_2,u_1)$. By Lemma~\ref{lem:strip}, $y_3\ge y^{a_2-1}_2\le y^{a_1-2}_1$.
	Consider
	\begin{center}
		$\omega=y_1x_3y_3y^{a_2-1}_2y^{a_1-2}_1y^{a_1-1}_1$ in $\lk(y_2,\Delta_\Lambda)$.
	\end{center} 
As in the proof of Lemma~\ref{lem:generalized 6-cycle}, there is no loss of generality to view $\omega$ as in $\Delta^{y_2}_{\Lambda\setminus\{t'_1\},\Lambda_\alpha}$ with $\Lambda_\alpha$ defined before Lemma~\ref{lem:generalized 6-cycle}. 
	By Assumption~\ref{assum:corner1} (1), there is a maximal vertex $u\in \mathcal P_\alpha$ (hence $u$ is also maximal in $\mathcal P$) with $u\sim \{x_3,y^{a_1-1}_1,y^{a_2-1}_2\}$. By $y^{a_1-1}_1\neq y_2$, $y^{a_1-1}_1$ is not of type $\hat t'_1$. Hence Lemma~\ref{lem:transitive} and $x_2\sim y^{a_1-1}_1\le u$ imply that $x_2\sim u$. As $d(u,y^{a_2-1}_2)\le 1$, we have
	\begin{center}
		$d(u_1,u)\le d(u,y^{a_2-1}_2)+1=d(u_1,u_2)-1$ and $d(u_3,u)\le d(u_3,u_2)$.
	\end{center}
	So replacing $u_2$ by $u$ decreases \eqref{eq:ds1}. Now assume $d(y_3,u_1)=d(y_2,u_1)$. Then $y_2<y_3<y^{a_3-1}_3$. As $y_3$ is not of type $\hat t'_1$, $x_3\sim y^{a_3-1}_3$ by Lemma~\ref{lem:transitive}. 
	Lemma~\ref{lem:strip} implies that $y^{a_3-1}_3\ge y^{a_2-1}_2\le y^{a_1-2}_1$. We repeat the previous argument, with role of $y_3$ replaced by $y^{a_3-1}_3$, to decrease \eqref{eq:ds1}. Thus $d(y_3,u_1)>d(y_2,u_1)$.

	\medskip
	\noindent
	\underline{Case 2.2: $d(y_2,u_1)=d(y_1,u_1)$.} As in Case 2.2 of Lemma~\ref{lem:corner1}, $d(y_3,u_1)=d(y_2,u_1)$ and we assume $y_4$ exists. We aim at proving $d(y_4,u_1)>d(y_3,u_1)$. We first show $d(y_4,u_1)<d(y_3,u_1)$ leads to decreasing of the value of \eqref{eq:ds1}. See Figure~\ref{fig:corner2} (II) for the following. Lemma~\ref{lem:strip} implies that $y^{a_2-1}_2\le y^{a_3-1}_3\ge y_4$. Note that $y^{a_i-1}_i<y_i$ for $i=1,2,3$. So $y^{a_2-1}_2<y_3$. Consider
	\begin{center}
		$x_3y_4y^{a_3-1}_3y^{a_2-1}_2y_2$ around $y_3$.
	\end{center}
	By Lemma~\ref{lem:5cycle}, $y^{a_3-1}_3\sim x_3$ (the case $y_2$ is adjacent to $y_4$ in $\bar\Delta_{\Lambda,\Lambda'}$ is impossible as $y_2y_3y_4$ is geodesic). As $u_1\notin \bar X_3$, $y^{a_3-2}_3$ exists. If $y^{a_3-1}_3$ is not of type $\hat t'_1$, then $x_3\sim y^{a_3-2}_3$. If $y^{a_3-1}_3$ is of type $\hat t'_1$, then $y^{a_2-1}_2=y_4$, contradicting that $y_1y_2y_3y_4$ is geodesic. As $y^{a_2-1}_2$ is a common upper bound for $\{y_1,y^{a_3-2}_3\}$ in $\mathcal P$, by Lemma~\ref{lem:big lattice}, $\{y_1,y^{a_3-2}_3\}$ has a join $v$ in $\mathcal P$. As $d(v,u_1)=d(u_2,u_1)-1$, we obtain $v\le y^{a_1-1}_1$ from the normal form property of $y_1y^{a_1-1}_1\cdots y^1_1$. As $y^{a_1-1}_1<y^{a_1-2}_1$, we have $v<y^{a_1-2}_1$.
	Corollary~\ref{cor:convex} (3) implies that $x_3\sim v$. We replace $y^{a_2-2}_2$ by the meet of $y^{a_1-2}_1$ and $y^{a_3-2}_3$ in $\mathcal P$ (Lemma~\ref{lem:big lattice}), which guarantees $v\le y^{a_2-2}_2\ge y^{a_2-3}_2$.
	Now we repeat the subcase $d(y_3,u_1)<d(y_2,u_1)<d(y_1,u_1)$ of Case 2.1, with the roles of $y_2,y_3$ replaced by $v,y^{a_3-2}_3$ respectively, to decrease \eqref{eq:ds1}. 
	
	Now we show $d(y_4,u_1)=d(y_3,u_1)$ leads to decreasing \eqref{eq:ds1}. As $y_2<y_3>y_4$, Lemma~\ref{lem:strip} implies that $y^{a_2-1}_2\le y^{a_3-1}_3\ge y^{a_4-1}_4$. Note that $y^{a_i-1}_i<y_i$ for $1\le i\le 4$, so $y^{a_2-1}_2<y_3$ and $y^{a_4-1}_4<y_3$. Consider
	\begin{center}
		$x_3y_4y^{a_4-1}_4y^{a_3-1}_3y^{a_2-1}_2y_2$ around $y_3$.
	\end{center}
	By Lemma~\ref{lem:generalized 6-cycle}, either $x_3\sim y^{a_3-1}_3$, in which case we decrease \eqref{eq:ds1} in the same way as the previous paragraph; or there is $z\in \mathcal P$ which is a common lower bound for $\{y_2,y_4\}$. Then $y_1\ge z\le y_4$, contradicting that $y_1y_2y_3y_4$ is geodesic.
\end{proof}

Now we record a slight variation of Lemma~\ref{lem:corner2}.

\begin{assumption}
	\label{assum:corner3}
Let $\Lambda,\Lambda',\alpha,x_\alpha,X_\alpha$ be as in Assumption~\ref{assum:corner1}.
		Suppose $\Lambda'$ has two vertices with $\tau$-value 1, denoted by $t_1$ and $t'_1$. 
	Let $\alpha'$ be a $\Lambda'$-minimal vertices of $\Lambda$ such that  $\alpha'$ is closest to $t'_1$ in $\Lambda'$.
	We assume that Assumption~\ref{assum:corner1} (1) (3) (5) hold, and in addition:
	\begin{enumerate}
		\item for each vertex $*$ of type $\hat t_n$, $\Delta^*_{\Lambda\setminus\{t_n\}}$  is  $(t'_n,t_1,\alpha')$-\'estandard if $t'_n$ exists; and is is $(t_{n-1},t_1,\alpha')$-\'estandard otherwise;
		\item if $t'_n$ exists, then $\Delta^*_{\Lambda\setminus t'_n}$ is $(t_n,t_1,\alpha')$-\'estandard for each $*$ of type $\hat t'_n$.
	\end{enumerate}

	Let  $x_{\alpha'}$ be a vertex in $\Delta_\Lambda$ of type $\hat \alpha'$. Let $X_{\alpha'}$ be the full subcomplex of $\Delta_{\Lambda,\Lambda'}$ spanned by vertices that are adjacent to $x_{\alpha'}$. Let $\bar X_{\alpha'}$ be the subcomplex of $\bar\Delta_{\Lambda,\Lambda'}$ associated with $X_{\alpha'}$. Assume $x_\alpha$ and $x_{\alpha'}$ are adjacent. In particular, $\bar X_\alpha\cap\bar X_{\alpha'}$ contains at least one extremal vertex of $\bar\Delta_{\Lambda,\Lambda'}$.
\end{assumption}

\begin{lem}
	\label{lem:corner3}
	Under Assumption~\ref{assum:corner3}, let $(u_1,u_2,u_3)$ be three extremal vertices in $\bar\Delta_{\Lambda,\Lambda'}$ such that $u_1,u_2\in \bar X_\alpha$ and $u_2,u_3\in \bar X_{\alpha'}$. Suppose $u_1\notin \bar X_{\alpha'}$. Assume that $u_2$ is chosen so as to minimize the quantity
	\begin{equation}
		\label{eq:ds2}
		d(u_1,u_2)+d(u_2,u_3),
	\end{equation}
	among all extremal vertices $u_2\in \bar X_\alpha\cap \bar X_{\alpha'}$.
	Let $\omega=y_1y_2\cdots y_k$ be a geodesic path from $u_2$ to $u_3$ in $\bar X_{\alpha'}$. Then the following hold:
	\begin{enumerate}
		\item If $\tau(u_2)=1$, then  $d(u_1,y_2)>d(u_1,u_2)$.
		\item If $\tau(u_2)=n$, then either $d(u_1,y_2)>d(u_1,u_2)$, or $k=2$ and $d(u_1,y_2)< d(u_1,u_2)$, or $k\ge 3$ and $d(y_1,u_1)>d(y_2,u_1) <d(y_3,u_1)$ and $y_2$ is of type $\hat t_1$, or $k= 3$ and $d(y_1,u_1)=d(y_2,u_1)=d(y_3,u_1)$, or $k\ge 4$ and $d(y_1,u_1)=d(y_2,u_1)=d(y_3,u_1)<d(y_4,u_1)$.
	\end{enumerate}
\end{lem}

As $\alpha$ and $\alpha'$ are both $\Lambda'$-minimal, the proof of this lemma is identical to that of Lemma~\ref{lem:corner2}. Note that the sentence ``$y_2$ is of type $\hat t'_1$'' in Lemma~\ref{lem:corner2} (2) should be replaced by ``$y_2$ is of type $\hat t_1$'' due to that $x_3$ has type $\alpha$ in Lemma~\ref{lem:corner2} (2) but $x_{\alpha'}$ has type $\hat \alpha'$ in this lemma.

\section{Intersections of Four Convex Subcomplexes}
\label{sec:convex}
Throughout this section, $\Delta_\Lambda$ is a firm, regular simplicial complex of type $S$, modeled on a doubly marked tree diagram $\Lambda$, and satisfies C$_5$.  Let $\Lambda'\subset \Lambda$ be a $\wtC$-core that is robust with respect to $\Delta_\Lambda$.  We fix an admissible partial order on $(\Delta^0_{\Lambda,\Lambda'})^0$. Let $\mathcal P=(\bar\Delta^0_{\Lambda,\Lambda'},\leq)$. Let $\{\bar X_i\}_{i\in \mathbb Z/4\mathbb Z}$ be a collection of full subcomplexes of $\bar\Delta_{\Lambda,\Lambda'}$ which is locally convex in the sense of Definition~\ref{def:local convex}, and assume $\bar X_i\cap \bar X_{i+1}$ contains an extremal vertex of $\mathcal P$ for each $i$. In this section, we will prove that under certain additional assumptions, either $\bar X_1\cap \bar X_3\neq\emptyset$, or $\bar X_2\cap \bar X_4\neq\emptyset$.

Let $\Xi$ be the collection of all quadruples $(u_1,u_2,u_3,u_4)$ such that each $u_i$ is an extremal vertex of $\bar\Delta_{\Lambda,\Lambda'}$ in $\bar X_i\cap \bar X_{i-1}$ for $i\in \mathbb Z/4\mathbb Z$. For each element in $\Xi$, we consider the quantity
\begin{equation}
	\label{eq:ds5}
	d(u_1,u_2)+d(u_2,u_3)+d(u_3,u_4)+d(u_4,u_1)
\end{equation}
where $d$ is the distance function in the 1-skeleton of $\bar\Delta_{\Lambda,\Lambda'}$ with unit edge length.
Let $\Xi_{\min} \subset \Xi$ be the collection of elements in $\Xi$ such that \eqref{eq:ds5} is minimized.

Throughout this section, let $\omega=y_1y_2\cdots y_k$ be a local normal form path from $u_2$ to $u_3$. Then $\omega\subset \bar X_2$ by Corollary~\ref{cor:convex}. For each $i$, let $y^{a_i}_{i}y^{a_i-1}_{i}\cdots y^1_{i}$ be the local normal form path form $y_i=y^{a_i}_{i}$ to $y^1_{i}=u_1$, which exists by Proposition~\ref{prop:existence and uniqueness}. These local normal form paths are also normal form paths.  	We say $u_3$ is \emph{$u_2$-good} if $d(u_2,u_3)\ge 2$ and $d(u_1,u_3)>d(u_1,y_{k-1})\ge d(u_1,y_{k-2})$, and $u_3$ is \emph{weakly $u_2$-good} if $u_2\neq u_3$ and $d(u_1,u_3)>d(u_1,y_{k-1})$. Similarly, by considering the local normal form path from $u_4$ to $u_3$, we can define the notion of $u_3$ being $u_4$-good and weakly $u_4$-good.
\subsection{The first intersection lemma}

\begin{lem}
	\label{lem:intersection1}
	Under Assumption~\ref{assum:corner1}, Let $x_1x_2x_3x_4$ be an embedded 4-cycle in $\Delta_\Lambda$ of type $\hat\alpha\hat \beta\hat\alpha\hat\beta$. Let $X_i$ be the full subcomplex of $\Delta_{\Lambda,\Lambda'}$ spanned by vertices that are adjacent to $x_i$, and let $\bar X_i$ be the subcomplex of $\bar\Delta_{\Lambda,\Lambda'}$ associated to $X_i$. Then either $X_1\cap X_3\neq\emptyset$ or $X_2\cap X_4\neq\emptyset$. 
\end{lem}

\begin{proof}
	As $x_i$ and $x_{i+1}$ are adjacent in $\Delta_\Lambda$, $X_i\cap X_{i+1}$ indeed contains an extremal vertex of $\mathcal P$. Moreover, Lemma~\ref{lem:robust} implies $\Lambda'$ is indeed robust with respect to $\Delta_\Lambda$, and Corollary~\ref{cor:convex} implies $\bar X_i$ is locally convex in $\bar\Delta_{\Lambda,\Lambda'}$.
	Take $(u_1,u_2,u_3,u_4)\in \Xi_{\min}$. We assume these $u_i$'s are pairwise distinct, otherwise the lemma already follows. In the following discussion, our goal is to prove the claim that either the conclusion of the lemma is true, or we can replace $u_3$ to obtain another element in $\Xi_{\min}$ such that the value of $d(u_1,u_3)$ is strictly smaller. The lemma follows from this claim by applying it for finitely many times.
	
	Let $y_1y_2\cdots y_k$ and $y^{a_i}_{i}y^{a_i-1}_{i}\cdots y^1_{i}$ be the local normal form path as above. 
	For $i=2,4$, let $v_i$ be the vertex in the local normal from path from $u_i$ to $u_3$ that is adjacent to $u_3$ ($v_2=y_{k-1}$). 	 By Corollary~\ref{cor:convex}, $v_4\in X_3$.

	\medskip
	\noindent
	\underline{Case 1: $u_3$ is $u_i$-good for $i=2,4$.} By Lemma~\ref{lem:corner1} and Proposition~\ref{prop:bestvina}, this is equivalent to $d(u_3,u_i)\ge 2$ and $d(u_1,u_i)\neq d(u_1,u_3)$ for $i=2,4$. We will only discuss the subcase when $\tau(u_3)=n$, as the subcase $\tau(u_3)=1$ is symmetric. We assume $v_2\neq u_1$, otherwise $X_2\cap X_4\neq\emptyset$. Similarly $v_4\neq u_1$. So $d(u_3,u_1)\ge 2$.  Let $u_3vv_0$ be the first three vertices in the normal form path from $u_3$ to $u_1$ (which exists by Proposition~\ref{prop:existence and uniqueness}). Then $v_2\le v$ and $v_4\le v$ by Lemma~\ref{lem:strip}, and  $u_3>v<v_0$. So $v_2<v_0$ and $v_4<v_0$.

	If $u_3$ is not of type $\hat t'_n$, then $x_2\sim u_3>v_4$ and Lemma~\ref{lem:transitive} imply that $x_2\sim v_4$. Take $v'_4\in \mathcal P^-(v_4,x_2,x_3)$ (Lemma~\ref{lem:simplex}). Then $d(v_4,u_2)\le d(u_3,u_2)+1$ and $d(v_4,u_4)\le d(u_3,u_4)-1$. As $v'_4\le v_4\le v$, $d(v'_4,u_2)\le d(u_3,u_2)+1$. Similarly, $d(v'_4,u_4)\le d(u_3,u_4)-1$.
	As $v'_4\le v_4<v_0$, $d(u_1,v'_4)\le d(u_1,u_3)-1$. Hence replacing $u_3$ by $v'_4$ gives an element in $\Xi_{\min}$ with smaller value of $d(u_1,u_3)$.
	
	\begin{figure}[h]
		\centering
		\includegraphics[scale=1]{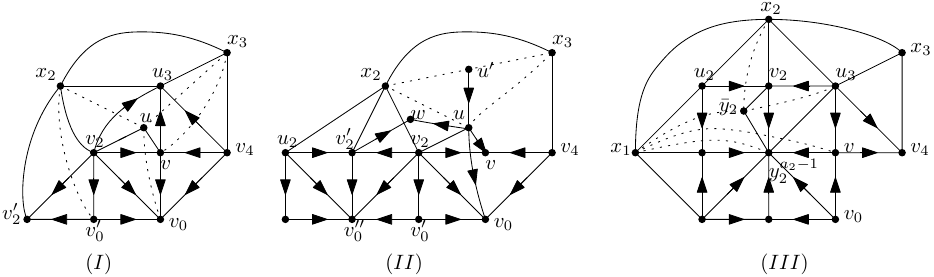}
		\caption{}
		\label{fig:intersection1}
	\end{figure}
	
	Assume $u_3$ is of type $\hat t'_n$. See Figure~\ref{fig:intersection1} (I) for the following. If $v_4$ is not of type $\hat t'_1$, then $x_3\sim v_4\le v$ implies that $x_3\sim v$. Now we show one can still assume $x_3\sim v$ when $v_4$ is of type $\hat t'_1$. Let $\Lambda_\beta$ be as defined after Lemma~\ref{lem:robust}. Consider
	\begin{center}
		$x_2x_3v_4vv_2$ in $\lk(u_3,\Delta_{\Lambda})= \Delta^{u_3}_{\Lambda\setminus\{t'_n\}}$
	\end{center}
	and treat $v_4vv_2x_2$ as in $\Delta^{u_3}_{\Lambda\setminus\{t'_n\},\Lambda_\beta}$, we deduce from Lemma~\ref{lem:5cycle} and Assumption~\ref{assum:corner1} (1) that either $x_2\sim v_4$, in which case we conclude as in the previous paragraph, or $x_3\sim v$.
	
	By considering $x_2x_3vv_2$ in $\lk(u_3,\Delta_\Lambda)$ and using Lemma~\ref{lem:4-cycle replace}, we find a vertex $u\in \mathcal P$ with $v_2\le u\le v$ and $u\sim\{x_2,x_3\}$. Then $u\le v<v_0$. We assume $u\neq v_2$, otherwise $x_3\sim v_2$ and we can replace $u_3$ by an element in $\mathcal P^-(v_2,x_2,x_3)$ to decrease $d(u_1,u_3)$, while remaining in $\Xi_{\min}$. Similarly we assume $v\neq v_2$.
	Let $v'_2=y_{k-2}$. By Lemma~\ref{lem:corner1} and Proposition~\ref{prop:bestvina}, $d(v'_2,u_1)\le d(v_2,u_1)$.
	
	We first consider $d(v'_2,u_1)<d(v_2,u_1)$. Let $v'_0=y^{a_{k-1}-1}_{k-1}$. As $v_2<v'_2$, we have $v_2<v'_0$. As $\{v'_2,v_0\}$ are closer to $u_1$ compared to $v_2$, $v'_0\le v_0$ and $v'_0\le v'_2$. As $u\sim\{x_2,v_0,v_2\}$, $v_2\notin\{u,v\}$ and $v'_2\ge v'_0\le v_0\ge u$, consider
	\begin{center}
	 $x_2uv_0v'_0v'_2$ in $\lk(v_2,\Delta_\Lambda)$.
	\end{center}
By Lemma~\ref{lem:5cycle},  either $v'_2$ and $u$ are adjacent in $\bar\Delta_{\Lambda,\Lambda'}$ or $x_2\sim v'_0$. 

In the former case, note that $u\le v\le u_3$, if $v'_2\le u$, then $v'_2\le u_3$, contradicting that $v'_2v_2u_3$ is geodesic. So $v'_2>u$, implying $u$ is a common lower bound for $\{v'_2,u_3\}$ in $\mathcal P$. However, $v_2$ is the meet of  $\{v'_2,u_3\}$ in $\mathcal P$, so $u\le v_2$. On the other hand, $v_2\le u\le v$ by Lemma~\ref{lem:4-cycle replace}. So $v_2=u$, contradicting $u\neq v_2$ before.

It remains to consider $x_2\sim v'_0$.
Applying Lemma~\ref{lem:5cycle} to $x_2v'_0v_0vu_3$ in $\lk(v_2,\Delta_\Lambda)$, we know either $v'_0$ is adjacent to $u_3$ in $\bar\Delta_{\Lambda,\Lambda'}$, which is impossible as $d(v'_0,u_1)=d(u_3,u_1)-2$; or $x_2\sim v$. As $v\neq u_3$, so $v$ is not of type $\hat t'_n$. We deduce from $x_2\sim v\ge v_4$ and Lemma~\ref{lem:transitive} that $x_2\sim v_4$ and we conclude as before.
	
	Now assume $d(v'_2,u_1)=d(v_2,u_1)$.  See Figure~\ref{fig:intersection1} (II) for the following discussion.
	By Lemma~\ref{lem:corner1}, this can only happen when $\tau(u_2)=1$ and the local normal form path $\omega$ from $u_2$ to $u_3$ is $u_2v'_2v_2u_3$. Let $u$ be as in the previous paragraph with $u\neq v_2$. We consider
	\begin{center}
		$x_2uv_0v'_0v''_0v'_2$ around $v_2$,
	\end{center}
	where $v''_0=y^{a_{k-2}-1}_{k-2}$. By Lemma~\ref{lem:generalized 6-cycle}, either $x_2\sim v'_0$, in which case we conclude as the previous paragraph; or there is $w\in \mathcal P$ such that $v'_2\le w\ge u$. Take $u'\in \mathcal P^-(u,x_2,x_3)$. Then $u_2<v'_2\le w\ge u\ge u'$, hence $d(u',u_2)\le 2$. As $u'\le u\le v\ge v_4$, $d(u',u_4)\le d(u_3,u_4)+1$. As $u'\le v< v_0$, $d(u',u_1)\le d(v_0,u_1)+1=d(u_3,u_1)-1$. So replacing $u_3$ by $u'$ gives another element in $\Xi_{\min}$ with smaller $d(u_1,u_3)$.
	
	\begin{remark}
		\label{rmk:double descent}
		The same argument in Case 1 works under slightly weaker assumptions, namely one of the following two situations:
		\begin{enumerate}
			\item $\tau(u_3)=n$, $u_3$ is $u_2$-good and weakly $u_4$-good;
			\item $\tau(u_3)=1$, $u_3$ is $u_4$-good and weakly $u_2$-good.
		\end{enumerate}
	\end{remark}
	
	\medskip
	\noindent
	\underline{Case 2: $d(u_3,u_2)= 2$ and $d(u_1,u_2)=d(u_1,u_3)$.}
	
	\smallskip
	\noindent
	\underline{Case 2.1: $\tau(u_2)=1$.} Lemma~\ref{lem:corner1} implies that $d(u_1,y_1)=d(u_1,y_2)=d(u_1,y_3)$. As $\tau(u_3)=1$, by applying Lemma~\ref{lem:corner1} with roles of $\alpha$ and $\beta$ reversed (see Remark~\ref{rmk:corner1 exchange}) and Proposition~\ref{prop:bestvina}, we deduce $d(v_4,u_1)\le d(u_3,u_1)$. As $y^{a_1-1}_1$ is not of type $\hat t'_1$, we deduce from $x_1\sim y^{a_1-1}_1\le y^{a_2-1}_2$ that $x_1\sim y^{a_2-1}_2$. If $y_3$ is not type $\hat t'_1$, then we obtain $x_3\sim y^{a_2-1}_2$ from $x_3\sim y_3<y^{a_2-1}_2$. Thus $X_1\cap X_3\neq\emptyset$. Now assume $y_3$ has type $\hat t'_1$. 
	
	We first consider $d(v_4,u_1)<d(u_3,u_1)$. See Figure~\ref{fig:intersection1} (III) for the following. Then $v\le v_4$. 
	By Lemma~\ref{lem:4-cycle replace}, there exists $\bar y_2$ with $y_2\le \bar y_2\le y^{a_2-1}_2$ and $\bar y_2\sim\{x_1,x_2\}$. If $d(\bar y_2,u_1)<d(v_2,u_1)$, as $y^{a_2}_2y^{a_2-1}_2\cdots y^1_2$ is in normal form, $y^{a_2-1}_2\le \bar y_2$, hence $y^{a_2-1}_2=\bar y_2$. Replacing $u_2$ by an element in $\mathcal P^+(y^{a_2-1}_2,x_2,x_1)$ decreases \eqref{eq:ds5}. So $d(\bar y_2,u_1)=d(v_2,u_1)$. In particular $\bar y_2\neq y^{a_2-1}_2$. Now we prove $x_1\sim v$. This is clear if $y^{a_2-1}_2=v$, so we assume $y^{a_2-1}_2\neq v$. Consider
	\begin{center}
	$x_1\bar y_2u_3vv_0y^{a_2-2}_2$ around $y^{a_2-1}_2$
	\end{center}
(note that $x_1\sim y^{a_2-1}_2$ implies that $x_1\sim y^i_2$ for $i\le a_2-1$ by Proposition~\ref{prop:convex subcomplex}). By Lemma~\ref{lem:generalized 6-cycle}, either $\bar y_2$ and $y^{a_2-2}_2$ have a common upper bound in $\mathcal P$, which contradicts $d(\bar y_2,u_1)=d(v_2,u_1)$, or $x_1\sim v$, as desired. As $\tau(v)\ge 2$ ($v>u_3$) and $x_1\sim v\le v_4$, we have $v_4\in X_1\cap X_3$.

	If $d(v_4,u_1)=d(u_3,u_1)$, then $x_3\sim v'_4$ where $v'_4$ is the vertex in the normal form path from $v_4$ to $u_1$ that is adjacent to $v_4$. Lemma~\ref{lem:strip} implies $v\le v'_4$, and Lemma~\ref{lem:transitive} implies $x_3\sim v'_4$, so we repeat the previous paragraph with $v_4$ replaced by $v'_4$.

	\begin{figure}[h]
		\centering
		\includegraphics[scale=1]{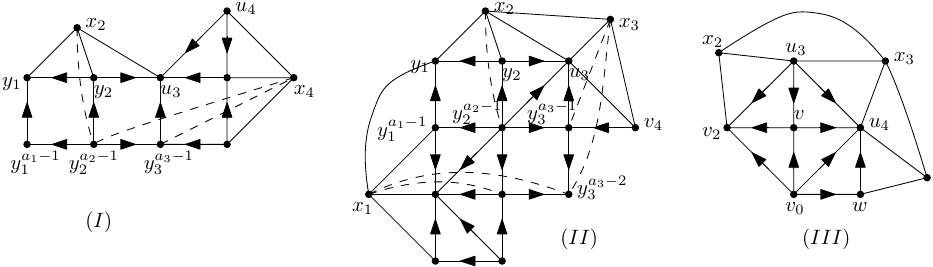}
		\caption{}
		\label{fig:intersection12}
	\end{figure}
	
	\medskip
	\noindent
	\underline{Case 2.2: $\tau(u_2)=n$.} If $d(v_4,u_1)=d(u_3,u_1)$, then Lemma~\ref{lem:corner1} and Remark~\ref{rmk:corner1 exchange} imply that $d(u_3,u_4)=2$ and $d(u_3,u_1)=d(v_4,u_1)=d(u_4,u_1)$. This is symmetric to Case 2.1 by exchanging the roles of $\{u_2,u_4\}$ and the roles of $\{\alpha,\beta\}$. 
	
	Suppose $d(v_4,u_1)>d(u_3,u_1)$. See Figure~\ref{fig:intersection12} (I). Lemma~\ref{lem:corner1} implies that $v_4=u_4$. By Lemma~\ref{lem:2stepin}, $x_4\sim y^{a_3-1}_3$. As $y_1>y_2<y_3$, by Lemma~\ref{lem:strip}, $y^i_1\ge y^i_2\le y^i_3$ for any $i$. As $y^{a_3-1}_3<u_3$ and $y^{a_2-1}_2\le y^{a_3-1}_3\sim x_4$, we obtain $y^{a_2-1}_2\sim x_4$. However, $y^{a_2-1}_2\le u_2\sim x_2$ implies $y^{a_2-1}_2\sim x_2$. So $X_2\cap X_4\neq\emptyset$.

	Suppose $d(v_4,u_1)<d(u_3,u_1)$. If $u_3$ is not of type $\hat t'_n$, then $x_2\sim u_3\ge v_4$ implies that $x_2\sim v_4$, then we replace $u_3$ as in Case 1. Assume $u_3$ is of type $\hat t'_n$. See Figure~\ref{fig:intersection12} (II).
	Note that $v_4\le y^{a_3-1}_3<u_3$. As previous paragraph, $x_2\sim y^{a_2-1}_2$.
	Consider 
	\begin{center}
		$x_2x_3v_4y^{a_3-1}_3y^{a_2-1}_2$ around $u_3$.
	\end{center}
We view $v_4y^{a_3-1}_3y^{a_2-1}_2x_2$ as in $\Delta^{u_3}_{\Lambda\setminus\{t'_n\},\Lambda_\beta}$, where $\Lambda_\beta$ is defined after Lemma~\ref{lem:robust}. By Assumption~\ref{assum:corner1} (1) and Lemma~\ref{lem:5cycle}, either $x_2\sim v_4$ and we conclude as before, or $x_3\sim y^{a_3-1}_3$. If $\tau(y^{a_3-1}_3)=1$, then by $z_2\le y^{a_3-1}_3\ge v_4$ (by Lemma~\ref{lem:strip}), we deduce that $z_2=v_4$ and reduce to $x_2\sim v_4$. If $\tau(y^{a_3-1}_3)>1$, then $x_3\sim y^{a_3-1}_3\le y^{a_3-2}_3$ implies that $x_3\sim y^{a_3-2}_3$. However,  $x_1\sim y^{a_3-2}_3$ - this is clear when $d(u_1,u_2)=2$ and follows from the argument in the proof of Lemma~\ref{lem:2stepin} when $d(u_1,u_2)\ge 3$, hence $X_1\cap X_3\neq\emptyset$.

	\medskip
	\noindent
	\underline{Case 3: $d(u_3,u_4)= 2$ and $d(u_1,u_3)=d(u_1,u_4)$.} This is symmetric to Case 2.

	\medskip
	\noindent
	\underline{Case 4: at least one of $d(u_3,u_2)$ and $d(u_3,u_4)$ is $1$.} 
	By Lemma~\ref{lem:corner1}, Case 2 and Case 3, we assume $d(u_1,u_3)\neq d(u_1,v_i)$ for $i=2,4$. If $d(v_4,u_1)>d(u_3,u_1)>d(v_2,u_1)$, then $v_4=u_4$ and $\tau(u_4)=1$ by Lemma~\ref{lem:corner1} and Remark~\ref{rmk:corner1 exchange}. Lemma~\ref{lem:2stepin} implies that $x_4\sim v_2$, hence $X_2\cap X_4\neq\emptyset$. The case of $d(v_4,u_1)<d(u_3,u_1)<d(v_2,u_1)$ is similar. The case of $d(v_i,u_1)>d(u_3,u_1)$ for $i=2,4$ can be ruled out by Lemma~\ref{lem:corner1} and Remark~\ref{rmk:corner1 exchange}. Assume $d(v_i,u_1)<d(u_3,u_1)$ for $i=2,4$.

	We only treat $d(u_3,u_4)=1$, as the other case is symmetric. 
	Suppose $\tau(u_3)=1$. See Figure~\ref{fig:intersection12} (III) for the following discussion. If $u_3$ is not of type $\hat t'_1$, then $x_3\sim v_2$ and we replace $u_3$ to decrease $d(u_1,u_3)$. If $u_3$ is of type $\hat t'_1$, then we consider $x_2x_3v_4vv_2$ in $\lk(u_3,\Delta_\Lambda)$. By Lemma~\ref{lem:5cycle}, either $x_3\sim v_2$ or $x_2\sim v$. We only need to treat $x_2\sim v$. If $\tau(v)=n$, as $v_2\ge v\le v_4$, we have $v_2=v_4$, in particular $x_3\sim v_2$ and we conclude as before. If $\tau(v)<n$, then by $x_2\sim v\ge v_0$ we have $x_2\sim v_0$. Let $w$ be the vertex in the normal form path from $u_4$ to $u_1$ that is adjacent to $u_4$. Then $v_0\le w<u_4$ and $w\sim x_4$. Hence $v_0\sim x_4$ and $X_4\cap X_2\neq\emptyset$.

	Suppose $\tau(u_3)=n$. If $v_2\neq u_2$, by Case 2, Case 3, and Lemma~\ref{lem:corner1}, we can assume $d(u_3,u_1)>d(y_{k-1},u_1)\ge d(y_{k-2},u_1)$ and repeat the argument in Case 1 (see Remark~\ref{rmk:double descent}). Suppose $v_2=u_2$. Similarly to the previous paragraph, we assume $u_3$ is of type $\hat t'_n$ and deduce from Lemma~\ref{lem:5cycle} that $x_3\sim v$ or $x_2\sim v_4$. When $x_3\sim v$ and $v_2\neq v$, we deduce $v_0\in X_1\cap X_3$ as in the previous paragraph.
\end{proof}

\subsection{The second intersection lemma}

\begin{lem}
	\label{lem:intersection2}
	Under Assumption~\ref{assum:corner1}, let $\{x_i\}_{i=1}^4$ be four vertices of $\Delta_\Lambda$ of type $\hat\alpha,\hat \beta,\hat\alpha,\hat\alpha$. Let $X_i$ be the full subcomplex of $\Delta_{\Lambda,\Lambda'}$ spanned by vertices that are adjacent to $x_i$, and let $\bar X_i$ be the subcomplex of $\bar\Delta_{\Lambda,\Lambda'}$ associated to $X_i$. We assume $x_2$ is adjacent to $x_1$ and $x_3$. We also assume $X_4\cap X_1$ and $X_4\cap X_3$ both contain an extremal vertex of $\bar\Delta_{\Lambda,\Lambda'}$.
Then either $X_1\cap X_3\neq\emptyset$ or $X_2\cap X_4\neq\emptyset$. 
\end{lem}

\begin{proof}
	Let $\Xi_{\min}$ and $(u_1,u_2,u_3,u_4)\in \Xi_{\min}$ be as in the beginning of Lemma~\ref{lem:intersection1}. Assume $\{u_1,u_2,u_3,u_4\}$ is pairwise distinct. We will show either the conclusion of the lemma is true, or we can replace some of the $u_i$ to obtain another element in $\Xi_{\min}$ such that the value of $d(u_1,u_3)$ is strictly smaller. 
	Let $v_2,v_4,v,v_0,y_i,y^j_i$ be as in Lemma~\ref{lem:intersection1}. 
	
	\medskip
	\noindent
	\underline{Case 1: $d(u_3,u_i)\ge 2$ and $d(u_1,u_3)\neq d(u_1,u_i)$ for $i=2,4$.} By  Proposition~\ref{prop:bestvina} and Lemma~\ref{lem:corner2}, $u_3$ is $u_i$-good for $i=2,4$.
	As $x_2$ and $x_3$ are still adjacent in $\Delta_\Lambda$, the case $\tau(u_3)=n$ is identical to Case 1 of Lemma~\ref{lem:intersection1}. The case of $\tau(u_3)=1$ is no longer symmetric to $\tau(u_3)=n$, however, it can treated using the same argument, by interchanging the role of $\alpha,\beta$ and reversing the partial order on $\mathcal P$.

	\medskip
	\noindent
	\underline{Case 2: $d(u_3,u_4)=2$ and $d(u_1,u_4)=d(u_1,u_3)$.} By Lemma~\ref{lem:corner2}, $\tau(u_i)=n$ for $i=3,4$, and $d(u_1,v_4)\le d(u_1,u_4)$. 
	
		\medskip
	\noindent
	\underline{Case 2.1: $d(u_1,v_4)<d(u_1,u_4)$.}
 Then Lemma~\ref{lem:corner2} implies $v_4$ is of type $\hat t'_1$. If $u_3$ is $u_2$-good, then we are done by Remark~\ref{rmk:double descent}. Otherwise by Lemma~\ref{lem:corner1}, either $d(u_2,u_3)=2$ and $d(u_1,u_3)=d(u_1,u_2)$, or $d(u_2,u_3)=1$ and $d(u_1,u_2)<d(u_1,u_3)$. We only treat the former case, as the latter is similar and simpler. 
 
We assume $d(u_1,u_4)\ge 2$, otherwise $v_4=u_1$ and $X_1\cap X_3\neq\emptyset$. By Lemma~\ref{lem:2stepin}, $y^{a_3-2}_3\sim\{x_1,x_4\}$. Up to replacing $u_1$ by an extremal vertex in $\mathcal P$ which is $\ge y^{a_3-2}_3$, we can assume $d(u_1,u_i)=2$ for $2\le i\le 4$. See Figure~\ref{fig:intersection20} (I) for the following. Suppose $u_4w_4u_1$ is the normal form from $u_4$ to $u_1$. Then $w_4\sim x_4$ by Corollary~\ref{cor:convex}. 
	Note that $v_4\le y^{a_3-1}_3$ and $v_4\le w_4$. Let $\bar y_2=y_2$ if $d(y_2,u_1)=1$, and $\bar y_2=y^{a_2-1}_2$ if $d(y_2,u_1)=2$. Then $x_2\sim \bar y_2$ in each case.
	
	We claim there is a maximal element $u'_4\in \mathcal P$ with $\bar y_2<u'_4$ and $u'_4\in X_3\cap X_4$. If $y^{a_3-1}_3=v_4$, as $\bar y_2\le y^{a_3-1}_3\ge v_4$ and $\tau(v_4)=1$, we know $\bar y_2=y^{a_3-1}_3=v_4$. Hence taking $u'_4=u_4$ satisfies the claim. Now assume $y^{a_3-1}_3\neq v_4$. If $v_4\neq w_4$, then consider 
	\begin{equation}
		\label{eq:6cycle}
		u_1y^{a_3-1}_3y_3x_3u_4w_4\  \textrm{around}\ v_4.
	\end{equation}
	By the BD-robust part of Assumption~\ref{assum:corner1} (1),
there is a maximal $u'_4\in \mathcal P$ with $u'_4\sim\{y^{a_3-1}_3,x_3,w_4\}$. As $x_4\sim w_4\le u'_4$ with $\tau(w_4)>1$, Lemma~\ref{lem:transitive} implies that $u'_4\in  X_3\cap X_4$. Moreover, $\bar y_2\le y^{a_3-1}_3\le u'_4$. If $v_4=w_4$, then we replace $w_4$ by $x_4$ and repeat the previous discussion to deduce the claim. 
	
	\begin{figure}[h]
		\centering
		\includegraphics[scale=0.88]{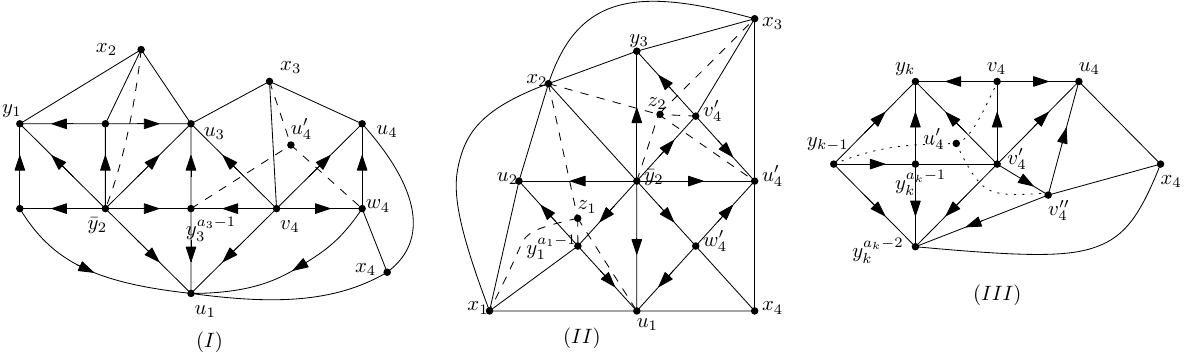}
		\caption{}
		\label{fig:intersection20}
	\end{figure}
	
We replace $u_4$ by $u'_4$. See Figure~\ref{fig:intersection20} (II) for the following discussion. Let $v'_4$ be the meet of $\{y_3,u'_4\}$ in $\mathcal P$, and let $w'_4$ be the meet of $\{u_1,u'_4\}$ in $\mathcal P$. Corollary~\ref{cor:convex} implies $v'_4\sim x_3$ and $w'_4\sim x_4$. We assume $w'_4\neq \bar y_2$, otherwise $X_2\cap X_4\neq\emptyset$. By Lemma~\ref{lem:4-cycle replace}, there exists $z_1$ with $\bar y_2\le z_1\le y^{a_1-1}_1$ and $z_1\sim\{x_1,x_2\}$, and there exists $z_2$ with $\bar y_2\le z_2\le v'_4$ and $z_2\sim\{x_2,x_3\}$. If $\bar y_2\notin \{z_1,z_2\}$, then we consider
	\begin{center}
		$z_1x_2z_2u'_4w'_4u_1$ around $\bar y_2$.
	\end{center}
	By Lemma~\ref{lem:generalized 6-cycle}, either $x_2\sim w'_4$ in which case $X_2\cap X_4\neq\emptyset$, or $\{z_1,z_2\}$ have a common upper bound $z\in \mathcal P$ in which case $z\in X_1\cap X_3$ (as $\tau(z_i)>\tau(\bar y_2)\ge 1$ for $i=1,2$). It remains to consider $\bar y_2\in \{z_1,z_2\}$. We first treat $\bar y_2=z_1$. If $\tau(\bar y_2)\ge 2$, then $x_1\sim \bar y_2\le z_2$ implies $z_2\sim x_1$ and $z_2\in X_1\cap X_3$. If $\tau(\bar y_2)=1$, then we replace $u_2$ by $\bar y_2$ to decrease \eqref{eq:ds5}, contradiction. The case of $\bar y_2=z_2$ is similar.

	\medskip
\noindent
\underline{Case 2.2: $d(u_1,v_4)=d(u_1,u_4)$.} We assume $u_1\notin X_2$, otherwise $X_2\cap X_4\neq\emptyset$.
	
	\begin{claim*}
	Suppose $d(y_{k-1},u_1)<d(u_3,u_1)$. Then	either $X_2\cap X_4\neq\emptyset$, or
		there is a maximal element $u'_4\in \mathcal P$ such that $u'_4\sim \{y_{k-1},v_4,x_3,x_4\}$.
	\end{claim*}
	
	\begin{proof}
		See Figure~\ref{fig:intersection20} (III) for the following discussion. As $u_1\notin X_2$, $a_k\ge 3$. 
		By Lemma~\ref{lem:2stepin}, $x_4\sim y^{a_k-2}_k$. Let $v'_4$ be the vertex adjacent to $v_4$ in the normal form from $v_4$ to $u_1$ if $d(v_4,u_1)=d(u_3,u_1)$. By Lemma~\ref{lem:strip}, $v'_4\le y^{a_k-1}_k$. As $y_k>y^{a_k-1}_k<y^{a_k-2}_k$, we know $v'_4$ is a common lower bound for $\{y^{a_k-2}_k,u_4\}$ in $\mathcal P$. Let $v''_4$ be the meet of $\{y^{a_k-2}_k,u_4\}$ in $\mathcal P$. By Corollary~\ref{cor:convex} (3), $v''_4\sim x_4$. By considering
		\begin{center}
			$y_{k-1}y_kv_4u_4v''_4y^{a_k-2}_k$ (note that $y_{k-1}<y^{a_{k-1}-1}_{k-1}\le y^{a_k-2}_k$)
		\end{center}
		we know $\{y_{k-1},v_4,v''_4\}$ is pairwise upper bounded in $\mathcal P$. Lemma~\ref{lem:big lattice} implies that there is a maximal element $u'_4\in \mathcal P$ with $\{y_{k-1},v_4,v''_4\}\le u'_4$.  As $v_4>v'_4$, $v_4$ is not of type $\hat t'_1$, hence $x_3\sim v_4\le u'_4$ implies that $x_3\sim u'_4$. If $v''_4$ is not of type $\hat t'_1$, then $x_4\sim v''_4\le u'_4$ implies $x_4\sim u'_4$ and the claim is proved. 
		
		Now suppose $v''_4$ is of type $\hat t'_1$. As $v'_4\le v''_4$, then $v'_4=v''_4$ and $v'_4\sim x_4$. If $y^{a_k-1}_{k}\neq v'_4$, we consider 
		\begin{center}
			$y^{a_k-1}_ky_kv_4u_4x_4y^{a_3-2}$ in $\lk(v'_4,\Delta_\Lambda)$.
		\end{center}
By the BD-robust part of Assumption~\ref{assum:corner1} (1), there is a maximal element $u'_4\in \mathcal P$ with $u'_4\sim\{y^{a_k-1}_k,v_4,x_4\}$. As $y_{k-1}\le y^{a_k-1}_k\le u'_4$, the claim follows. If $y^{a_k-1}_k=v'_4$ but $y_{k-1}\neq v'_4$, then we replace $y^{a_k-1}_k$ by $y_{k-1}$ and repeat the argument to deduce the claim. If $y^{a_k-1}_k=y_{k-1}=v'_4$, then $X_2\cap X_4\neq\emptyset$.
	\end{proof}
	
		\begin{figure}[h]
		\centering
		\includegraphics[scale=0.88]{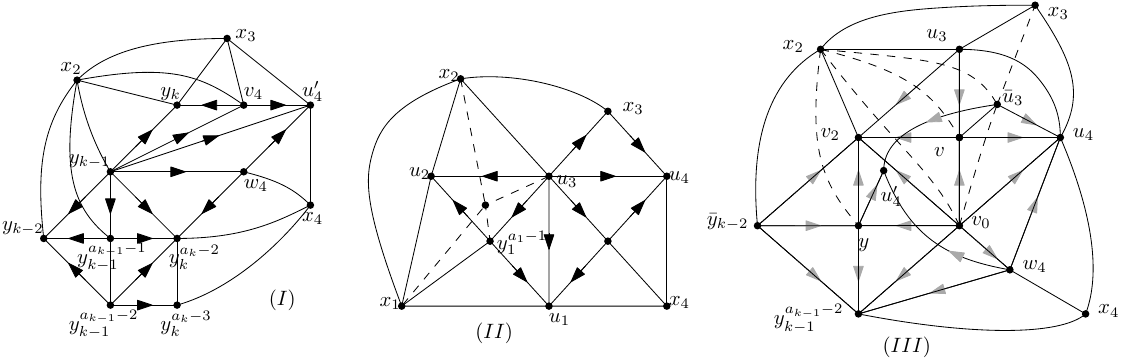}
		\caption{}
		\label{fig:intersection21}
	\end{figure}
	
	By Lemma~\ref{lem:corner1} and Proposition~\ref{prop:bestvina}, we have following three subcases.
	
	\smallskip
	\noindent
	\underline{Case 2.2.1: $d(u_1,y_k)>d(u_1,y_{k-1})>d(u_1,y_{k-2})$.} 	By the above Claim, we replace $u_4$ by $u'_4\in X_3\cap X_4$ to obtain another quadruple in $\Xi_{\min}$. See Figure~\ref{fig:intersection21} (I) for the following discussion. As $y_{k-1}$ is a common lower bound for $\{u'_4,y^{a_k-2}_k\}$ in $\mathcal P$, they have a meet, denoted by $w_4$, in $\mathcal P$. Redefine $v'_4$ to be the meet of $\{u_3,u'_4\}$. Then we still have $v_4\sim x_3$ by Corollary~\ref{cor:convex}. Since $y_{k-1}$ is a common lower bound for $\{u_3,u'_4,y^{a_k-2}_k\}$, we obtain $y_{k-1}\le v_4$ and $y_{k-1}\le w_4$. If $y^{a_{k-1}-1}_{k-1}=y^{a_k-2}_k$, then we deduce from $y_{k-1}<y^{a_{k-1}-1}_{k-1}$ and $x_4\sim y^{a_{k-1}-1}_{k-1}\le y_{k-2}$ that $x_4\sim y_{k-2}$ and $X_2\cap X_4\neq\emptyset$. Suppose $y^{a_{k-1}-1}_{k-1}\neq y^{a_k-2}_k$. As $\bar X_4$ is convex, $y^i_k\in \bar X_4$ for $1\le i\le a_k-2$. We assume $a_{k-1}\ge 3$, otherwise $X_2\cap X_4\neq\emptyset$.
	Consider
	\begin{center}
		$y_{k-1}w_4x_4y^{a_k-3}_ky^{a_{k-1}-2}_{k-1}y^{a_{k-1}-1}_{k-1}$ around $y^{a_k-2}_k$.
	\end{center}
	By Lemma~\ref{lem:generalized 6-cycle}, either $\{w_4,y^{a_k-3}_k\}$ have a common lower bound $p$, or $x_4\sim y^{a_{k-1}-1}_{k-1}$. In the former case, $y^{a_k-3}_k\ge p\le u'_4$, implying $d(u_1,u'_4)\le d(u_1,u_4)-1$, contradiction. The latter case implies 
$X_2\cap X_4\neq\emptyset$.

	\begin{figure}[h]
		\centering
		\includegraphics[scale=1]{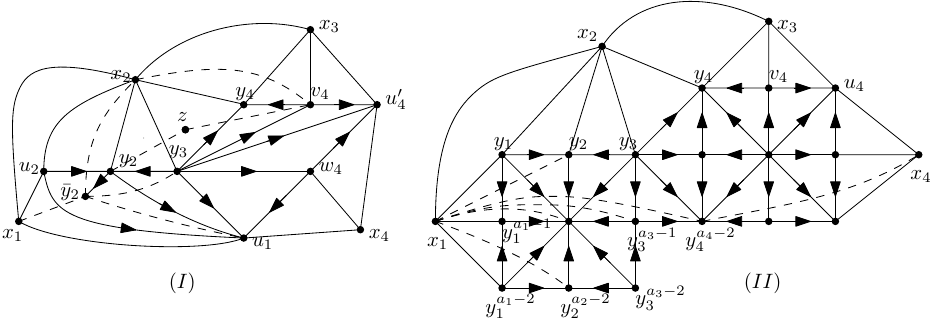}
		\caption{}
		\label{fig:intersection22}
	\end{figure}
	
	\medskip
	\noindent
	\underline{Case 2.2.2: $k=4$ and $d(u_1,y_1)=d(u_1,y_2)=d(u_,y_3)<d(u_1,y_4)$.} 
	Suppose $d(u_1,u_2)=1$. Then by the Claim, we can replace $u_4$ by $u'_4$ so $y_3\le u'_4$. See Figure~\ref{fig:intersection22} (I). Let $w_4$ be as before. Then $y_3\le v_4$ and $y_3\le w_4$. If $y_4$ is not of type $\hat t'_n$, then $x_2\sim v_4$ and we consider $x_2v_4u'_4w_4u_1y_2$ in $\lk(y_3,\Delta_\Lambda)$. By Lemma~\ref{lem:generalized 6-cycle}, either $x_2\sim w_4$, in which case $X_2\cap X_4\neq\emptyset$; or $\{y_2,v_4\}$ have a common upper bound $z\in \mathcal P$. As $v_4$ is not of type $\hat t'_1$, $z\sim x_3$. If $y_1$ is not of type $\hat t'_1$, then $x_1\sim y_1\le y_2\le z$ implies that $z\sim x_1$ and $X_1\cap X_3\neq\emptyset$. If $y_1$ is of type $\hat t'_1$, then by Lemma~\ref{lem:4-cycle replace}, there is $\bar y_2\in \mathcal P$ with $y_2\le \bar y_2\le y^{a_2-1}_2$ and $\bar y_2\sim\{x_1,x_2\}$. Then we repeat the previous argument with $y_2$ by $\bar y_2$ (i.e. consider $x_2v_4u'_4w_4u_1\bar y_2$ in $\lk(y_3,\Delta_\Lambda)$ and conclude as before, noting that $\tau(\bar y_2)>1$ as $\bar y_2\ge y_2>y_1$). When $y_4=u_3$ is of type $\hat t'_n$, by Lemma~\ref{lem:4-cycle replace}, there exists $\bar y_4\in \mathcal P$ with $y_3\le \bar y_4\le v_4$ and $\bar y_4\sim\{x_2,x_3\}$. Then $\bar y_4\le u'_4$. Then we repeat the previous argument with $y_4$ replaced by $\bar y_4$, unless $\bar y_4=y_3$. In that case $y_3\sim x_3$ and we  choose $q\in \mathcal P^-(y_3,x_2,x_3)$. Replacing $u_3$ by $q$ decreases \eqref{eq:ds5}, as $q\le y_3\le v_4<u_4$ and $q\le y_3\le y_2>u_2$.

	Suppose $d(u_1,u_2)\ge 2$. See Figure~\ref{fig:intersection22} (II). As $x_1\sim y^{a_1-1}_1\le y^{a_2-1}_2$, $x_1\sim  y^{a_2-1}_2$. By Lemma~\ref{lem:convex}, $x_1\sim y^i_2$ for $i\le a_2-1$.
	If $y_1$ is not of type $\hat t'_1$, then $x_2\sim y_2$. 
	By Lemma~\ref{lem:2stepin}, $x_4\sim y^{a_4-2}_4$. By considering $x_1y_2y_3y^{a_3-1}_3y^{a_3-2}_3y^{a_2-2}_2$  and repeat the argument in Lemma~\ref{lem:2stepin}, we obtain $x_1\sim y^{a_4-2}_4$. Let $\bar u_1$ be a maximal vertex in $\mathcal P$ with $y^{a_4-2}_4\le \bar u_1$. As $y^{a_4-2}_4$ is not of type $\hat t'_1$ ($y^{a_4-1}_4<y^{a_4-2}_4$), $\bar u_1\sim\{x_1,x_4\}$. Then
	\begin{align*}
		&	d(\bar u_1,u_2)\le 3, d(\bar u_1,u_4)\le 2, d(\bar u_1,u_3=y_4)\le 2;\\
		& d(u_1,u_2)\ge 2, d(u_1,u_4)\ge 3,d(u_1,u_3)\ge 3.
	\end{align*} 
	So replacing $u_1$ by $\bar u_1$ gives another element in $\Xi_{\min}$ with smaller $d(u_1,u_3)$.

	Now assume $y_1$ is of type $\hat t'_1$. By Lemma~\ref{lem:4-cycle replace} there is $\bar y_2\in \mathcal P$ with $y_2\le \bar y_2\le y^{a_2-1}_2$ and $\bar y_2\sim\{x_1,x_2\}$. If $d(\bar y_2,u_1)<d(y_2,u_1)=d(u_2,u_1)$, as $d(\bar y_2,u_3)=2=d(u_2,u_3)-1$, by replacing $u_1$ by an element in $\mathcal P^+(\bar y_2,x_1,x_2)$ we decrease the value of \eqref{eq:ds5}, contradiction. So $d(\bar y_2,u_1)=d(y_2,u_1)$, in particular, $\bar y_2y^{a_2-1}_2y^{a_2-2}_2\cdots y^1_2$ is a geodesic, and we repeat the previous paragraph with $y_2$ replaced by $\bar y_2$.
	
	\medskip
	\noindent
	\underline{Case 2.2.3: $k=2$ and $d(u_1,u_2)<d(u_1,u_3)$, or $k=3$ and $d(u_1,u_2)=d(u_1,u_3)$.} This is identical to Case 2.1, except in \eqref{eq:6cycle} we consider $u_1y^{a_3-1}_3y_3v_4u_4w_4$ around $v'_4$ where $v'_4$ is the unique interior vertex in the normal form path from $v_4$ to $u_1$. We find maximal $u'_4\in \mathcal P$ with $u'_4\ge \{y^{a_3-1}_3,v_4,w_4\}$. As $v_4>v'_4$ and $x_3\sim v_4\le u'_4$, we still have $x_3\sim u'_4$.

	\medskip
	\noindent
	\underline{Case 3: $d(u_3,u_2)=2$ and  $d(u_1,u_2)=d(u_1,u_3)$.}
	
	\smallskip
	\noindent
	\underline{Case 3.1: $\tau(u_3)=1$.}  Lemma~\ref{lem:corner1} implies that $d(u_1,y_1)=d(u_1,y_2)=d(u_1,y_3)$. We only need to treat the subcase  $d(v_4,u_1)>d(u_3,u_1)$ -- other subcases are identical to Case 2.1 of Lemma~\ref{lem:intersection1} as $x_2\sim x_3$. By Lemma~\ref{lem:corner2}, $v_4=u_4$. As $x_1\sim y^{a_1-1}_1\le y^{a_2-1}_2$ and $y_1<y^{a_1-1}_1$, we have $x_1\sim y^{a_2-1}_2$. Lemma~\ref{lem:2stepin} implies $y^{a_2-1}_2\sim x_4$. By replacing $u_1$ by a maximal element of $\mathcal P$ that is $\ge y^{a_2-1}_2$, we can assume $d(u_1,u_2)=1$ and $d(u_1,u_4)=2$. If $y_3$ is not of type $\hat t'_1$, then $x_3\sim y_3\le u_1$ and Lemma~\ref{lem:transitive} imply that $u_1\sim x_3$, hence $X_1\cap X_3\neq\emptyset$. So we assume $y_3$ has type $\hat t'_1$.
	Let $u_4w_4u_1$ be the normal form path from $u_4$ to $u_1$.

	By Lemma~\ref{lem:4-cycle replace} applied to $x_1x_2y_2u_1$ around $y_1$, there exists $\bar y_2$ such that $y_2\le \bar y_2\le u_1$ and $\bar y_2\sim\{x_1,x_2\}$. Then $\bar y_2\ge y_2>y_3$ and we consider
	\begin{center}
		$\bar y_2x_2x_3u_4\ast u_1$ around $u_3$
	\end{center}
	with $\ast=w_4$ if $w_4\neq u_3$ and $\ast=x_4$ if $w_4=u_3$. Lemma~\ref{lem:generalized 6-cycle} (2) implies that either $x_2\sim \ast$, which implies $X_2\cap X_4\neq\emptyset$; or there is an element $p\in \mathcal P$ with $\bar y_2\le p\sim x_3$, which implies $p\in X_1\cap X_3$ (as $x_1\sim \bar y_2$).

	\medskip
	\noindent
	\underline{Case 3.2: $\tau(u_3)=n$.}  If $d(v_4,u_1)>d(u_3,u_1)$, then $v_4=u_4$ by Lemma~\ref{lem:corner2} and we repeat the argument in Lemma~\ref{lem:intersection1} Case 2.2 Figure~\ref{fig:intersection12} (I).
	The case of $d(v_4,u_1)<d(u_3,u_1)$ is identical to Lemma~\ref{lem:intersection1} Case 2.2 Figure~\ref{fig:intersection12} (II). Now we assume $d(v_4,u_1)=d(u_3,u_1)$. By Lemma~\ref{lem:corner2}, $d(u_1,u_3)=d(u_1,u_4)$ and $d(u_3,u_4)=2$, and we are reduced to Case 2.
	
	\medskip
	\noindent
	\underline{Case 4: at least one of $d(u_3,u_2)$ or $d(u_3,u_4)$ is $1$.} By Proposition~\ref{prop:bestvina}, Lemma~\ref{lem:corner1}, Lemma~\ref{lem:corner2}, Case 2 and Case 3, we assume $d(u_1,u_3)\neq d(u_1,v_i)$ for $i=2,4$. Similar to Lemma~\ref{lem:intersection1} Case 4, we are reduced to consider either $d(u_1,v_i)>d(u_1,u_3)$ for $i=2,4$, or  $d(u_1,v_i)<d(u_1,u_3)$ for $i=2,4$. 
	
	In the former case, Lemma~\ref{lem:corner2} and Lemma~\ref{lem:corner1} implies that $v_i=u_i$ for $i=2,4$ and $\tau(u_3)=1$. As $x_4\sim y^{a_1-2}_1\sim x_1$ by Lemma~\ref{lem:2stepin}, up to replacing $u_1$ by a maximal vertex of $\mathcal P$ which is $\ge y^{a_1-2}$, we can assume $d(u_1,u_3)=2=d(u_1,u_4)$. The rest of this case can be treated similar to the case of $d(u_1,v_4)<d(u_1,u_4)$ in the beginning of Case 2, see Figure~\ref{fig:intersection21} (II), which can be compared to Figure~\ref{fig:intersection20} (II).

	It remains to consider $d(u_1,v_i)<d(u_1,u_3)$ for $i=2,4$. Suppose $\tau(u_3)=n$. If $d(u_2,u_3)>1$, then by Lemma~\ref{lem:corner2}, Case 2 and Case 3, we can assume $u_3$ is $u_2$-good, in which case we use Remark~\ref{rmk:double descent}. Now suppose $d(u_2,u_3)=1$. If $u_3$ is not of type $\hat t'_n$, then $x_2\sim u_3\ge v_4$ implies $x_2\sim v_4$ and we replace $u_3$ to decrease $d(u_1,u_3)$ as in Lemma~\ref{lem:intersection1} Case 1. Suppose $u_3$ is of type $\hat t'_n$. By considering $x_2x_3v_4vv_2$ around $u_3$, Lemma~\ref{lem:5cycle} and Assumption~\ref{assum:corner1} (1) imply that either $x_2\sim v_4$ or $x_3\sim v$. The former leads to decreasing $d(u_1,u_3)$ as before, so it suffices to consider $x_3\sim v$. If $v=u_2$, then $X_1\cap X_3\neq\emptyset$. If $v\neq u_2$, as $u_2\le v$, we have $\tau(v)\ge 2$. Then $x_3\sim v\le v_0$ and Lemma~\ref{lem:transitive} imply $x_3\sim v_0$. However, $x_1\sim y^{a_1-1}_1\le v_0$ and $y^{a_1-1}_1>u_2$, so $x_1\sim v_0$ and $v_0\in X_1\cap X_3$. This finishes the subcase $\tau(u_3)=n$.

 We assume $\tau(u_3)=1$ for the rest of the discussion. We also assume $u_3$ is of type $\hat t'_1$, otherwise $x_3\sim v_2$ and we replace $u_3$ by an element in $\mathcal P^+(v_2,x_2,x_3)$ to decrease $d(u_1,u_3)$. If $d(u_3,u_4)>1$, then we are either reduced to Case 2 or Remark~\ref{rmk:double descent}. So we assume in addition that $d(u_3,u_4)=1$.

	We first assume $u_2\neq v_2$. See Figure~\ref{fig:intersection21} (III) for the following discussion. By Lemma~\ref{lem:corner1} and Proposition~\ref{prop:bestvina}, $d(u_3,u_1)>d(y_{k-1},u_1)\ge d(y_{k-2},u_1)$. Let $\bar y_{k-2}=y_{k-2}$ if $d(y_{k-2},u_1)<d(y_{k-1},u_1)$, and $\bar y_{k-2}=y^{a_{k-2}-1}_{k-2}$ if $d(y_{k-2},u_1)=d(y_{k-1},u_1)$. Then $x_2\sim \bar y_{k-2}$. We may assume $a_{k-1}\ge 3$, otherwise $\bar y_{k-2}\in X_2\cap X_4$.
	By considering $x_2x_3u_4vv_2$ in $\lk(u_3,\Delta_\Lambda)$ and Lemma~\ref{lem:5cycle}, we know either $v_2\sim x_3$ in which case we replace $u_3$ as in Lemma~\ref{lem:intersection1} Case 1, or $x_2\sim v$. If $\tau(v)=n$, then $v_2=v=u_4$ and $v_2\sim x_3$ again. Suppose $\tau(v)<n$. Then $x_2\sim v_0$. %
	Lemma~\ref{lem:2stepin} implies that $x_4\sim y^{a_{k-1}-2}_{k-1}$. Let $w_4$ be the meet of $\{y^{a_{k-1}-2}_{k-1},u_4\}$ in $\mathcal P$. Then $v_0\le w_4$ and $w_4\sim x_4$. Assume $v_0\neq w_4$, otherwise $w_4\in X_2\cap X_4$. Let $y$ be the join of $\{\bar y_{k-2},v_0\}$ in $\mathcal P$. Then $x_2\sim y$ and $y_{k-1}>y<y^{a_{k-1}-2}_{k-1}$.

	Assume $y\neq v_0$. 
	Then there is $\bar u_3\in \mathcal P$ with $v\le \bar u_3\le u_4$ and $\bar u_3\sim\{x_2,x_3\}$ (Lemma~\ref{lem:4-cycle replace}). So $v_0< \bar u_3$. Consider
	\begin{center}
		$x_2\bar u_3u_4w_4y^{a_{k-1}-2}_{k-1}y$ around $v_0$.
	\end{center}
By Lemma~\ref{lem:generalized 6-cycle}, either $x_2\sim w_4$ which implies $X_2\cap X_4\neq\emptyset$, or $\{\bar u_3,w_4,y\}$ have a common upper bound $u'_4\in \mathcal P$ which is maximal in $\mathcal P$. In particular,  $\{y,\bar u_3\}$ has the join in $\mathcal P$, denoted by $u'_3$. We deduce from $x_3\sim \bar u_3\le u'_3$ that $x_3\sim u'_3$. As $x_2\sim \{y,\bar u_3\}$, Corollary~\ref{cor:convex} (3) implies that $x_2\sim u'_3$.
As  $\tau(\bar u_3)>1$ ($\bar u_3>v_0$) and $\tau(w_4)>1$ ($w_4>v_0$), we have $u'_4\sim\{x_3,x_4\}$. 
Take $u''_3\in \mathcal P^+(u'_3,x_2,x_3)$. Then $u''_3\ge u'_3\ge y\ge \bar y_{k-2}$ and $u''_3\ge u'_3\ge \bar u_3$. Hence 
	\begin{align*}
		& d(u''_3,u_2)\le d(u''_3,\bar y_{k-2})+d(\bar y_{k-2},u_2)=d(u_3,u_2)-1,\\
		& d(u''_3,u'_4)\le d(u''_3,\bar u_3)+d(\bar u_3,u'_4)=2,\\
		&d(u''_3,u_1)\le d(u''_3,\bar y_{k-2})+d(\bar y_{k-2},u_1)=d(u_3,u_1)-1.
	\end{align*}
Replacing $u_3,u_4$ by $u''_3,u'_4$  gives an element in $\Xi_{\min}$ with smaller value of $d(u_1,u_3)$.
	
	If $y=v_0$, then $\bar y_{k-2}\le v_0\le \bar u_3$. Take $u'_3\in\mathcal P^+(\bar u_3,x_2,x_3)$. Then $\bar y_{k-2}\le \bar u_3\le u'_3$. Similar to the previous paragraph, replacing $u_3$ by $u'_3$ gives another element in $\Xi_{\min}$ with smaller value of $d(u_1,u_3)$.
	
Now consider $u_2=v_2$. As before we can assume $x_2\sim v$, hence $x_2\sim v_0$. Thus $d(u_1,u_2)\ge 2$, otherwise $v_0=u_1\in X_2\cap X_4$.	Let $w_4$ be as before. If $v_0$ is not of type $\hat t'_1$ and $v_0\in \{y^{a_1-1}_1,w_4\}$, then $x_1\sim u_4$ and $u_4\in X_1\cap X_3$ when $v_0=y^{a_1-1}_1$, and $x_4\sim u_2$ and $u_2\in X_2\cap X_4$ when $v_0=w_4$. Now assume either $v_0$ is of type $\hat t'_1$, or $v_0\not\in \{y^{a_1-1}_1,w_4\}$.
Consider
	\begin{center}
		$\ast u_2vu_4\ast' y^{a_1-2}_1$ around $v_0$,
	\end{center}
where $\ast=y^{a_1-1}_1$ if $y^{a_1-1}_1\neq v_0$ and $\ast=x_1$ otherwise, and $\ast'=w_4$ if $w_4\neq v_0$ and $\ast'=x_4$ otherwise.
By Assumption~\ref{assum:corner1} (1) there is a maximal element $p\in \mathcal P$ with $p\sim\{\ast,v,\ast'\}$. It follows that $p\sim \{x_1,x_4\}$. As $d(v,u_i)\le 1$ for $2\le i\le 4$, we obtain
$d(p,u_i)\le 2$ for $2\le i\le 4$, so replacing $u_1$ by $p$ gives another element in $\Xi_{\min}$ with smaller $d(u_1,u_3)$. 
\end{proof}

\subsection{The third intersection lemma}

\begin{lem}
	\label{lem:45wheel}
	Suppose Assumption~\ref{assum:corner3} holds. Suppose $x_1,x_2$ are two adjacent vertices in $\Delta_\Lambda$ such that $x_1$ has type $\hat \alpha$ and $x_2$ has type $\hat \alpha'$. Let $x$ be a vertex in $\bar\Delta_{\Lambda,\Lambda'}$.
	\begin{enumerate}
		\item For any generalized 4-cycle $x_1x_2y_3y_4$ of $\Delta_{\Lambda}$ with center $x$ such that $y_3,y_4$ are comparable elements in $\mathcal P$ and $x$ is a common upper bound for $\{y_3,y_4\}$ in $\mathcal P$, either $x_1\sim y_3$ or $x_2\sim y_4$;
		\item For any generalized 5-cycle $x_1x_2y_3y_4y_5$ of $\Delta_\Lambda$ with center $x$ such that $y_3\ge y_4\le y_5$ in $\mathcal P$ and $x$ is a common upper bound for $\{y_3,y_4,y_5\}$ in $\mathcal P$, either $x_1\sim y_3$ or $x_2\sim y_5$.
	\end{enumerate}
\end{lem}

\begin{proof}
	For Assertion 1, we only treat the case $y_3\le y_4$. The other case is similar. Assume $x\neq y_4$ and $x\neq y_3$, otherwise we are done. If $y_3$ is not of type $\hat t_1$, then Lemma~\ref{lem:transitive} implies $x_2\sim y_4$. Now assume $y_3$ is of type $\hat t_1$. Suppose $x$ is of type $\widehat T$ for $T\subset \Lambda$. We can assume $T\cap \{t_1,t'_1\}=\emptyset$, otherwise $x_2\sim y_4$ by Lemma~\ref{lem:transitive}. 
	Suppose $y_4$ has type $\hat t_4$.
	By Lemma~\ref{lem:link},  we view $x_1x_2y_3y_4$ as a generalized 4-cycle in $\Delta^\sigma_{\Lambda\setminus T}$,  where $\sigma$ is the smallest simplex in $\Delta_\Lambda$ containing $x$. Let $\Lambda_0$ be the linear subdiagram from $\alpha$ to $\alpha'$, endowed with the linear order with $\alpha'$ being maximal. Then the induced poset on $(\Delta^{\sigma}_{\Lambda\setminus T,\Lambda_0})^0$ is bowtie free, and $x_2$ is a common upper bound for $\{x_1,y_3\}$ in $((\Delta^\sigma_{\Lambda\setminus T,\Lambda_0})^0,\le)$. By Lemma~\ref{lem:posets}, $x_1$ and $y_3$ have the join $y\in ((\Delta^\sigma_{\Lambda\setminus T,\Lambda_0})^0,\le)$. By Lemma~\ref{lem:4cycle diagonal} applied to $x_1x_2y_3y$ in $\Delta^\sigma_{\Lambda\setminus\{T\}}$, we conclude $y\sim x_2$. Similarly $y\sim x_4$.
	Suppose $y$ has type $\hat t$. If $x_1\nsim y_3$, then $t\notin\{\alpha,t_1\}$. Hence $t$ is contained in the line segment between $\alpha'$ and the vertex between $t_1$ and $t'_1$. If $\tau(y_4)\ge 3$, then $t$ separates $T_4$ from $\alpha'$, and $x_2\sim y_4$ by Lemma~\ref{lem:transitive}. If $\tau(y_4)=1$, then $y_4=y_3$ and $x_2\sim y_4$. If $\tau(y_4)=2$, then $y_4$ is the middle point of an edge in $\Delta_{\Lambda}$ that contains $y_3$ as a vertex, hence $y_3\sim x_1$ follows from $y_4\sim x_1$.
	
	For Assertion 2, similar to the proof of Lemma~\ref{lem:generalized 6-cycle}, up to a small adjustment, we can view $x_1x_2y_3y_4y_5$ as in $\Delta^*_{\Lambda\setminus\{t_n\}}$ or  $\Delta^*_{\Lambda\setminus\{t'_n\}}$ for appropriate vertex $*$. Now Assertion 2 follows from Lemma~\ref{lem:5cycle etendard} and Assumption~\ref{assum:corner3} (1) (2), with the role of $t_4,t_3$ in Lemma~\ref{lem:5cycle etendard} played by $\alpha,\alpha'$ respectively. 
\end{proof}

\begin{lem}
	\label{lem:intersection3}
	Under Assumption~\ref{assum:corner3},
	let $x_1x_2x_3x_4$ be an embedded 4-cycle in $\Delta_\Lambda$ of type $\hat\alpha\hat\alpha'\hat\alpha\hat\alpha'$. Let $X_i$ be the full subcomplex of $\Delta_{\Lambda,\Lambda'}$ spanned by vertices that are adjacent to $x_i$, and let $\bar X_i$ be the subcomplex of $\bar\Delta_{\Lambda,\Lambda'}$ associated to $X_i$.
	Then either $X_1\cap X_3\neq\emptyset$ or $X_2\cap X_4\neq\emptyset$. 
\end{lem}

\begin{proof}
	Let  $(u_1,u_2,u_3,u_4)\in \Xi_{\min}$ be in previous intersection lemmas. We aim show either the conclusion of the lemma is true, or we can replace some of the $u_i$ to obtain another element in $\Xi_{\min}$ such that the value of $d(u_1,u_3)$ is strictly smaller. Let 
	$v_2=y_{k-1},v_4,v,v_0$ be as in Lemma~\ref{lem:intersection1}.

	\medskip
	\noindent
	\underline{Case 1: $d(u_1,v_i)<d(u_1,u_3)$ for $i=2,4$; and $u_3$ is either $u_2$-good or $u_4$-good.} 
	
	\noindent	By Lemma~\ref{lem:corner3}, the assumption of Case 1 holds true if $d(u_i,u_3)\ge 2$ and $d(u_i,u_1)\neq d(u_3,u_1)$ for $i=2,4$.
	We first consider $\tau(u_3)=1$. If $u_3$ is not of type $\hat t_1$, then $x_2\sim v_4$. If $u_3$ is of type $\hat t_1$, then $x_3\sim v_2$. In both cases we conclude in a similar as the beginning of Lemma~\ref{lem:intersection1} Case 1. Now  assume $\tau(u_3)=n$. Then $v_2\le v\ge v_4$ and $v<u_3$. If $\tau(v)=1$, then $v_2=v_4$, in particular, $x_2\sim v_4$. Hence we assume $\tau(v)>1$.
	
	If $v_4$ is not of type $\hat t'_1$, then $x_3\sim v$. By applying Lemma~\ref{lem:45wheel} to $x_2x_3vv_2$ with center $u_3$, we know either $x_3\sim v_2$ in which case we repeat the previous argument, or $x_2\sim v$. As $\tau(v)>1$, we obtain $v_0\sim\{x_2,x_3\}$. Then replacing $u_3$ by an element in $\mathcal P^+(v_0,x_2,x_3)$ gives another element in $\Xi_{\min}$ with smaller value of $d(u_1,u_3)$. The case of $v_2$ is not of type $\hat t_1$ is symmetric. 
	
	\begin{figure}[h]
		\centering
		\includegraphics[scale=1]{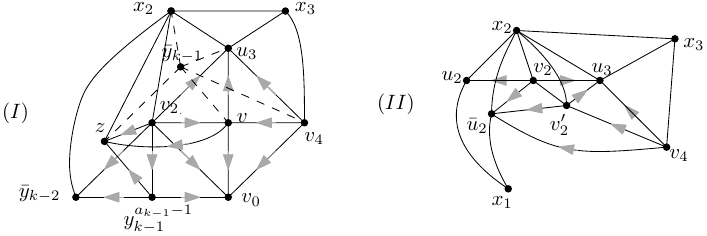}
		\caption{}
		\label{fig:intersection31}
	\end{figure}
	
	Now we assume $v_4$ is of type $\hat t'_1$ and $v_2$ is of type $\hat t_1$. Suppose $u_3$ is $u_2$-good (the other case is symmetric). See Figure~\ref{fig:intersection31} (I) for the following discussion. As $v_4\le v\ge v_2$, we know $v\neq v_2$ and $v\neq v_4$. Let $\bar y_{k-2}=y_{k-2}$ if $d(y_{k-2},u_1)<d(v_2,u_1)$, and $\bar y_{k-2}=y^{a_{k-2}-1}_{k-2}$ if $d(y_{k-2},u_1)=d(v_2,u_1)$. As $y_{k-2}$ is not of type $\hat t_1$ ($y_{k-2}>y_{k-1}$), we have $x_2\sim \bar y_{k-2}$. We consider
	\begin{center}
		$x_2u_3vv_0y^{a_{k-1}-1}_{k-1}\bar y_{k-2}$  with center $v_2$.
	\end{center}
By Assumption~\ref{assum:corner1} (1), there is a maximal element $z\in \mathcal P$ such that $z\sim\{x_2,y^{a_{k-1}-1}_{k-1},v,v_2\}$.
	
	We claim either $x_3\sim z$ or $x_2\sim v_4$.
	As $z\ge v_2\le u_3$, let $\bar y_{k-1}$ be the meet of $\{\bar y_{k-2},u_3\}$ in $\mathcal P$. 
	As $z\ge v\le u_3$, we have $\bar y_{k-1}\ge v\ge v_4$. By Corollary~\ref{cor:convex} (3), $\bar y_{k-1}\sim x_2$. By Lemma~\ref{lem:45wheel} (1) applied to $x_2x_3v_4\bar y_{k-1}$ (with center $u_3$), either $x_2\sim v_4$ in which case the claim follows, or $x_3\sim \bar y_{k-1}$. If $\bar y_{k-1}$ is not of type $\hat t'_1$, then we deduce from $\bar y_{k-1}\le z$ that $x_3\sim z$. If $\bar y_{k-1}$ is of type $\hat t'_1$, as $v_4\le \bar y_{k-1}$ and $v_4$ is of type $\hat t'_1$, we have $v_4=\bar y_{k-1}$, so $x_2\sim v_4$. 
	
	We only need to treat the case $x_3\sim z$. Note that $d(z,u_4)\le d(z,v_4)+d(v_4,u_4)=1+d(v_4,u_4)=d(u_3,u_4)$. Moreover, $d(z,u_2)\le d(z,v_2)+d(v_2,u_3)\le d(u_3,u_2)$, and $d(z,u_1)\le d(z,y^{a_{k-1}-1}_{k-1})+d(y^{a_{k-1}-1}_{k-1},u_1)\le d(u_1,u_3)-1$. Thus replacing $u_3$ by $z$ gives another element in $\Xi_{\min}$ with smaller value of $d(u_1,u_3)$.

	\medskip
	\noindent
	\underline{Case 2: $d(u_3,u_2)=2$ and $d(u_1,u_2)=d(u_1,u_3)$.} By Lemma~\ref{lem:corner3} and Proposition~\ref{prop:bestvina}, $\tau(u_3)=n$.
	
	\smallskip
	\noindent
	\underline{Case 2.1: $d(u_1,v_2)<d(u_1,u_3)$.} By Lemma~\ref{lem:corner3}, $v_2$ is of type $\hat t_1$. We assume $d(u_1,u_2)\ge 2$, otherwise $X_2\cap X_4\neq\emptyset$. If $u_3$ is $u_4$-good, then we are in Case 1. Suppose $u_3$ is not $u_4$-good. Then Lemma~\ref{lem:corner3} and Proposition~\ref{prop:bestvina} imply that either $d(u_3,u_4)=2$ and $d(u_1,u_4)=d(u_1,u_3)$, or $u_4=v_4$ and $d(u_1,u_4)<d(u_1,u_3)$. We first treat  $d(u_3,u_4)=2$ and $d(u_1,u_4)=d(u_1,u_3)$. By Lemma~\ref{lem:2stepin}, $v_0\sim\{x_1,x_4\}$. Let $\bar u_1$ be a maximal element $\mathcal P$ with $\bar u_1\ge v_0$. As $\tau(v_0)>1$ ($v_0>v$), we have $\bar u_1\sim\{x_1,x_4\}$. Up to replacing $u_1$ by $\bar u_1$, we can assume $d(u_1,u_i)=2$ for $i=2,3,4$. Note that $v_2\le y^{a_1-1}_1$. If $v_2=y^{a_1-1}_1$, as $v_2$ is of type $\hat t_1$ and $v_2<u_3$, we know $x_1\sim u_3$ and $X_1\cap X_3\neq\emptyset$. Suppose $v_2<y^{a_1-1}_1$.
	Applying Lemma~\ref{lem:45wheel} (1) to $x_1x_2v_2y^{a_1-1}_1$, we obtain either $x_2\sim y^{a_1-1}_1$ in which case $x_2\sim u_1$ and $X_2\cap X_4\neq\emptyset$; or $x_1\sim v_2$ in which case $X_1\cap X_3\neq\emptyset$ as before. If $u_4=v_4$ and $d(u_1,u_4)<d(u_1,u_3)$, then we still have $v_0\sim\{x_1,x_4\}$, hence we finish as before.
	
	\medskip
	\noindent
	\underline{Case 2.2: $d(u_1,v_2)=d(u_1,u_3)$.} By Lemma~\ref{lem:corner3} and Proposition~\ref{prop:bestvina}, either $d(u_3,u_4)=2$ and $d(u_3,u_1)=d(u_4,u_1)$, or $d(v_4,u_1)<d(u_3,u_1)$. We first treat the former case.
	Then either $d(u_1,u_2)=1$, or $v_0\sim\{x_1,x_4\}$ by Lemma~\ref{lem:2stepin}. So we can assume $d(u_1,u_i)\le 2$ for $i=2,3,4$ as in Case 2.1. Applying Lemma~\ref{lem:45wheel} (2) to $x_1x_2v_2y^{a_2-1}_2y^{a_1-1}_1$ gives either $x_2\sim y^{a_1-1}_1$ or $x_1\sim v_2$. In the latter case as $v_2<u_3$ and $v_2$ is not of type $\hat t'_1$ ($v_2>y^{a_2-1}_1$), we obtain $x_1\sim u_3$ and $X_1\cap X_3\neq\emptyset$. In the former case, if $y^{a_1-1}_1$ is not of type $\hat t_1$, then $x_2\sim u_1$ and $X_2\cap X_4\neq\emptyset$; if $y^{a_1-1}_1$ is of type $\hat t_1$, then $y^{a_2-1}_2=y^{a_1-1}_1$ (as $y^{a_2-1}_2\le y^{a_1-1}_1$) and $x_1\sim y^{a_1-1}_1\le u_3$ implies that $x_1\sim u_3$ and $X_1\cap X_3\neq\emptyset$. 
	
	It remains to treat the case $d(v_4,u_1)<d(u_3,u_1)$. See Figure~\ref{fig:intersection31} (II) for the following.
	By the Claim before Case 2.2.1 of Lemma~\ref{lem:intersection2}, there is a maximal element $\bar u_2\in \mathcal P$ such that $\bar u_2\sim\{x_1,x_2,v_2,v_4\}$. As $d(\bar u_2,u_3)\le 2$ and $$d(\bar u_2,u_1)\le d(\bar u_2,v_4)+d(v_4,u_1)\le d(u_2,u_1),$$ we can replace $u_2$ by $\bar u_2$ to obtain another element in $\Xi_{\min}$. As $\bar u_2\ge v_2\le u_3$, let $v'_2$ be the meet of $\{\bar u_2,u_3\}$ in $\mathcal P$. Then $x_2\sim v'_2$. As $\bar u_2\ge v_4\le u_3$, we have $v_4\le v'_2$. Consider $v'_2x_2x_3v_4$, by Lemma~\ref{lem:45wheel} (1), either $x_2\sim v_4$, in which case we replace $u_3$ by $v_4$ to obtain another element in $\Xi_{\min}$ with smaller value of $d(u_1,u_3)$; or $x_3\sim v'_2$. In the latter case, if $v'_2=v_4$, then $x_2\sim v_4$ and we finish as before. If $v'_2\neq v_4$, then $\tau(v'_2)>1$. Hence $x_3\sim v'_2<\bar u_2$ implies $x_3\sim \bar u_2$ and $X_1\cap X_3\neq\emptyset$.
	
	\begin{remark}
		\label{rmk:relax}
		In the treatment of the subcase $d(v_4,u_1)<d(u_3,u_1)$, we do not use the assumption that $x_1$ and $x_2$ are adjacent in $\Delta_\Lambda$.
	\end{remark}

	\medskip
	\noindent
	\underline{Case 3: $d(u_3,u_4)=2$ and $d(u_1,u_4)=d(u_1,u_3)$.} This is symmetric to Case 2.
	
	\medskip
	\noindent
	\underline{Case 4: $d(u_3,u_2)=1$ or $d(u_3,u_4)=1$.} We only treat $d(u_3,u_2)=1$ as the other case is symmetric. If $\tau(u_3)=n$, then $d(u_1,u_2)<d(u_1,u_3)$ by Lemma~\ref{lem:corner3}. By Case 1 and Case 3, it remains to consider $d(u_3,u_4)=1$, in which case $d(u_1,u_3)>d(u_1,u_4)$ by Lemma~\ref{lem:corner3}. As $u_2<y^{a_1-1}_1$ and $y^{a_1-1}_1\le v_0$ (Lemma~\ref{lem:strip}), we obtain $x_1\sim v_0$. Similarly, $x_4\sim v_0$. If $u_2$ is not of type $\hat t_1$, then $x_2\sim u_2\le v_0$ implies $x_2\sim v_0$ and $X_2\cap X_4\neq\emptyset$. If $u_2$ is of type $\hat t_1$, then $x_1\sim u_2<u_3$ implies $x_1\sim u_3$ and $X_1\cap X_3\neq\emptyset$.
	
	Suppose $\tau(u_3)=1$. If $d(u_2,u_1)>d(u_3,u_1)$, then $u_3\le y^{a_1-1}_1$. We assume $u_3\neq y^{a_1-1}_1$ (otherwise $u_3\in X_1\cap X_3$). In particular, $\tau(y^{a_1-1}_1)>1$. Consider $x_1x_2u_3y^{a_1-1}_1$, by Lemma~\ref{lem:45wheel} (1), either $x_1\sim u_3$ in which case $X_1\cap X_3\neq\emptyset$, or $x_2\sim y^{a_1-1}_1$. As $y^{a_1-1}_1<y^{a_1-2}_1$, $x_2\sim y^{a_1-2}_1$, and we can replace $u_2$ by a maximal element in $\mathcal P$ that is $\ge y^{a_1-2}_1$ to decrease \eqref{eq:ds5}, contradiction. 
	
	Suppose $d(u_2,u_1)<d(u_3,u_1)$. If $d(v_4,u_1)>d(u_3,u_1)$, then $v_4=u_4$ by Lemma~\ref{lem:corner3}. Hence we repeat the previous paragraph by symmetry. By Lemma~\ref{lem:corner3}, $d(v_4,u_1)=d(u_3,u_1)$ is not possible. So $d(v_4,u_1)<d(u_3,u_1)$ and we repeat the first paragraph of Case 1.
\end{proof}

\begin{lem}
	\label{lem:intersection31}
Under Assumption~\ref{assum:corner3}, let $\{x_i\}_{i=1}^4$ be four vertices of $\Delta_\Lambda$ of type $\hat\alpha,\hat\alpha',\hat\alpha,\hat\alpha$. Let $\bar X_i$ be as defined before. We assume $x_2$ is adjacent to $x_1$ and $x_3$. We also assume $X_4\cap X_1$ and $X_4\cap X_3$ both contain an extremal vertex of $\bar\Delta_{\Lambda,\Lambda'}$. Then either $X_1\cap X_3\neq\emptyset$ or $X_2\cap X_4\neq\emptyset$. 
\end{lem}

\begin{proof}
	We divides into cases in the same way as the proof of Lemma~\ref{lem:intersection3}. Case 1 and Case 2 can be treated identically to Lemma~\ref{lem:intersection3}. Now we treat Case 3. By Lemma~\ref{lem:corner2}, $\tau(u_3)=n$. 
	First we consider $d(u_1,v_4)=d(u_1,u_3)$. Assume we are not in Case 2, then Lemma~\ref{lem:corner3} implies that $d(u_1,v_2)<d(u_1,u_3)$. Hence we can repeat the second paragraph of Lemma~\ref{lem:intersection3} Case 2.2, because of Remark~\ref{rmk:relax}. It remains to consider $d(u_1,v_4)<d(u_1,u_3)$. Assume that we are not in Case 1 and Case 2. Then by Lemma~\ref{lem:corner3}, $v_2=u_2$ and $d(u_1,u_2)<d(u_1,u_3)$. Lemma~\ref{lem:2stepin} implies $x_4\sim v_0$. If $u_2$ is not of type $\hat t_1$, then we deduce from $x_2\sim u_2<v_0$ that $x_2\sim v_0$, hence $X_2\cap X_4\neq\emptyset$. If $u_2$ is of type $\hat t_1$, then we deduce from $x_1\sim u_2<u_3$ that $x_1\sim u_3$, hence $X_1\cap X_3\neq\emptyset$.
	
	It remains to treat Case 4. The subcase $d(u_2,u_3)=1$ is identical to Lemma~\ref{lem:intersection3}, except the case  $d(v_4,u_1)>d(u_3,u_1)>d(u_2,u_1)$ and $\tau(u_3)=1$ in last paragraph of Lemma~\ref{lem:intersection3} Case 4, where the desired symmetry does not exist. As $d(v_4,u_1)>d(u_3,u_1)$ implies $d(u_3,u_4)=1$, we only need to treat the subcase $d(u_3,u_4)=1$. If $d(u_4,u_1)<d(u_3,u_1)$, then by Lemma~\ref{lem:corner2} and Proposition~\ref{prop:bestvina}, we are either in Case 1, or in Case 2, or $d(u_2,u_3)=1$. Now assume $d(u_4,u_1)>d(u_3,u_1)$. Lemma~\ref{lem:corner2} implies that $\tau(u_3)=1$. If $d(v_2,u_1)>d(u_3,u_1)$, then $d(u_2,u_3)=1$ and this has been already treated. If $d(v_2,u_1)=d(u_3,u_1)$, then Lemma~\ref{lem:corner3} implies that we are in Case 2. Suppose $d(v_2,u_1)<d(u_3,u_1)$. Then Lemma~\ref{lem:2stepin} implies that $v_2\sim x_4$, hence $X_2\cap X_4\neq\emptyset$.
\end{proof}

\section{Diagram Reduction}
\label{sec:diagram reduction}
Throughout this section, $\Delta_\Lambda$ is a firm, regular simplicial complex of type $S$, modeled on a doubly marked tree diagram $\Lambda$, and satisfies C$_5$.  Let $\Lambda'\subset \Lambda$ be a $\wtC$-core that is robust with respect to $\Delta_\Lambda$.  We fix an admissible partial order $\leq$ on $(\Delta^0_{\Lambda,\Lambda'})^0$. 
Let $\mathcal P=(\bar\Delta^0_{\Lambda,\Lambda'},\leq)$. For two vertices $a,b\in \Lambda$, we denote the linear subdiagram of $\Lambda$ from $a$ to $b$ by $\Lambda_{ab}$.
\subsection{Reduction under Assumption~\ref{assum:corner1}}

\begin{lem}
	\label{lem:intersection21}
	Under Assumption~\ref{assum:corner1}, let $\{x_i\}_{i=1}^3$ be vertices of $\Delta_\Lambda$ of type $\hat\alpha,\hat\alpha,\hat\beta$. Let $X_i$ and $\bar X_i$ be defined as before. Assume $x_2\sim x_3$, and $X_1\cap X_i$ contains an extremal vertex of $\bar\Delta_{\Lambda,\Lambda'}$ for $i=2,3$. Then one of the following holds true:
	\begin{enumerate}
		\item  $X_1\cap X_2\cap X_3\neq\emptyset$;
		\item there exists $p_1< p_3< p_2\in \mathcal P$ such that $x_1\sim\{p_1,p_2\}$, $x_2\sim \{p_2,p_3\}$, $x_3\sim\{p_3,p_1\}$ and $p_1$ is of type $\hat t'_1$;
		\item $x_1\sim x_3$.
	\end{enumerate}
	
\end{lem}

\begin{proof}
	Let $\Theta$ be the collection of all quadruples $(u_1,u_2,u_3)$ such that each $u_i$ is an extremal vertex of $\bar\Delta_{\Lambda,\Lambda'}$ in $\bar X_i\cap \bar X_{i-1}$ for $i\in \mathbb Z/3\mathbb Z$. For each element in $\Theta$, we consider the quantity
	\begin{equation}
		\label{eq:ds6}
		d(u_1,u_2)+d(u_2,u_3)+d(u_3,u_1).
	\end{equation}
	Let $\Theta_{\min} \subset \Theta$ be the collection of elements in $\Theta$ such that \eqref{eq:ds6} is minimized. Take $(u_1,u_2,u_3)\in \Theta_{\min}$, and assume $u_1\notin X_2$ (otherwise possibility 1 holds).

	We define $y_i$ and $y^i_j$ as Lemma~\ref{lem:corner1}. If $\tau(u_2)=1$, then Lemma~\ref{lem:corner2} and Proposition~\ref{prop:bestvina} imply that $d(u_1,y_{k-1})<d(u_1,y_k)$. Considering $(u_1,u_3,u_2)$ playing the role of $(u_1,u_2,u_3)$ in Lemma~\ref{lem:corner1} and Remark~\ref{rmk:corner1 exchange} gives that $\tau(u_3)=1$ and $k=2$, which is a contradiction.
	
	Suppose $\tau(u_2)=n$. If $d(u_2,u_3)\ge 2$, then Lemma~\ref{lem:corner2} and Proposition~\ref{prop:bestvina} imply that $d(u_3,u_1)\ge d(u_3,u_2)$; and Remark~\ref{rmk:corner1 exchange} and Proposition~\ref{prop:bestvina} imply that $d(u_3,u_1)\le d(u_2,u_1)$. Hence $d(u_1,u_3)=d(u_1,u_2)$ and $k=3$. 
	
	We first consider $d(u_1,u_2)=1$. If $u_1$ is not of type $\hat t'_1$, then $x_1\sim u_1\le u_3$ implies $u_3\in X_1\cap X_2\cap X_3$. Suppose $u_1$ is of type $\hat t'_1$. By considering $u_1y_2x_2x_3$ around $u_3$ and Lemma~\ref{lem:45wheel}, there is $\bar y_2$ with $u_1\le \bar y_2\le y_2$ and $\bar y_2\sim\{x_2,x_3\}$. If $\bar y_2=u_1$, then $u_1\in X_1\cap X_2\cap X_3$. If $\bar y_2>u_1$, then possibility 2 holds with $p_1=u_1$, $p_3=\bar y_2$ and $p_2=u_2$. 
	
	\begin{figure}[h]
		\centering
		\includegraphics[scale=1.25]{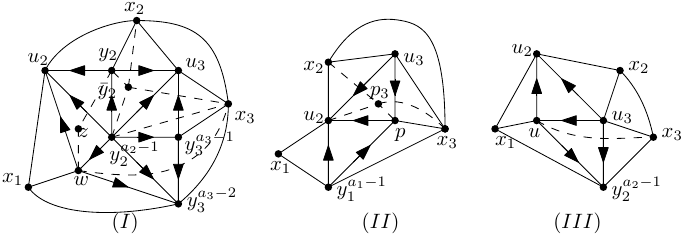}
		\caption{}
		\label{fig:3convex}
	\end{figure}
	
	Now assume $d(u_1,u_2)\ge 2$. See Figure~\ref{fig:3convex} (I) for the following. By Lemma~\ref{lem:2stepin}, $x_1\sim y^{a_3-2}_3$. Let $w$ be the meet of $u_1$ and $y^{a_3-2}_3$. Then $y^{a_2-1}_2\le w$. As $y^{a_2-1}_2\le y^{a_3-1}_3\sim x_3$ and $\tau(y^{a_3-1}_3)<n$, we have $x_3\sim y^{a_2-1}_2$.
	By considering $y^{a_2-1}_2y_2x_2x_3$ around $u_3$ and applying Lemma~\ref{lem:4-cycle replace}, there is $\bar y_2$ with $y^{a_2-1}_2\le \bar y_2\le y_2$ and $y_2\sim \{x_2,x_3\}$. Note that $y^{a_2-1}_2<\bar y_2$, otherwise we can replace $u_3$ by an element in $\mathcal P^-(y^{a_2-1}_2,x_2,x_3)$ to decrease \eqref{eq:ds6}. If $y^{a_2-1}_2=w$, then $x_1\sim x_3$ when $w$ is not of type $\hat t'_1$, or possibility 2 holds with $p_1=w,p_3=\bar y_2,p_2=u_2$ when $w$ is of type $\hat t'_1$. It remains consider $y^{a_2-1}_2<w$. By Lemma~\ref{lem:5cycle} applied to $u_2\bar y_2x_3y^{a_3-2}_3w$ around $y^{a_2-1}_2$, either $\bar y_2\sim y^{a_3-2}_3$, or $x_3\sim w$. In the former case, $\bar y_2>y^{a_3-2}_3$ is not possible, as this would imply $y_2\ge \bar y_2>y^{a_3-2}_3$ which contradicts with $d(u_1,y_2)=d(u_1,y^{a_3-2}_3)+2$. So $\bar y_2\le y^{a_3-2}_3$. As $\tau(\bar y_2)\ge 2$ and $x_2\sim \bar y_2$, we have $x_2\sim y^{a_3-2}_3$ and $y^{a_3-2}_3\in X_1\cap X_2\cap X_3$. In the latter case, let $z$ be the join of $\bar y_2$ and $w$ ($z$ exists as $\{\bar y_2,w\}\le u_2$). As $x_3\sim \{\bar y_2,w\}$, Corollary~\ref{cor:convex} implies $z\in x_3$. As $x_2\sim \bar y_2\le z\ge w\sim x_1$, $\tau(w)\ge 2$ and $\tau(\bar y_2)\ge 2$, we deduce $z\in X_1\cap X_2\cap X_3$.
	
	Suppose $\tau(u_2)=n$ and $d(u_2,u_3)=1$. First we consider $d(u_1,u_2)<d(u_1,u_3)$. See Figure~\ref{fig:3convex} (II). Lemma~\ref{lem:2stepin} implies $x_3\sim y^{a_1-1}_1$. As $y^{a_1-1}_1<u_2$, $y^{a_1-1}_1$ is not of type $\hat t'_n$. We assume $y^{a_1-1}_1$ is of type $\hat t'_1$, otherwise possibility 3 holds by Lemma~\ref{lem:transitive}.
	Let $p$ be the join of $u_3$ and $y^{a_1-1}_1$. As $u_2\ge\{u_3,y^{a_1-1}_1\}$, $p\le u_2$. Corollary~\ref{cor:convex} (3) implies $x_3\sim p$. Applying Lemma~\ref{lem:4-cycle replace} to $u_2x_2x_3p$ around $u_3$, we find $p_3$ with $p\le p_3\le u_2$ and $p_3\sim \{x_2,x_3\}$. If $p_3=u_2$, then $u_2\in X_1\cap X_2\cap X_3$. If $p_3\neq u_2$, then possibility 2 holds with $p_1=y^{a_1-1}_1$ and $p_2=u_2$. 
	It remains to consider $d(u_1,u_2)>d(u_1,u_3)$. See Figure~\ref{fig:3convex} (II). Lemma~\ref{lem:2stepin} implies $x_1\sim y^{a_2-1}_2$. Let $u$ be the meet of $u_2$ and $y^{a_2-1}_2$. Then $u_3\le u$. If $u_3=u$, then $u_3\in X_1\cap X_2\cap X_3$. Suppose $u_3<u$. If $u_3$ is not of type $\hat t'_1$, then $x_2\sim u_3\le y^{a_2-1}_2$ implies $x_2\sim y^{a_2-1}_2$, hence $y^{a_2-1}_2\in X_1\cap X_2\cap X_3$. Now suppose $u_3$ is of type $\hat t'_1$. We consider $uu_2x_2x_3y^{a_2-1}_2$ around $u_3$, then Lemma~\ref{lem:5cycle} implies that either $x_2\sim y^{a_2-1}_2$, which implies $y^{a_2-1}_2\in X_1\cap X_2\cap X_3$; or $x_3\sim u$. As $u_3<u<u_2$, $u$ is not of type $\hat t'_1$ or $\hat t'_n$. Hence $x_1\sim x_3$.
\end{proof}

\begin{prop}
	\label{prop:reduction1}
Under Assumption~\ref{assum:corner1}, the following holds true:
\begin{enumerate}
	\item $\Delta_{\Lambda,\Lambda_{\alpha\beta}}$ is bowtie free;
	\item $\Delta_\Lambda$ is $(\alpha,\bar t_n,\beta)$-\'etendard and $(t'_1,\bar t_n,\beta)$-\'etendard (if $t'_1$ exists);
	\item $\Delta_\Lambda$ is $(\beta,\bar t_1,\alpha)$-\'etendard and $(t'_n,\bar t_1,\alpha)$-\'etendard (if $t'_n$ exists).
\end{enumerate}
\end{prop}

\begin{proof}
By Lemma~\ref{lem:robust}, $\Lambda'$ is a $\wtC$-core robust with respect to $\Delta_\Lambda$.
Let $\mathcal P_\alpha$ and $\Lambda_\alpha$ be as defined before Lemma~\ref{lem:generalized 6-cycle}. By Theorem~\ref{thm:BD-robust}, $\mathcal P_\alpha$ is bowtie free and upward flag. If $t'_1$ exists, let $\Lambda_{\alpha t'_1}$ be the path from $\alpha$ to $t'_1$. Then $\Delta_{\Lambda,\Lambda_{\alpha t'_1}}$ is bowtie free --  indeed, we can enlarge $\Lambda_{\alpha t'_1}$ to a $D_n$-like subdiagram $\Lambda^+_{\alpha t'_1}$. Theorem~\ref{thm:BD-robust} implies $\Delta_{\Lambda,\Lambda^+_{\alpha t'_1}}$ satisfies labeled 4-cycle condition, hence Lemma~\ref{lem:4wheel} implies $\Delta_{\Lambda,\Lambda_{\alpha t'_1}}$ is bowtie free.

For Assertion 1, let $\mathcal P_{\alpha\beta}$ be the vertex set of $\Delta_{\Lambda,\Lambda_{\alpha\beta}}$ endowed with the partial order such that vertices of type $\hat \alpha$ are the smallest. We verify $\mathcal P_{\alpha\beta}$ satisfies the assumptions of Lemma~\ref{lem:bowtie free criterion}. The first two assumptions follow from Assumption~\ref{assum:corner1} (1). For Lemma~\ref{lem:bowtie free criterion} (3), take embedded 4-cycle $x_1x_2x_3x_4$ of type $\hat\alpha\hat\beta\hat\alpha\hat\beta$ in $\Delta_\Lambda$. By Lemma~\ref{lem:intersection1}, either there is $z\in \mathcal P$ with $z\sim\{x_1,x_3\}$, or there is $z\in \mathcal P$ with $z\sim\{x_2,x_4\}$. We only treat the former as the latter is similar. If $z$ is not type $\hat t'_1$ or type $\hat t_1\hat t'_1$, then $z\in \mathcal P_{\alpha}$. Thus $\{x_1,x_3\}$ have a common upper bound in $P_\alpha$. By previous discussion, they have a join in $\bar z\in P_{\alpha}$. By Lemma~\ref{lem:4cycle diagonal} applied to $x_1x_2x_3\bar z$ and $x_1x_4x_3\bar z$, we know $\bar z\sim\{x_2,x_4\}$. Let $\sigma$ be the smallest face of $\Delta_\Lambda$ containing $\bar z$, and suppose $\sigma$ has type $\widehat T$. If $T\cap\Lambda_{\alpha\beta}\neq\emptyset$, then there is a vertex $w\in \sigma$ of type $\hat t$ such that $t\in \Lambda_{\alpha\beta}$ and $w$ is a center for $x_1x_2x_3x_4$, as desired. Suppose $T\cap\Lambda_{\alpha\beta}=\emptyset$. Then we can view $x_1x_2x_3x_4$ as in $\Delta^\sigma_{\Lambda\setminus T,\Lambda_{\alpha\beta}}$. Hence Lemma~\ref{lem:bowtie free criterion} (3) follows from Assumption~\ref{assum:corner1} (1). 
If $z$ is of type $\hat t'_1$ or type $\hat t'_1\hat t_1$, then we can assume $z$ of type $\hat t'_1$, and repeat the previous argument with the role of $\mathcal P_\alpha$ replaced by $((\Delta_{\Lambda,\Lambda_{\alpha t'_1}})^0,\leq)$.

Since Assertions~2 and~3 are symmetric, it suffices to prove Assertion~2.
Moreover, the $(t'_1,\bar t_n,\beta)$-case of Assertion~2 is symmetric to
the special case $\alpha=t_1$ of the
$(\alpha,\bar t_n,\beta)$-case. We therefore consider only the latter case.

We verify the hypotheses of Corollary~\ref{cor:etendard criterion}.
Condition~(1) holds for $\mathcal P_\alpha$, as discussed above. Label the
consecutive vertices of the path $\Lambda_{\alpha t_n}$ by
\[
s_1=\alpha,s_2,\ldots,s_k=t_n.
\]

We claim that, for every $s_j\in\Lambda_{\alpha t_1}$ and every $6$-cycle
\[
\omega=x_1x_2x_3x_4x_5x_6
\]
in $\Delta_\Lambda$ such that $x_i$ has type $\hat s_j$ for
$i=1,3,5$, the vertices $x_2$ and $x_6$ have type $\hat t_n$ or
$\hat t'_n$, and $x_4$ has type $\hat\eta$ with $\eta\in \Lambda_{t_n\beta}\setminus\{t_n\}$, either $x_1\sim x_4$ or
the set $\{x_1,x_3,x_5\}$ has a common upper bound in
$\mathcal P_\alpha$.

Assuming the claim, Condition~(2) of
Corollary~\ref{cor:etendard criterion} follows immediately. Moreover,
whenever $s_j\notin\Lambda'$, $\Delta^*_{\Lambda\setminus\{s_j\}}$ is
weakly $(s_{j+1},\bar t_n,\beta)$-\'etendard for any vertex $*$ of type $\hat s_j$.
We next observe that, for every $s_i\in\Lambda'$ with $i<k$, 
$\Delta^*_{\Lambda\setminus\{s_i\}}$ is
$(s_{i+1},\bar t_n,\beta)$-\'etendard for any $*$ of type $\hat s_i$. Indeed,
$s_{i+1}$, $\bar t_n$, and $\beta$ lie in the same connected component of
$\Lambda\setminus\{t_1\}$. Hence Definition~\ref{def:leq} and
Assumption~\ref{assum:corner1}(4) imply that
$\Delta^*_{\Lambda\setminus\{t_1\}}$ is
$(s_{i+1},\bar t_n,\beta)$-\'etendard for any $*$ of type $\hat t_1$. Hence by Lemma~\ref{lem:link}, when $s_i\neq t_1$, for any vertex $x\in \Delta^*_{\Lambda\setminus\{t_1\}}$ of type $\hat s_i$, $\lk(x,\Delta^*_{\Lambda\setminus\{t_1\}})$ is $(s_{i+1},\bar t_n,\beta)$-\'etendard. Thus for any edge  $\sigma\subset \Delta_\Lambda$ of type $\hat s_i\hat t_1$, $\Delta^\sigma_{\Lambda\setminus\{t_1,s_i\}}$ is  $(s_{i+1},\bar t_n,\beta)$-\'etendard.
 Remark~\ref{rmk:component etendard}
then implies that $\Delta^*_{\Lambda\setminus\{s_i\}}$ is
$(s_{i+1},\bar t_n,\beta)$-\'etendard for any $*$ of type $\hat s_i$.
Thus all the hypotheses of Corollary~\ref{cor:etendard criterion} are
satisfied. It remains to prove the claim.

Let $X_1,X_2,X_3,X_4$ be the full subcomplexes of $\Delta_{\Lambda,\Lambda'}$ spanned by vertices that are adjacent or equal to $x_1,x_3,x_4,x_5$ respectively. Note that $x_2$ is an extremal vertex in $X_1\cap X_2$, and $x_6$ is an extremal vertex in $X_4\cap X_1$. Then each $X_i$ satisfies the conclusions of Corollary~\ref{cor:convex}.
By Definition~\ref{def:leq}, all items in Assumption~\ref{assum:corner1} hold true with $\alpha$ replaced by $s_j$ and $\beta$ replaced by $\eta$. Hence by Lemma~\ref{lem:intersection2}, either $X_2\cap X_4\neq\emptyset$, or $X_1\cap X_3\neq\emptyset$. 

\medskip
\noindent
\underline{Case 1: $X_2\cap X_4\neq\emptyset$.}
If $X_2\cap X_4$ contains an element which is not of type $\hat t'_1$, then
$\{x_1,x_3,x_5\}$ is pairwise upper bounded in $\mathcal P_\alpha$, hence they have a common upper bound in $\mathcal P_\alpha$. If each vertex in $X_2 \cap X_4$ is of type $\hat t'_1$, then $X_2\cap X_4$ only contain a single vertex of type $\hat t'_1$, otherwise the normal form path in $\bar\Delta_{\Lambda,\Lambda'}$ between two different vertices of type $\hat t'_1$ (Proposition~\ref{prop:existence and uniqueness} and Lemma~\ref{lem:robust}) is contained in $X_2\cap X_4$ (Corollary~\ref{cor:convex}) and this path contains vertices that are not of type $\hat t'_1$. Let $u$ be the vertex in $X_2\cap X_4$. We assume $x_3\neq x_5$, otherwise $x_2$ is a common upper bound for $\{x_1,x_3,x_5\}$ in $\mathcal P_\alpha$. As $x_4$ is a common upper bound for $\{x_1,x_3\}$ in $\mathcal P_{\alpha\beta}$, by above discussion, $\{x_1,x_3\}$ have the join, denoted $x$, in $\mathcal P_{\alpha\beta}$. If $x\in \mathcal P_{\alpha}$, then we are done by the upward flagness of $\mathcal P_{\alpha}$. Assume $x\notin \mathcal P_{\alpha}$, then $x$ is of type $\hat s$ with $s\in \Lambda_{t_n\eta}\setminus\{t_n\}$. By applying Remark~\ref{rmk:4cycle diagonal} to $x_3xx_5u$, we know $x\sim u$. By Lemma~\ref{lem:transitive}, $x_4\sim u$. 

Consider the collection of all triples of extremal vertices $(u_1,u_2,u_4)$ in $\bar\Delta_{\Lambda,\Lambda'}$ such that $u_1\in X_1\cap X_2$, $u_2\in X_2\cap X_4$ and $u_4\in X_4\cap X_1$. We take one such triple $(u_1,u_2,u_4)$ that minimizing the distance sum
\begin{equation}
	\label{eq:ds7}
	d(u_1,u_2)+d(u_2,u_4)+d(u_4,u_1).
\end{equation}
Let $\omega=y_1y_2\cdots y_k$ be the normal form path in $\bar\Delta_{\Lambda,\Lambda'}$ from $u_2=y_1$ to $u_4=y_k$. Hence $\omega\subset X_4$ by Corollary~\ref{cor:convex}. As $X_2\cap X_4$ contains the unique vertex $u$, we have $u_2=u$ and $\tau (u_2)=1$. By Lemma~\ref{lem:corner2} and Proposition~\ref{prop:bestvina}, the function $i\to d(y_i,u_1)$ is strictly increasing. By considering $(u_1,u_4,u_2)$ playing the role of $(u_1,u_2,u_3)$ in Lemma~\ref{lem:corner2}, the only possibility is $k=2$ and $\tau(u_4)=n$. Let $y^j_i$ be as in the proof of Lemma~\ref{lem:corner1}.

If $u_1=u_2$, then $u\in X_1\cap X_2\cap X_4$. By applying C$_4$ to $ux_ix_{i+1}x_{i+2}$ for $i=1,3,5$ and replacing $\{x_2,x_4,x_6\}$ if necessary, we can assume without loss of generality that the cycle $x_1x_2x_3x_4x_5x_6$ is contained in $\lk(u,\Delta_{\Lambda})$ and the claim follows from Assumption~\ref{assum:corner1} (2) and Definition~\ref{def:leq}. So we assume $u_1\neq u_2$. Then $d(u_1,u_4)>d(u_1,u_2)\ge 1$. By Lemma~\ref{lem:2stepin}, $x_1\sim y^{a_1-1}_1$. Up to replacing $u_1$ by an extremal vertex of $\bar\Delta_{\Lambda,\Lambda'}$ that is $\ge y^{a_1-1}_1$ in $\mathcal P$, we can assume $u_1$ and $u_2$ are adjacent. Then $d(u_1,u_4)=2$, $u_1=y^1_2>y^2_2<y^3_2=u_4$ and $u_2\le y^2_2$. 
Consider
\begin{center}
	$x_3x_4x_5u_4*u_1$ around $u_2=u$
\end{center}
 with  $*=x_1$ if $y^2_2=u$ and $*=y^2_2$ if $y^2_2\neq u$. In the former case, we can assume $u_1=x_2$ and $u_4=x_6$ and repeat the previous discussion. In the latter case, as $u<y^2_2<u_4$, we have $1<\tau(y^2_2)<n$. Thus without loss of generality, we assume $y^2_2$ is of type $\hat s'$ with $s'\in\Lambda_{\alpha\beta}\cap \Lambda'$. 
  We can view the 6-cycle as in $\Delta^u_{\Lambda\setminus\{t'_1\}}$. By Assumption~\ref{assum:corner1} (2), either $x_4\sim y^2_2$, which implies $x_4\sim x_1$ (as $s'$ separates $s_j$ from $\eta$); or $\{x_3,x_5,y^2_2\}$ have a common upper bound in $\mathcal P_\alpha$, which is also a common upper bound for $\{x_3,x_5,x_1\}$ in $\mathcal P_\alpha$.
  
 \medskip
 \noindent
 \underline{Case 2: $X_1\cap X_3\neq\emptyset$.} Take $p\in X_1\cap X_3$. If $p$ is not of type $\hat t'_1$ or $\hat t'_n$, then $x_4\sim x_1$. Now assume $p$ is of type $\hat t'_1$ or $\hat t'_n$. Then the triple $X_1,X_2,X_3$ satisfies the assumption of Lemma~\ref{lem:intersection21}, as well as the triple $X_1,X_4,X_3$. We can assume possibility 3 of Lemma~\ref{lem:intersection21} does not happen for both triples, otherwise the claim is already proved.

Suppose both triples satisfies Lemma~\ref{lem:intersection21} (1). Then there are $z,z'\in \mathcal P$ with $z\sim\{x_1,x_3,x_4\}$ and $z'\sim\{x_1,x_5,x_4\}$. By C$_4$ applied to $x_1x_2x_3z$, we can assume $z\sim x_2$ up to replacing $x_2$ by another vertex of the same type. Similarly, we can assume $z'\sim x_6$. We also assume $z,z'$ are of type $\hat t'_1$ or $\hat t'_n$, otherwise $x_4\sim x_1$. If $z=z'$ has type $\hat t'_n$ then $z$ is a common upper bound for $\{x_1,x_3,x_5\}$ in $\mathcal P$. If $z=z'$ has type $\hat t'_1$, then we view $\omega$ as in $\Delta_{\Lambda\setminus\{t'_1\}}$ and the claim follows from Assumption~\ref{assum:corner1} (2). If $z$ and $z'$ are adjacent, we can assume without loss of generality that $z$ has type $\hat t'_1$ and $z'$ has type $\hat t'_n$. Consider $x_3x_4z'x_1x_2$ around $z$, Lemma~\ref{lem:5cycle} and Assumption~\ref{assum:corner1} (1) imply that either $x_3\sim z'$, which implies $z'$ is a common upper bound for $\{x_1,x_3,x_5\}$; or $x_1\sim x_4$. It remains to consider $z$ and $z'$ are not adjacent, and $x_1$ and $x_4$ are not adjacent. However, this is impossible for the following reason. Let $\Lambda_1$ be the smallest subtree containing $s_j,\eta$ and $\Lambda'$. Then each maximal linear subdiagram $\Gamma$ of $\Lambda_1$ is either contained in $\Lambda_{\alpha\beta}$, or is contained in a $B_n$-like or $D_n$-like subdiagram of $\Lambda$, or is contained in $\Lambda'$. Thus $\Delta_{\Lambda,\Gamma}$ is bowtie free either by bowtie freeness of $\mathcal P_{\alpha\beta}$, or by Theorem~\ref{thm:BD-robust}, or by Proposition~\ref{prop:propagation} and Proposition~\ref{prop:propagation2}. Thus $\Delta_{\Lambda,\Lambda_1}$ satisfies labeled 4-cycle condition by Lemma~\ref{lem:4wheel}. Hence there is a vertex $w$ with type $\hat s_w$ such that $w$ is adjacent to each of $\{z,z',x_1,x_3\}$ and $s_w$ is contained in the smallest subtree of $\Lambda$ spanned $\{\alpha,\beta,s_z,s_{z'}\}$ where $z,z'$ have types $\hat s_z,\hat s_{z'}\in \{\hat t'_n,\hat t'_1\}$. As $s_w\neq s_z$ and $s_w\neq s_{z'}$, we have $s_w\in \Lambda_{s_j\eta}$, so $x_1\sim x_4$ by Lemma~\ref{lem:transitive}. 

If both triples satisfy Lemma~\ref{lem:intersection21} (2), then up to replacing $x_2,x_6$ by appropriate $p_3$ in Lemma~\ref{lem:intersection21} (2), there are $x'_3\in \mathcal P$ and $z$ of type $\hat t'_1$ such that $z\sim\{x_1,x_4\}$, $x'_3\sim\{x_3,x_4\}$ and $z<x'_3<x_2$; and there are $x'_5\in \mathcal P$ and $z'$ of type $\hat t'_1$ such that $z'\sim\{x_1,x_4\}$, $x'_5\sim\{x_5,x_4\}$ and $z'<x'_5<x_6$. We can assume $x'_3,x'_5\in \mathcal P_\alpha$ (if $x'_3$ or $x'_5$ is the midpoint of an edge of type $\hat t_1\hat t'_1$, we can replace it by the vertex in this edge of type $\hat t_1$).
We repeat the previous paragraph with the role of $x_3,x_5$ replaced by $x'_3,x'_5$ to deduce that either $\{x_1,x'_3,x'_5\}$ has a common upper bound in $\mathcal P$, which is also a common upper bound for $\{x_1,x_3,x_5\}$, or $x_1\sim x_4$. The case of one triple satisfying Lemma~\ref{lem:intersection21} (1) and another triple satisfying Lemma~\ref{lem:intersection21} (2) is similar. 
\end{proof}

\subsection{Reduction under Assumption~\ref{assum:corner3}}

\begin{prop}
	\label{prop:reduction2}
Let $\Lambda,\Lambda',\alpha,\alpha'$ be as in Assumption~\ref{assum:corner3}. Let $t_3$ be the vertex of $\Lambda'$ that is adjacent to both $t_1$ and $t'_1$, and let $t_4$ be the vertex in the path from $t_3$ to $t_n$ that is adjacent to $t_3$.

We assume that Assumption~\ref{assum:corner3} holds, and in addition:
\begin{enumerate}
	\item if $t_4\neq t_n$, then for each vertex $*$ of type $\hat t_n$, $\Delta^*_{\Lambda\setminus\{t_n\}}$ is $(\alpha,t_4,\alpha')$-\'etendard and $(\alpha',t_4,\alpha)$-\'etendard;
	\item if $t'_n$ exists, then for each vertex $*$ of type $\hat t'_n$, $\Delta^*_{\Lambda\setminus\{t'_n\}}$ is $(\alpha,t_4,\alpha')$-\'etendard and $(\alpha',t_4,\alpha)$-\'etendard.
\end{enumerate}
Then the following holds true:
\begin{enumerate}
	\item $\Delta_{\Lambda,\Lambda_{\alpha\alpha'}}$ is bowtie free;
	\item $\Delta_\Lambda$ is $(\alpha,t_4,\alpha')$-\'etendard and $(\alpha',t_4,\alpha)$-\'etendard.
\end{enumerate}
\end{prop}

\begin{proof}
For the first assertion, we show $\Delta_{\Lambda,\Lambda_{\alpha\alpha'}}$ satisfies the hypothesis of Lemma~\ref{lem:bowtie free criterion}. Lemma~\ref{lem:bowtie free criterion} (1) and (2) follow from Assumption~\ref{assum:corner1} (1). Now given embedded 4-cycle $x_1x_2x_3x_4$ in $\Delta_\Lambda$ of type $\hat\alpha\hat\alpha'\hat\alpha\hat\alpha'$. Then by Lemma~\ref{lem:intersection3}, there exists a vertex $z\in \bar\Delta_{\Lambda,\Lambda'}$ such that either $z\sim\{x_1,x_3\}$ or $z\sim\{x_2,x_4\}$. By symmetry, we only treat the former case. We can assume without loss of generality that $z$ is a vertex of $\Delta_{\Lambda}$ and suppose $z$ has type $\hat s_z$. Note that the path $\Lambda_{\alpha s_z}$ from $\alpha$ to $s_z$ is contained in a $B_m$-like or $D_m$-like subdiagram of $\Lambda$. Hence $\Delta_{\Lambda,\Lambda_{\alpha s_z}}$ is bowtie free by Theorem~\ref{thm:BD-robust} -- let $\mathcal P_1$ be its vertex set such that elements of type $\hat\alpha$ are minimal. Let $z'$ be the join of $x_1$ and $x_3$ in $\mathcal P_1$, with type $\hat s_{z'}$. By Remark~\ref{rmk:4cycle diagonal}, $z'\sim\{x_2,x_4\}$. If $s_{z'}\in \Lambda_{\alpha\alpha'}$, then Lemma~\ref{lem:bowtie free criterion} (3) are satisfied. If $s_{z'}\notin \Lambda_{\alpha\alpha'}$, then we view $x_1x_2x_3x_4$ in $\lk(z',\Delta_\Lambda)= \Delta^{z'}_{\Lambda\setminus\{s_{z'}\}}$. By Assumption~\ref{assum:corner1} (1), there exists a center $z''$ of $x_1x_2x_3x_4$ of type $\hat s_{z''}$ with $s_{z''}\in \Lambda_{\alpha\alpha'}$, as desired.

We need the following observation before proving Assertion 2. 
Let $\bar\Lambda$ be the minimal subtree of $\Lambda$ containing $\alpha,\alpha',t_n$ and $t'_n$ (if $t'_n$ exists). $\Delta_{\Lambda,\bar\Lambda}$ satisfies labeled 4-cycle condition. To see this, let $\Lambda_\alpha$ be defined before Lemma~\ref{lem:generalized 6-cycle}. Similarly we define $\Lambda_{\alpha'}$. Hence $\Lambda_\alpha$ and $\Lambda_{\alpha'}$ satisfies labeled 4-cycle condition by Theorem~\ref{thm:BD-robust}. As each maximal linear subdiagram of $\bar\Lambda$ is either contained in $\Lambda_{\alpha\alpha'}$, or $\Lambda_{\alpha}$, or $\Lambda_{\alpha'}$, or $\Lambda'$, by Lemma~\ref{lem:4wheel}, Proposition~\ref{prop:propagation}, Proposition~\ref{prop:propagation2} (3) and Assumption~\ref{assum:corner1} (1), $\Delta_{\Lambda,\bar\Lambda}$ satisfies labeled 4-cycle condition. 

Let $\Gamma_\alpha$ (resp. $\Gamma_{\alpha'}$) be the smallest subtree of $\Lambda$ containing $\alpha, t'_1$ and $t_4$ (resp. $\alpha',t'_1,t_4$). Let $\mathcal Q_\alpha$ (resp. $\mathcal Q_{\alpha'}$) be the vertex set of $(t'_1,t_4)$ subdivision of $\Delta_{\Lambda,\Gamma_\alpha}$ (resp. $\Delta_{\Lambda,\Gamma_{\alpha'}}$), equipped with the partial order which is the opposite of Definition~\ref{def:subdivision}. Let $\mathcal P_\alpha$ be defined before Lemma~\ref{lem:generalized 6-cycle}. We define $\mathcal P_{\alpha'}$ in a similar way. By Theorem~\ref{thm:BD-robust}, each of $\mathcal Q_\alpha,\mathcal Q_{\alpha'},\mathcal P_\alpha,\mathcal P_{\alpha'}$ is bowtie free and upward flag.

For Assertion 2, by symmetry, we only treat  $(\alpha,t_4,\alpha')$. We claim that for any pair of vertices $\eta\in \Lambda_{\alpha t_1}$ and $\eta'\in \Lambda_{t'_1\alpha'}\setminus\{t'_1\}$ and any 6-cycle
\begin{center}
	$x_1x_2x_3x_4x_5x_6$ in $\Delta_{\Lambda}$ of type $\hat\eta*\hat\eta\hat\eta'\hat\eta*'$ 
\end{center}
with $*,*'\in\{\hat t'_1,\hat t_4\}$, either $\{x_1,x_3,x_5\}$ admit common upper bound in $\mathcal Q_\alpha$, or $x_1\sim x_4$. Assuming this claim, then all assumptions of Corollary~\ref{cor:etendard criterion} are satisfied for $(\alpha,t_4,\alpha')$, hence $\Delta_\Lambda$ is $(\alpha,t_4,\alpha')$-\'etendard. Indeed, Assumption (1) follows from the previous paragraph, and Assumption (3) follows from the claim. Assumption (2) also follows from the claim, except for verifying $\Delta^x_{\Lambda\setminus\{t_1\}}$ is weakly $(t_3,t_4,\alpha')$-\'etendard for any $x$ of type $\hat t_1$. By Corollary~\ref{cor:deg ac triple} and Assumption~\ref{assum:corner1} (1), it suffices to show that for any 6-cycle 
\begin{center}
$\omega=y_1y_2y_3y_4y_5y_6$ in $\Delta^x_{\Lambda\setminus\{t_1\}}$ of type $\hat t_3 \hat t'_1\hat t_3\hat \eta'\hat t_3\hat t'_1$
\end{center}
 either $\{y_1,y_3,y_5\}$ admit common upper bound in $\mathcal Q_\alpha$, or $y_1\sim y_4$. Then $\{y_2,y_4,y_6\}$ are pairwise upper bounded in $\mathcal P_{\alpha'}$. Let $z$ be a common upper bound for them in $\mathcal P_{\alpha'}$ with $\tau(z)=n$. Assume $n\ge 5$, otherwise we are done. Assume $y_4$ is not comparable to each of $\{y_2,y_6\}$ in $\mathcal P_{\alpha'}$, otherwise $y_1\sim y_4$ by Lemma~\ref{lem:transitive}. As $t'_1$ is adjacent to $t_3$, $y_3$ is the join of $y_2$ and $y_4$ in $\mathcal P_{\alpha'}$, so $y_3\sim z$. Similarly, $y_5\sim z$. If $y_2\neq y_6$, then $y_1$ is the join of $\{y_2,y_6\}$ in $\mathcal P_{\alpha'}$. Hence $y_1\sim z$. So we can view $\omega$ in $\lk(z,\Delta_\Lambda)$ and the desired conclusion follows from the two assumptions of the proposition.

It remains to prove this claim. Let $X_1,X_2,X_3,X_4$ be full subcomplexes of $\Delta_{\Lambda,\Lambda'}$ spanned by vertices that are adjacent or equal to $x_1,x_3,x_4,x_5$ respectively. By Definition~\ref{def:leq}, Assumption~\ref{assum:corner1} (3) (5), Assumption~\ref{assum:corner3} (1) (2) and the two addition assumptions in this proposition all hold true with $\alpha$ replaced by $\eta$ and $\alpha'$ replaced by $\eta'$. Hence Lemma~\ref{lem:intersection31} implies that either $X_1\cap X_3\neq\emptyset$ or $X_2\cap X_4\neq\emptyset$. 

\medskip
\noindent
\underline{Case 1: $X_2\cap X_4\neq\emptyset$.} If $X_2\cap X_4$ contains a vertex $x$ of $\bar\Delta_{\Lambda,\Lambda'}$ with $\tau(x)=1$, then $\{x_1,x_3,x_5\}$ are pairwise upper bounded in $\mathcal Q_\alpha$ defined as above. As $\mathcal Q_\alpha$ is upward flag, by Theorem~\ref{thm:BD-robust}, $\{x_1,x_3,x_5\}$ have a common upper bound in $\mathcal Q_\alpha$. Now assume $X_2\cap X_4$ does not contain any vertex of $\bar\Delta_{\Lambda,\Lambda'}$ with $\tau$-value $1$. Then Lemma~\ref{lem:transitive} implies that  $X_2\cap X_4$ contains a maximal element of $\mathcal P$ as the type of a non-extremal element in $X_2\cap X_4$ separates $\alpha$ from $t_n$ or $t'_n$.
By similar considerations, $X_1\cap X_2$ and $X_1\cap X_4$ both contain extremal vertices of $\bar\Delta_{\Lambda,\Lambda'}$.
Let $(u_1,u_2,u_4)$ be as in the proof of Proposition~\ref{prop:reduction1}, minimizing \eqref{eq:ds7}. Then $\tau(u_2)=n$.  We define $y_i$ and $y^j_i$ as in Proposition~\ref{prop:reduction1}. By Lemma~\ref{lem:corner2} and Proposition~\ref{prop:bestvina}, there are three possibilities.

\smallskip
\noindent
\underline{Case 1.1: $d(u_2,u_4)=2$ and $d(u_1,u_2)=d(u_1,u_4)$.} As $\tau(u_2)=n$, we have $\tau(u_4)=n$.
If $d(u_2,u_1)\ge 2$, then Lemma~\ref{lem:2stepin} implies that $x_3\sim y^{a_3-2}_3$. Hence $y^{a_3-2}_3\in X_1\cap X_2$. Note that $\tau(y^{a_3-2}_3)\neq 1$ as $y^{a_3-2}_3>y^{a_3-1}_3<y_3=u_4$. Thus by replacing $u_1$ by a maximal element of $\mathcal P$ lower bounded by $y^{a_3-2}_3$, we have $d(u_2,u_1)=2$. In particular, $\tau(u_1)=n$. Thus $\{x_1,x_3,x_5\}$ are pairwise upper bounded in $\mathcal P_\alpha$. By Theorem~\ref{thm:BD-robust}, they have a common upper bound, denoted $z$, in $\mathcal P_\alpha$. Assume $\tau(z)=n$. If $n=4$, then $z$ is of type $\hat t_4$ and $z$ is a common upper bound for $\{x_1,x_3,x_5\}$ in $\mathcal Q_\alpha$. Hence we will assume $n\ge 5$.

Suppose $z$ is not adjacent to $x_4$. As the 4-cycle $x_3x_4x_5z$ is embedded and induced, by Lemma~\ref{lem:tripod}, there is a center $z'$ of this 4-cycle of type $\hat s_{z'}$ such that $s_{z'}\in \Lambda_{\eta t_3}$. Hence $\{x_1,x_3,x_5\}$ are pairwise upper bounded in $\mathcal Q_\alpha$. Hence they have a common upper bound in $\mathcal Q_\alpha$.  

Now we assume $z\sim x_4$. 
By C$_4$ applied to $zx_1x_2x_3$ and $zx_5x_6x_1$, up to replacing $x_2$ and $x_4$ by vertices of the same type, we can assume $x_1x_2x_3x_4x_5x_6$ is contained in $\lk(z,\Delta_{\Lambda})$, thus the claim holds by Assumptions 1 and 2 of this proposition.

It remains to treat $d(u_2,u_1)=1$. See Figure~\ref{fig:reduction2} (1). Then $\tau(u_1)=1$. If $u_1$ is of type $\hat t_1$, then $x_3\sim u_1<y_3=u_4$ implies that $x_3\sim u_4$. Thus $u_4$ is a common upper bound for $\{x_1,x_3,x_5\}$ in $\mathcal P_\alpha$ and we finish as before. Now we assume $u_1$ is of type $\hat t'_1$. So it follows from $x_5\sim y_2\ge u_1$ and Lemma~\ref{lem:transitive} that if $\tau(y_2)\le 3$, then $u_1\sim x_5$ and $u_1$ is a common upper bound for $\{x_1,x_3,x_5\}$ in $\mathcal Q_\alpha$. So we assume $\tau(y_2)\ge 4$. 
Note that $u_1\ge x_1\le x_6\ge x_5$ in $\mathcal Q_\alpha$. Consider the 5-cycle $u_1y_2x_5x_6x_1$. As $\mathcal Q_\alpha$ is bowtie free and upward flag, and $\tau(y_2)\ge 4$, by Lemma~\ref{lem:5cycle}, we have either $x_5\sim u_1$, which can be treated as before; or $y_2\sim x_1$, which implies $x_1\sim u_2$, hence $u_2$ is a common upper bound for $\{x_1,x_3,x_5\}$ in $\mathcal P_\alpha$, and we finish as the previous paragraphs.

	\begin{figure}[h]
	\centering
	\includegraphics[scale=1]{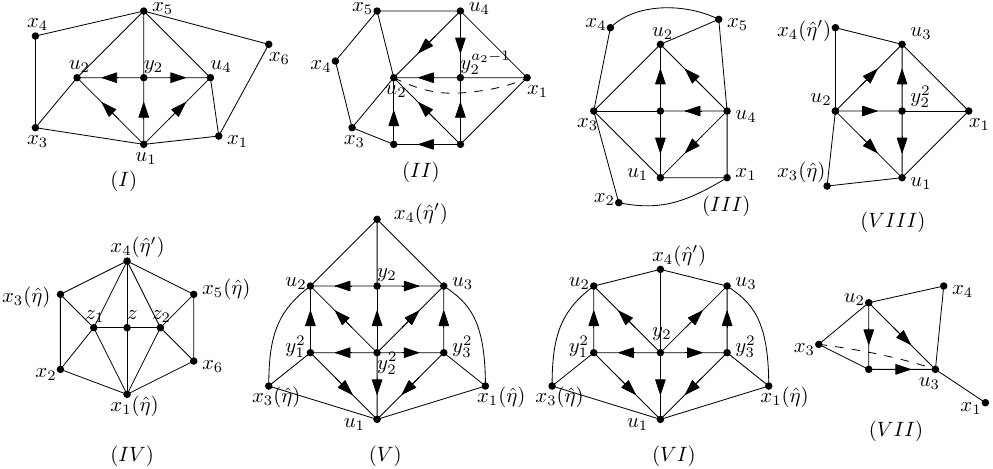}
	\caption{}
	\label{fig:reduction2}
\end{figure}

\smallskip
\noindent
\underline{Case 1.2: $d(u_2,u_4)=1$ and $d(u_1,u_2)<d(u_1,u_4)$.} 
See Figure~\ref{fig:reduction2} (2). As $u_4=y^{a_2}_2<y^{a_2-1}_2$, we have $\tau(y^{a_2-1}_2)\ge 2$. This together with $u_2\ge y^{a_2-1}_2\sim x_1$ imply that $u_2\sim x_1$. Hence $u_2$ is a common upper bound of $\{x_1,x_3,x_5\}$ in $\mathcal P_\alpha$, and we finish as before.

\smallskip
\noindent
\underline{Case 1.3: $d(u_2,u_4)=1$ and $d(u_1,u_2)>d(u_1,u_4)$.} By Lemma~\ref{lem:2stepin}, $x_3\sim y^{a_2-1}_2$. So up to replacing $u_1$ be a maximal element of $\mathcal P$ lower bounded by $y^{a_2-1}_2$, we can assume $d(u_1,u_2)=2$.
See Figure~\ref{fig:reduction2} (3). Then this case is symmetric to the $d(u_1,u_2)=1$ subcase of Case 1.1, by exchanging the role of $u_1$ and $u_4$, and the role of $x_3$ and $x_5$.

\medskip
\noindent
\underline{Case 2: $X_1\cap X_3\neq\emptyset$.} If there is a vertex in $X_1\cap X_3$ with $\tau$-value being $1$, then $x_1\sim x_4$. So we assume $X_1\cap X_3$ does not contain vertices of $\bar\Delta_{\Lambda,\Lambda'}$ with $\tau$-value $1$. We first show that if both $X_1\cap X_2\cap X_3$ and $X_1\cap X_4\cap X_3$ contain a maximal element of $\mathcal P$, then the claim holds true. Indeed, let $z_1$ and $z_2$ be two maximal elements of $\mathcal P$ such that $z_1\sim \{x_1,x_3,x_4\}$ and $z_2\sim\{x_1,x_5,x_4\}$. See Figure~\ref{fig:reduction2} (IV). If $z_1=z_2$, then $z_1$ is a common upper bound for $\{x_1,x_3,x_5\}$ in $\mathcal P_\alpha$, and we finish as in Case 1.1. Assume $z_1\neq z_2$. Let $\bar\Lambda$ be as in Case 1.1. So $\Delta_{\Lambda,\bar\Lambda}$ satisfies labeled 4-cycle condition. Then either $z_1\nsim z_2$ and there is a vertex $z$ of type $\hat s_z$ such that $z$ is a center for $x_1z_1x_4z_2$ and $s_z\in \bar\Lambda$, or $z_1\sim z_2$, or $x_1\sim x_4$.

 It suffices to consider the first two cases. For the first case,
if $s_z\in \Lambda_{\alpha\alpha'}$, then $x_1\sim x_4$ (it is worth mentioning that $s_z\in \Lambda_{\alpha\alpha'}$ is automatically true in the special case $t_n=t_4$).
Now assume $s_z\notin \Lambda_{\alpha\alpha'}$. By C$_4$ applying to $x_1x_2x_3z_1$, up to replacing $x_2$, we may assume $x_2\sim z_1$. Consider the 5-cycle $\omega=zx_4x_3x_2x_1$ with center $z_1$. Similar to the first paragraph of the proof of Lemma~\ref{lem:generalized 6-cycle}, we may assume $\omega\subset \Delta^{z_1}_{\Lambda\setminus\{t_n\}}$ when $z_1$ is of type $\hat t_n$ or $\omega\subset \Delta^{z_1}_{\Lambda\setminus\{t'_n\}}$ when $z_1$ is of type $\hat t'_n$. By Assumptions 1, 2 of this proposition and Lemma~\ref{lem:5cycle etendard} (with roles of $t_1,t_3,t_4$ played by $\eta,\eta'$ and $s_z$ respectively), either $x_4\sim x_1$, or $z\sim x_3$. Similarly, considering $zx_4x_5x_6x_1$ with center $z_2$, we deduce either $x_4\sim x_1$ or $x_5\sim z$. We only need to treat $z\sim\{x_3,x_5\}$, in which case $\{x_1,x_3,x_5\}$ have a common upper bound in $\mathcal P_\alpha$ and we finish as in Case 1.1. For the case $z_1\sim z_2$, we can consider $x_2x_3x_4z_2x_1$ around $z_1$ and apply Lemma~\ref{lem:5cycle etendard}. The rest of the argument is similar as before.

It remains to prove both $X_1\cap X_2\cap X_3$ and $X_1\cap X_4\cap X_3$ contain a maximal element of $\mathcal P$. By symmetry, we only treat the first intersection. By a similar argument as the beginning of Case 1, we know $X_1\cap X_2,X_2\cap X_3$ and $X_1\cap X_3$ contain extremal vertices of $\bar\Delta_{\Lambda,\Lambda'}$. Take extremal vertices $u_i$ of $\bar\Delta_{\Lambda,\Lambda'}$ contained in  $X_{i}\cap X_{i+1}$ for $i\in \mathbb Z/3\mathbb Z$ such that the following quantity
$$
d(u_1,u_2)+d(u_2,u_3)+d(u_3,u_1)
$$
is minimized. Define $y_i$ and $y^j_i$ as before.
As  $X_1\cap X_3$ does not contained vertices with $\tau$-value 1, $\tau(u_3)=n$. By Lemma~\ref{lem:corner3} and Proposition~\ref{prop:bestvina}, either $d(u_2,u_3)=2$ and $d(u_2,u_1)=d(u_3,u_1)$, or $d(u_2,u_3)=1$ and $d(u_2,u_1)\neq d(u_3,u_1)$.

First we treat $d(u_2,u_3)=2$. Assume $d(u_2,u_1)=d(u_3,u_1)=1$. Then $u_2>y_2<y_3$ and $u_1<y_2$. Consider $x_3x_4y_2u_1$ around $u_2$. By Lemma~\ref{lem:45wheel}, either $x_4\sim u_1$, which contradicts that $X_1\cap X_3$ does not contain vertices with $\tau$-value 1; or $x_3\sim y_2$. As $y_2<u_3$ and $\tau(y_2)\ge 2$, Lemma~\ref{lem:transitive} implies that $x_3\sim u_3$. So $u_3\sim\{x_1,x_3,x_4\}$.

Now assume $d(u_2,u_1)=d(u_3,u_1)\ge 2$. Similar to Case 1.1, we can assume $d(u_2,u_1)=d(u_3,u_1)=2$. Suppose $d(y_2,u_1)=2$. See Figure~\ref{fig:reduction2} (V). We consider 
$u_2y_2u_3*u_1*'$,
where $*=y^2_3$ if $y^2_2<y^2_3$ and $*=x_1$ if $y^2_2=y^2_3$; $*'=y^2_1$ if $y^2_2<y^2_1$ and $*'=x_3$ if $y^2_2=y^2_1$. Then $\{y_2,*,*'\}$ are pairwise upper bounded in $\mathcal P_\alpha$. Hence they have a common upper bound, denoted $z$. We can assume $\tau(z)=n$. Note that $\tau(y_2)\ge 2$ as $y_2>y^2_2$, thus we deduce from $x_4\sim y_2\le z$ that $x_4\sim z$. Similarly, $z\sim \{x_1,x_3\}$, as desired.

Suppose $d(y_2,u_1)=1$. See Figure~\ref{fig:reduction2} (VI). Then Lemma~\ref{lem:corner3} implies that $y_2$ has type $\hat t_1$. If $y^2_1=y_2$, then $x_3\sim y_2<u_3$ implies that $x_3\sim u_3$. So $u_3\sim\{x_1,x_3,x_4\}$. We also assume $\tau(y^2_1)\ge 3$, otherwise $x_3\sim y_2$ and we finish as before.
The case of $y^2_3=y_2$ or $\tau(y^2_3)\le 2$ is symmetric. So we assume $y^2_1>y_2<y^2_3$, $\tau(y^2_1)\ge 3$ and $\tau(y^2_3)\ge 3$. In particular, $y^2_1,y^2_3\in \mathcal P_{\alpha'}$. Then $\{y^2_1,x_4,y^2_3\}$ is pairwise upped bounded in $\mathcal P_{\alpha'}$. Hence they have a common upper bound $z\in \mathcal P_{\alpha'}$ with $\tau(z)=n$, and we deduce $z\sim\{x_1,x_3,x_4\}$ as in the previous paragraph.

It remains to treat $d(u_2,u_3)=1$. The case of $d(u_1,u_2)>d(u_1,u_3)$ is identical to Case 1.2, see Figure~\ref{fig:reduction2} (VII). Now assume $d(u_1,u_2)<d(u_1,u_3)$. As in Case 1.3, we can assume $d(u_1,u_3)=2$. See Figure~\ref{fig:reduction2} (VIII). If $u_2$ is not of type $\hat t_1$, then we deduce from $x_4\sim u_2\le u_1$ and Lemma~\ref{lem:transitive} that $x_4\sim u_1$, in particular, $u_1\sim \{x_1,x_3,x_4\}$, as desired. If $u_2$ is of type $\hat t_1$, then $x_3\sim u_2\le u_3$ implies that $u_3\sim x_3$, hence $u_3\sim\{x_1,x_3,x_4\}$.
\end{proof}

\section{Specially \'etendard complexes}
\label{sec:induction}
\subsection{Induction}
\label{subsec:induction}
Let $\Lambda$ be a doubly marked tree diagram.
Given a linear subdiagram $L$, let $\Phi_L$ be the collection of all (closed) marked edges of $L$ together with vertices of $L$ that have valence $\ge 3$ in $\Lambda$. Given $A\in \Phi_L$ and vertex $s\in \Lambda$, let $\bar d(s,A)$ be the average distance between $s$ and vertices in $A$ (when $A$ is a vertex, $\bar d(s,A)=d(s,A)$; when $A$ is an edge, $\bar d(s,A)=d(s,A)+1/2$).
Given an endpoint $s$ of $L$, the \emph{furthest element of $\Phi_L$ from $s$} is the element $A\in \Phi_L$ which maximizes $\bar d(s,A)$. If $\Phi_L\neq\emptyset$, then the furthest element exists and is unique, as $L$ is linear.

Let $T=(t_1,t_2,t_3)$ be an almost colinear triple of $\Lambda$ as in Definition~\ref{def:almost colinear}. We say $T$ is of \emph{type I}, if the following hold:
\begin{enumerate}
	\item $t_1$ and $t_3$ are valence 1 vertices of $\Lambda$, and $\Phi_L\neq\emptyset$ with $L=\Lambda_{t_1t_3}$; 
	\item  if $t_2\notin L$, then the furthest element of $\Phi_L$ from $t_1$ is a vertex and it is adjacent to $t_2$; and
\item if $t_2\in \Lambda_{t_1t_3}$, then the furthest element of $\Phi_L$ from $t_1$ is an edge $e$ and $t_2$ is the vertex of $e$ that is closer to $t_3$.
\end{enumerate}
We say $T$ is of \emph{type II}, if the following hold:
\begin{enumerate}
	\item $t_2\notin \Lambda_{t_1t_3}$ and $t_2$ is adjacent to $t_1$ (in particular, $t_1$ is contained in the path $\Lambda_{t_2t_3}$ from $t_2$ to $t_3$);
	\item all edges of $\Lambda_{t_2t_3}$ have label $3$; and
	\item $t_3$ has valence 1 in $\Lambda$ and interior vertices of $\Lambda_{t_2t_3}$ have valence 2 in $\Lambda$.
\end{enumerate}

In the rest of Section~\ref{subsec:induction}, $\Delta_\Lambda$ is a firm, regular simplicial complex of type $S$, modeled on $\Lambda$, and satisfies C$_5$. 
We say $\Delta_\Lambda$ is \emph{specially \'etendard} if for any almost colinear triple $T$ of type I or II, $\Delta_\Lambda$ is $T$-\'etendard. This definition also makes sense in the slightly more general situation when $\Lambda$ is a forest, see also Remark~\ref{rmk:component etendard}.

A doubly marked tree diagram is \emph{$\wtC$-free} if it does not contain any $\wtC$-core. A \emph{type $A_n$}-subdiagram of a doubly marked tree diagram is a linear subdiagram made entirely of plain edges.
\begin{lem}
	\label{lem:c-elementry etendard}
Suppose $\Lambda$ is $\wtC$-free. Assume in addition that
\begin{enumerate}
	\item  $\Delta_\Lambda$ satisfies the labeled 4-cycle condition;
	\item $\Lambda$ satisfies all requirements of BD-robustness except the one for $D_3$-like subdiagram;
	\item for each simplex $\sigma\subset \Delta_\Lambda$ of type $\widehat T$ such that $\Lambda\setminus T$ is a type $A_n$-subdiagram, $\Delta^\sigma_{\Lambda\setminus T}$ is specially \'etendard.
\end{enumerate}
 Then $\Lambda$ is $T$-\'etendard for each type II triple $T$ in $\Lambda$.
\end{lem}

\begin{proof}
As $\Lambda$ is $\wtC$-free, either $\Lambda$ is of type $A_n$, or $\Lambda$ is linear with exactly one marked edge, or all edges of $\Lambda$ are plain and each vertex $\Lambda$ has valence $\le 2$ except one vertex of valence $3$. We will only treat the last case, as the middle case is similar.

First we show $\Lambda$ is BD-robust. It suffices to consider a $D_3$-like subdiagram $\Lambda'$ of $\Lambda$ and show $\Delta_{\Lambda,\Lambda'}$ is weakly flag (Lemma~\ref{lem:weakly flag equivalent} and Lemma~\ref{lem:4wheel}). Let consecutive vertices of $\Lambda'$ be $b_1,b_3,b_2$. 
Let $s_0$ be the valence $3$ vertex of $\Lambda$. We assume in addition that $b_3\neq s_0$, otherwise $\Lambda'$ sits inside a $D_4$-like subdiagram with center $b_3$ and we are done by Assumption 2. Suppose $b_2$ is the vertex of $\Lambda'$ closest to $s_0$. Let $s,s'$ be two vertices of $\Lambda$ adjacent to $s_0$ such that they are not contained in the path $[b_1,s_0]$ from $b_1$ to $s_0$. Then the smallest subtree $\Lambda_1$ of $\Lambda$ containing $\{b_1,s,s'\}$ is a $D_m$-like subdiagram with $m>3$. Consider a 6-cycle $\omega=x_1x_2x_3x_4x_5x_6$ of type $\hat b_3\hat b_2\hat b_3\hat b_2\hat b_3\hat b_2$. We wish to show there is a vertex $x$ of type $\hat b_1$ or $\hat b_2$ that is adjacent to each of $\{x_2,x_4,x_6\}$. This is clear if $\omega$ is not embedded, so we assume $\omega$ is embedded.

By Assumption 2, there is a vertex $z$ of type $\hat s$ or $\hat s'$ such that $z\sim\{x_1,x_3,x_5\}$. By Assumption 1 and Remark~\ref{rmk:4cycle diagonal} applied to $zx_ix_{i+1}x_{i+2}$ with $i$ odd, we know $z\sim\{x_2,x_4,x_6\}$. So $\omega\subset \lk(z,\Delta_\Lambda)$. By \eqref{eq:join}, there is a simplex $\sigma$ of type $\widehat T$ containing $z$ such that the subdiagram $L$ induced on $(\Lambda\setminus T)^0$ is type $A_n$, $b_1b_3b_2\subset L$ and $\omega\subset \Delta^\sigma_L$. Let $b$ be the leaf of $L$ such that $b_3\in [b_2,b]$. Then $(b_3,b_2,b)$ is a type II colinear triple in $L$. As $\Delta^\sigma_L$ is specially \'etendard,  there is a vertex $w\in \Delta^\sigma_L$ of type $\hat b_1$ or $\hat b_2$ such that $w\sim\{x_1,x_3,x_5\}$. Note that $\Delta^\sigma_L$ is bowtie free by Assumption 1, Lemma~\ref{lem:4wheel} and Lemma~\ref{lem:subdiagramsgeneral}. Thus $w$ being of type $\hat  b_2$ implies that $w=x_2=x_4=x_6$, contradicting to that $w$ is embedded. So $w$ is of type $\hat b_1$. By Remark~\ref{rmk:4cycle diagonal}, $w\sim\{x_2,x_4,x_6\}$, as desired. This shows $\Lambda$ is BD-robust.

Let $(t_1,t_2,t_3)$ be a type II triple in $\Lambda$, with $t'_2$ and $\mathcal P$ defined in the same way as in Definition~\ref{def:almost colinear} and Definition~\ref{def:etendard}. Let $s$ and $s'$ be two vertices of $\Lambda$ adjacent to $s_0$ such that they are not contained in the path from $s_0$ to $t_3$. Then the smallest subtree $\Lambda'$ of $\Lambda$ containing $\{t_3,s,s'\}$ is a $D_m$-like subdiagram with $m>3$. Now we show assumptions of Corollary~\ref{cor:deg ac triple} are satisfied for $(t_1,t_2,t_3)$. Indeed, the first two assumptions of Corollary~\ref{cor:deg ac triple} follows from Assumption 1 and the previous paragraph. Let  $x_1x_2x_3x_4x_5x_6\subset\Delta_\Lambda$ and $t\in \Lambda$ be as in Corollary~\ref{cor:deg ac triple} (3). By BD-robust applied to $\Lambda'$, we find vertex $z\in \Delta_{\Lambda}$ of type $\hat s$ or $\hat s'$ such that $z\sim\{x_2,x_4,x_6\}$. We assume $x_4\nsim x_2$ and $x_4\nsim x_6$, otherwise $x_4\sim x_1$ by Lemma~\ref{lem:transitive}. As the previous paragraph, we can show this 6-cycle is contained in $\lk(z,\Delta_\Lambda)$, and finish as before, using Assumption 3.
\end{proof}

\begin{lem}
	\label{lem:colinear type II reduction}
Suppose $\Lambda$ is tree diagram which is not $\wtC$-free. Suppose that
\begin{enumerate}
	\item for each nonempty simplex $\sigma\subset \Delta_\Lambda$, $\lk(\sigma,\Delta_\Lambda)$ is $BD$-robust;
	\item $\Delta_\Lambda$ satisfies the labeled 4-cycle condition;
	\item for each nonempty simplex $\sigma\subset \Delta_\Lambda$ of type $\hat T$ and each type II triple $T$ of the subdiagram $\Lambda_0$ induced on $(\Lambda\setminus T)^0$, $\Delta^\sigma_{\Lambda\setminus T}$ is $T$-\'etendard.
\end{enumerate}
Then $\Delta_\Lambda$ is $T$-\'etendard for each type II triple $T$ in $\Lambda$.
\end{lem}

\begin{proof}
Let $T=(t_1,t_2,t_3)$ be a type II colinear triple in $\Lambda$. We define $t'_2$ in a similar as Definition~\ref{def:almost colinear}.
Let $\Phi_\Lambda$ be the collection of marked edges of $\Lambda$ and vertices of $\Lambda$ with valence $\ge 3$. As $\Lambda$ is not $\wtC$-free, $\Phi_\Lambda\neq\emptyset$. Let $A\in \Phi_\Lambda$ be the element minimizing the average distance $\bar d(t_3,A)$. If $A$ is an edge, we put $B=A$; if $A$ is a vertex, we let $B$ be the union of two edges containing $A$, such that one edge of $B$ is contained in the path from $A$ to $t_3$.

We now define a $\wtC$-core $\Lambda'$ of $\Lambda$ as follows. If $A$ is a vertex of valence $\ge 4$, then $\Lambda'$ is a $\widetilde D_4$-like subdiagram containing $B$. If $A$ is a vertex of valence $3$ or $A$ is an edge, then $\Phi_\Lambda$ must contain an element $A'\neq A$ (otherwise $\Lambda$ is $\wtC$-free). Let $B'=A'$ if $A'$ is an edge, and $B'$ is a union of two edges containing $A'$ if $A'$ is a vertex, in which case the two edges in $B'$ are not contained in the path from $A'$ to $t_3$. Let $\Lambda'$ be the smallest subtree of $\Lambda$ containing $B$ and $B'$.

As $T$ is of type II, $t_3,t'_2,t_1,t_2$ and $A$ are contained in a common linear subdiagram of $\Lambda$, lining up in such order. Moreover, $t_3,t'_2,t_1$ are $\Lambda'$-extremal, and they are closest to the same terminal vertex of $\Lambda'$, denoted by $s_1$.

We show the hypothesis of Corollary~\ref{cor:deg ac triple} are satisfied for the type II triple $T$. Corollary~\ref{cor:deg ac triple} (1) and (2) follow from Assumptions 1,2 of this lemma and Theorem~\ref{thm:BD-robust}. Let $x_1x_2x_3x_4x_5x_6$ and $t$ be as in Corollary~\ref{cor:deg ac triple} (3).
 We assume $x_2\neq x_6$, otherwise we are done.  By previous discussion, $\{t,t'_2\}\cap \Lambda'=\emptyset$ and $t,t'_2,t_1$ are $\Lambda'$-extremal and closest to a common terminal vertex of $ \Lambda'$. By Proposition~\ref{prop:3 convex sets} and Assumption 1, there is a vertex $x\in \Delta_{\Lambda,\Lambda'}$ of type $\hat s$ such that $x\sim\{x_2,x_4,x_6\}$. As $s\in \Lambda'$, we know $t_3\le t\le t'_2\le t_1\le s$ is contained in a linear subdiagram $L$ of $\Lambda$ with such linear order. We consider 4-cycle $xx_2x_1x_6$. By Assumption 2 and Lemma~\ref{lem:4wheel}, $\Delta_{\Lambda,L}$ is bowtie free
 As $x_2\neq x_6$ are of the same type and $t_1$ is adjacent to $t'_2$, we know $x_1$ is the meet of $x_2$ and $x_6$ in $(\Delta_{\Lambda,L})^0$. By Remark~\ref{rmk:4cycle diagonal},  $x_1\sim x$. If $x_1=x$, then $x_1\sim x_4$. So we assume $x_1\neq x$, in particular, $s\neq t_1$.
Consider 4-cycle $xx_4x_5x_6$. Then either $x_4\sim x_6$ or $x_5$ is the join of $\{x_4,x_6\}$ in $(\Delta_{\Lambda,L})^0$. The former implies $x_4\sim x_1$ by Lemma~\ref{lem:transitive}, so we assume the latter, which implies $x\sim x_5$ by Remark~\ref{rmk:4cycle diagonal}. By symmetry, we assume $x\sim x_3$. So $x_1x_2x_3x_4x_5x_6$ is contained in $\lk(x,\Delta_\Lambda)=\Delta^x_{\Lambda\setminus\{s\}}$. As $x\sim\{x_1,x_3,x_5\}$, it suffices to consider the case $s\neq t_2$. Then $t_3,t_2,t_1$ are contained in the same connected component of $\Lambda\setminus\{s\}$. Note that $(t_1,t_2,t_3)$ is a type II colinear triple in $\Lambda\setminus\{s\}$. So we are done by Assumption 3 and Remark~\ref{rmk:component etendard}.
\end{proof}

\begin{prop}
	\label{prop:propeten}
Let $\Lambda$ be a tree diagram which is not $\widetilde C$-free such that
\begin{enumerate}
	\item for each nonempty simplex $\sigma\subset \Delta_\Lambda$, $\lk(\sigma,\Delta_\Lambda)$ is BD-robust and satisfies the labeled 4-cycle condition;
	\item for each nonempty simplex $\sigma\subset \Delta_\Lambda$, $\lk(\sigma,\Delta_\Lambda)$  is specially \'etendard.
\end{enumerate}
Then
\begin{enumerate}
	\item $\Delta_\Lambda$ is BD-robust and satisfies the labeled 4-cycle condition;
	\item $\Delta_\Lambda$ is specially \'etendard.
\end{enumerate}
\end{prop}

We will write $[s,t]$ for the path between vertices $s,t$ in the diagram $\Lambda$.
\begin{proof}
By Theorem~\ref{thm:BD-robust}, $\Lambda$ is BD-robust. Now we show $\Delta_\Lambda$ satisfies the labeled 4-cycle condition. By Lemma~\ref{lem:4wheel}, it suffices to show $\Delta_{\Lambda,L}$ is bowtie free for a maximal linear subdiagram $L\subset \Lambda$. Let $\alpha,\beta$ be terminal vertices of $L$. Let $\Phi_L$ be defined as the beginning of this section. 

\smallskip
\noindent
\underline{Case 1: $\Phi_L$ have at least two distinct elements.}
Let $A_\alpha$ be the furthest element of $\Phi_L$ from $\alpha$. If $A_\alpha$ is an edge, then we define $B_\alpha=A_\alpha$. If $A_\alpha$ is a vertex, then $B_\alpha$ is a union of two edges containing $A_\alpha$, one edge contained in the path from $A_\alpha$ to $\beta$, another has a vertex outside $L$. Similarly, we define $A_\beta$ and $B_\beta$.
Let $\Lambda'$ be the smallest subtree of $\Lambda$ containing $B_\alpha$ and $B_\beta$. Then $\Lambda'$ is a $\wtC$-core in $\Lambda$.  

First we consider the case that $A_\alpha$ and $A_\beta$ are vertices of $L$. Let $\{t_1,t'_1,t_n,t'_n\}$ be terminal vertices of $\Lambda'$ such that $\{t_1,t'_1\}\subset B_\beta$, $\{t_n,t'_n\}\subset B_\alpha$, $t'_1\notin L$ and $t'_n\notin L$. By Proposition~\ref{prop:reduction1}, it suffices to verify $(\Lambda,\Lambda')$ satisfies Assumption~\ref{assum:corner1}. By the choice of $A_{\alpha}$, the triple $(\alpha,t'_n,\beta)$ is of type I in $\Lambda\setminus\{t'_1\}$. Hence for any vertex $*$ in $\Delta_\Lambda$ of type $\hat t'_1$,  $\Delta^*_{\Lambda\setminus\{t'_1\}}$ is $(\alpha,t'_n,\beta)$-\'etendard by assumptions of the proposition. Then Assumption~\ref{assum:corner1} (2) holds. Assumption~\ref{assum:corner1} (3) can be proved similarly. To see Assumption~\ref{assum:corner1} (4), we extends $[\beta,t'_1]$ in $\Lambda\setminus\{t_1\}$ to a terminal vertex $\alpha'$ of $\Lambda\setminus\{t_1\}$ (it is possible that $t'_1=\alpha'$). Then $(\alpha',t'_n,\beta)$ is of type $I$ in $\Lambda\setminus\{t_1\}$, hence $\Delta^*_{\Lambda\setminus\{t_1\}}$ is $(\alpha',t'_n,\beta)$-\'etendard for any vertex $*\in \Delta_\Lambda$ of type $\hat t_1$. By Definition~\ref{def:leq}, $\Delta^*_{\Lambda\setminus\{t_1\}}$ is $(t'_1,t'_n,\beta)$-\'etendard. Assumption~\ref{assum:corner1} (5) can be proved similarly.

The cases when both $A_\alpha$ and $A_\beta$ are edges of $L$, or exactly one of them is an edge are similar, using the ``extending path'' trick in the previous paragraph handling Assumption~\ref{assum:corner1} (4) if necessary, to reduce to a type I triple, except the special situation that one of them is contained in another where this trick might fail to produce a type I triple. We assume without loss of generality that $A_\beta\subsetneq A_\alpha$. Then $A_\alpha$ is an edge and $A_\beta$ is a vertex. Then $\Lambda'$ is a tripod with its center vertex denoted by $t_3=A_\beta$ and three leaf vertices denoted by $t'_1,t_1,t_4$ ($t'_1,t_1\in B_\beta$ as in the previous paragraph). Assumption~\ref{assum:corner1} (2) (4) is similar as before, and Assumption~\ref{assum:corner1} (3) is empty. For Assumption~\ref{assum:corner1} (5), by the choice of $A_\beta$, each edge in the path $\Lambda_{\alpha t_3}$ is plain and all interior vertices of $\Lambda_{\alpha t_3}$ has valence two in $\Lambda$. 

If $t_3$ has valence $\ge 3$ in $\Lambda\setminus\{t_4\}$, then the ``extending path'' trick still works: we extend the path $[\alpha,t_3]$ beyond $t_3$ in $\Lambda\setminus\{t_4\}$ a terminal vertex $\beta'$ of $\Lambda\setminus\{t_4\}$. Then $(\beta',t'_1,\alpha)$ is of type I in $\Lambda\setminus\{t_4\}$, hence $\Delta^*_{\Lambda\setminus\{t_4\}}$ is $(\beta',t'_1,\alpha)$-\'etendard for appropriate $*$. By Definition~\ref{def:leq}, $\Delta^*_{\Lambda\setminus\{t_4\}}$ is $(t_3,t'_1,\alpha)$-\'etendard, as desired. 

Assume $t_3$ has valence $2$ in $\Lambda\setminus\{t_4\}$. If $t_3t'_1$ is plain, then $(t_3,t'_1,\alpha)$ is of type II in $\Lambda\setminus\{t_4\}$. Hence $\Delta^*_{\Lambda\setminus\{t_4\}}$ is $(t_3,t'_1,\alpha)$-\'etendard by Assumption 2 of the proposition. If $t_3t'_1$ is marked, then we can prove $\Delta^*_{\Lambda\setminus\{t_4\}}$ is $(t_3,t'_1,\alpha)$-\'etendard using the same strategy as Lemma~\ref{lem:c-elementry etendard}. More precisely, by Corollary~\ref{cor:deg ac triple}, it suffices to treat embedded 6-cycle $\omega=x_1x_2x_3x_4x_5x_6$ of type $\hat t_3\hat t_1\hat t_3\hat t\hat t_3\hat t_1$ with $t\in [\alpha,t_1]\setminus\{t_1\}$. Let $\mathcal P_{\alpha t'_1}$ be  $\Delta^0_{\Lambda\setminus\{t_4\},[\alpha,t'_1]}$ endowed with the partial order such that vertices of type $\hat \alpha$ are minimal. By Assumption 1 of the proposition, $\mathcal P_{\alpha t'_1}$ is bowtie free and upward flag. Hence there is a vertex $z\in \mathcal P_{\alpha t'_1}$ of type $\hat t'_1$ such that $z\sim\{x_2,x_4,x_6\}$. If $x_4$ is adjacent to one of $\{x_2,x_6\}$, then $x_4\sim x_1$; otherwise as in Lemma~\ref{lem:c-elementry etendard}, we deduce $z\sim \{z_2,z_4,z_6\}$, which gives Corollary~\ref{cor:deg ac triple} (3).

\smallskip
\noindent
\underline{Case 2: $\Phi_L$ only contains one element.} If this element is an edge, then $\Lambda=L$ and $\Lambda$ is $\wtC$-free, contradiction. Suppose this element is a vertex $v$. If $v$ has valence $\ge 4$ in $\Lambda$, then we consider a $\wtC$-core made of four edges containing $v$, two of them in $L$ and two of them not contained in $L$, and repeat the argument in Case 1. 

It remains to consider $v$ has valence $3$ in $\Lambda$. Then all edges of $L$ are plain, and all interior vertices of $L$ have valence $2$ in $\Lambda$ except $v$. Let $t_1,t'_1$ be two vertices of $L$ that are adjacent to $v$. Let $\alpha,\alpha'$ be terminal vertices of $L$ such that $t'_1\in [v,\alpha']$ and $t_1\in[v,\alpha]$. 
Let $\Phi_\Lambda$ be the collection of vertices of $\Lambda$ that has valence $\ge 3$ and marked edges of $\Lambda$.  Then $\Phi_\Lambda$ has an element different from $v$. 

Suppose there is an element $A\in \Phi_\Lambda$ such that $A$ is not an edge containing $v$. Define $B=A$ if $A$ is an edge, and $B$ is a union of edges $At_n$ and $At'_n$ not contained in $[v,A]$ if $A$ is a vertex. Let $\Lambda'$ be the smallest subtree of $\Lambda$ containing $t_1,t'_1$ and $B$, which is a robust $\wtC$-core of $\Lambda$. By the choice of $v$ and Assumption 2 of this proposition, we know Assumption~\ref{assum:corner1} (3) (5), Assumption~\ref{assum:corner3} (1) (2), and the two additional assumptions in Proposition~\ref{prop:reduction2} hold true. So Proposition~\ref{prop:reduction2} implies that $\Delta_{\Lambda,[\alpha,\alpha']}$ is bowtie free.

It remains to consider when $\Phi_\Lambda$ only has one element different from $v$, and it is an edge $vt_4$ containing $v$. Let $\Lambda'=vt_1\cup vt'_1\cup vt_4$, which is a robust $\wtC$-core. In this case, checking Assumption~\ref{assum:corner1} (5) and Assumption~\ref{assum:corner3} (1) reduces to considering the corresponding conditions in $\Delta^\sigma_L$ where $\sigma$ is a suitable simplex of type $\widehat T$ such that $L$ is the subdiagram induced on $(\Lambda\setminus T)^0$. Then these conditions hold by Assumption 2 of the proposition. The two additional assumptions of Proposition~\ref{prop:reduction2} are empty. Hence $\Delta_{\Lambda,[\alpha,\alpha']}$ is bowtie free.  Assertion 1 is proved.

\smallskip

Now we prove Assertion 2. Type II almost colinear triple can be treated using Lemma~\ref{lem:colinear type II reduction} and Assertion 1. Let $(\alpha, t,\beta)$ be an almost colinear triple of type I in $\Lambda$. Let $L=[\alpha,\beta]$. Then $\Phi_L\neq\emptyset$. We define $A_\alpha$ and $A_\beta$ as before.

 Suppose either $A_\alpha\neq A_\beta$ or $A_\alpha=A_\beta$ is a vertex of valence $\ge 4$ in $\Lambda$. Then we define the robust $\wtC$-core $\Lambda'$ and its vertices $t_n$ and $t'_n$ (if exists) as in Case 1 above. Hence all hypothesis of Proposition~\ref{prop:reduction1} are satisfied. If $t\notin L$, then $t=t'_n$; if $t\in L$, then $t=t_n$. By Proposition~\ref{prop:reduction1} (2), $\Delta_\Lambda$ is $(\alpha,t,\beta)$-\'etendard. 

It remains to consider $\Phi_L$ has only one element, which is a vertex of valence $3$ in $\Lambda$. We repeat the argument in Case 2 above, and use Assertion 2 of Proposition~\ref{prop:reduction2} to conclude $\Delta_\Lambda$ is $(\alpha,t,\beta)$-\'etendard.
\end{proof}

\begin{lem}
	\label{lem:bdrobust}
Suppose $\Lambda$ is a $\wtC$-free doubly marked forest diagram such that $\Delta_\Lambda$ is specially \'etendard and satisfies the labeled 4-cycle condition. Then $\Delta_\Lambda$ is BD-robust.
\end{lem}

\begin{proof}
It suffices to consider the case when $\Lambda$ is a tree.
By the classification of $\wtC$-free diagrams given at the beginning of the proof of Lemma~\ref{lem:c-elementry etendard}, it suffices to consider the diagrams appearing there. For each such diagram, Remark~\ref{rmk:upward flag} and Lemma~\ref{lem:4wheel} show that being specially \'etendard and satisfying the labeled $4$-cycle condition imply BD-robustness, except the requirement for $D_3$-like subdiagrams. Let $\Lambda'=b_1b_3b_2$ be a $D_3$-like subdiagram. If one of $b_1b_3$ or $b_3b_2$ is marked, then we use Lemma~\ref{lem:d3 upward flag} and $B$-robust to conclude. Now assume $\Lambda'$ is made of plain edges. If $b_3$ has valence $\ge 3$ in $\Lambda$, then $\Lambda'$ is contained in a $D_4$-like subdiagram, hence the desired property on $\Delta_{\Lambda,\Lambda'}$ inherits. Now assume 
 $b_3$ has valence 2 in $\Lambda$. Then we can find a leaf vertex $b\in \Lambda$ such that either $[b,b_2]$ is a plain path containing $\Lambda'$, in which case $(b_3,b_2,b)$ is a type II triple; or $[b,b_1]$ is a plain path containing $\Lambda'$, in which case $(b_3,b_1,b)$ is a type II triple. Hence the desired property on $\Delta_{\Lambda,\Lambda'}$ follows from Remark~\ref{rmk:upward flag}. 
\end{proof}

\begin{cor}
	\label{cor:prop}
Suppose	 $\Delta_\Lambda$ is a firm, regular simplicial complex of type $S$, modeled on a doubly marked forest diagram $\Lambda$, and satisfies C$_5$. Suppose that for any simplex $\sigma$ of type $\widehat T$ such that the subdiagram induced on $(\Lambda\setminus T)^0$ is a $\wtC$-free tree, $\Delta^\sigma_{\Lambda\setminus T}$ is specially \'etendard and  satisfies the labeled $4$-cycle condition. Then for any (possibly empty) simplex $\sigma'$ of type $T'$, $\Delta^{\sigma'}_{\Lambda\setminus T'}$ is BD-robust, specially \'etendard, and satisfies the labeled $4$-cycle condition.
\end{cor}

\begin{proof}
Note that assumption of the corollary implies that $\Delta^\sigma_{\Lambda\setminus T}$ is specially
\'etendard and  satisfies the labeled $4$-cycle condition in the slightly more general case that the subdiagram induced on $(\Lambda\setminus T)^0$ is a $\wtC$-free forest. We will prove the corollary by induction on $|(\Lambda\setminus T')^0|$. 
Assume that the statement holds when 
	$|(\Lambda\setminus T')^0|\le n-1$. Now assume $\Lambda\setminus T'$ has $n$ vertices. If $\Lambda\setminus T'$ is
	$\wtC$-free, then the desired conclusion follows from Lemma~\ref{lem:bdrobust} and our hypotheses. Now suppose $\Lambda\setminus T'$ is not $\wtC$-free. If the subdiagram $\Lambda'$ induced on $(\Lambda\setminus T')^0$ is not connected, then by induction and \eqref{eq:join} we know $\Delta^{\sigma'}_{\Pi}$ is BD-robust, specially \'etendard, and 
	satisfies the labeled $4$-cycle condition for each connected component $\Pi$ of $\Lambda'$. Hence the same holds for $\Delta^{\sigma'}_{\Lambda'}$. Now assume $\Lambda'$ is connected. Note that $\Delta^{\sigma'}_{\Lambda'}$ is a firm, regular simplicial complex modeled on $\Lambda'$, and satisfies C$_5$ by \cite[Lem 5.1]{hoda2026trees}. Then
	Proposition~\ref{prop:propeten}, together with the induction hypothesis,
	implies that $\Delta^{\sigma'}_{\Lambda'}$ is BD-robust, specially \'etendard, and satisfies the labeled $4$-cycle condition.
\end{proof}

\subsection{A link condition for contractibility}

Before we prove the main theorem, we recall two previous results. Let $\Lambda'\subset \Lambda$ be an induced subdiagram. A link of $\Delta_\Lambda$ \emph{modeled on the subdiagram $\Lambda'$} is a link of form $\lk(\sigma,\Delta_\Lambda)$ such that $\sigma\subset \Delta_\Lambda$ is a simplex of type $\widehat T$ with the subdiagram induced on $(\Lambda\setminus T)^0$ being exactly $\Lambda'$. 

\begin{thm}(\cite[Thm 5.16]{hoda2026trees})
	\label{thm:atomic BD robust}
	Suppose	$\Delta_S$ is firm, regular, modeled on the a doubly marked tree diagram $\Lambda$, and satisfies C$_5$. 	Suppose $\Lambda$ is not $\wtC$-free. 	Suppose that links of $\Delta_S$ modeled on $\wtC$-free subdiagrams are BD-robust, and links of $\Delta_S$ modeled on plain paths are bowtie free.

	Then $\Delta_S$ is contractible. Moreover, $\Lambda$ contains a robust $\wtC$-core $\Lambda'$ such that $\Delta_\Lambda$ deformation retracts onto  $\bar\Delta_{\Lambda,\Lambda'}$ which supports an injective metric.
\end{thm}

Theorem~\ref{thm:atomic BD robust}, Corollary~\ref{cor:prop} and Lemma~\ref{lem:bdrobust} combine to give the following.

\begin{cor}
	\label{cor:atomic BD robust}
	Suppose	 $\Delta_\Lambda$ is a firm, regular simplicial complex of type $S$, modeled on a doubly marked tree diagram $\Lambda$, and satisfies C$_5$. Suppose that each link of $\Delta_S$ modeled on a connected $\wtC$-free subdiagrams is specially
	\'etendard and  satisfies the labeled $4$-cycle condition.
	Then $\Delta_\Lambda$ satisfies the labeled $4$-cycle condition. 
	
	If $\Lambda$ is not $\wtC$-free, then $\Delta_S$ is contractible, and $\Lambda$ contains a robust $\wtC$-core $\Lambda'$ such that $\Delta_\Lambda$ deformation retracts onto  $\bar\Delta_{\Lambda,\Lambda'}$ which supports an injective metric.
\end{cor}

Recall that a doubly marked diagram $\Lambda$ has two sets of edges $E_h\subset E_m$.

\begin{thm}\cite[Cor 10.13]{huangbestvina}
	\label{thm:cycle 2}
	Let $\Delta_S$ be a regular simplicial complex of type $S$ modeled on a connected doubly marked diagram $\Lambda$.
Suppose that
\begin{enumerate}
	\item $\Delta_S$ satisfies condition C$_4$;
	\item for any simplex $\sigma\subset \Delta_S$ of type $\hat T$ such that the induced subdiagram on $S\setminus T$ is a tree without edges in $E_h$, $\lk(\sigma,\Delta_S)$ satisfies the labeled $4$-cycle condition. 
\end{enumerate}
Then $\Delta_\Lambda$ is contractible if either $\Lambda$ is a tree with  $|\Lambda^0|\ge 3$ and $E_h\neq\emptyset$, or $\Lambda$ contains a cycle. Moreover,
\begin{enumerate}
	\item if $\Lambda$ is not a tree, then for any unbranched path $P$ in $\Lambda$ with $\Lambda_P$ being connected, the minimal cut complex $\Delta^P_S$ is an $\widetilde A_n$-like complex;
	\item if $\Lambda$ is a tree, then for any linear subdiagram $\Lambda_0=str\subset\Lambda$ with $st\in E_h$, $\Delta_{\Lambda,\Lambda_0}$ admits a piecewise Euclidean CAT$(0)$ metric. 
\end{enumerate}
\end{thm}

The minimal cut complex $\Delta^P_S$ is defined in \cite[Sec 7]{huangbestvina}. See \cite[Sec 6.2]{huangbestvina} for a summary on $\widetilde A_n$-like complexes, introduced in \cite{haettel2022link}. The $\widetilde A_n$-like complexes arising in Theorem~\ref{thm:cycle 2} are also Bestvina complexes of a suitable homogeneous categorical Garside structure in the sense of \cite[Sec 8]{bessis2006garside}, see \cite[Cor 6.7]{huangbestvina}.

Let $\mathcal E$ be the collection of all $\wtC$-free doubly marked tree diagrams with $E_h=\emptyset$. The following is our main theorem.

\begin{thm}
	\label{thm:main}
	Suppose	 $\Delta_\Lambda$ is a firm, regular simplicial complex of type $S$, modeled on a connected doubly marked diagram $\Lambda\notin \mathcal E$, and satisfies C$_5$. Suppose $|\Lambda^0|\ge 3$. Suppose that each link of $\Delta_\Lambda$ modeled on a subdiagram in $\mathcal E$ is specially
	\'etendard and  satisfies the labeled $4$-cycle condition.
Then $\Delta_\Lambda$ is contractible. 

Moreover,
\begin{enumerate}
	\item if $\Lambda$ contains a cycles, then then for any unbranched path $P$ in $\Lambda$ with $\Lambda_P$ being connected, the minimal cut complex $\Delta^P_S$ is an $\widetilde A_n$-like complex;
	\item if $\Lambda$ is a tree with $E_h\neq\emptyset$, then then for any linear subdiagram $\Lambda_0=str\subset\Lambda$ with $st\in E_h$, $\Delta_{\Lambda,\Lambda_0}$ admits a piecewise Euclidean CAT$(0)$ metric;
	\item  if $\Lambda$ is a tree with $E_h=\emptyset$, then $\Lambda$ contains a robust $\wtC$-core $\Lambda'$ such that $\Delta_\Lambda$ deformation retracts onto  $\bar\Delta_{\Lambda,\Lambda'}$ which supports an injective metric.
\end{enumerate}
\end{thm}

\begin{proof}
Condition C$_5$ implies C$_4$, and these conditions pass to links by Lemma~\ref{lem:C_k link inherit}.
By Corollary~\ref{cor:atomic BD robust}, each link of $\Delta_\Lambda$ modeled on a tree without edges in $E_h$ satisfies the labeled 4-cycle condition. So we are done by Theorem~\ref{thm:cycle 2} and Corollary~\ref{cor:atomic BD robust}.
\end{proof}

Now we unpack the assumptions of Theorem~\ref{thm:main} further.
A \emph{special} 4-cycle in $\Delta_\Lambda$ is an embedded 4-cycle of type $\hat s\hat t\hat s\hat t$ for two vertices $s,t\in \Lambda$. Recall the notion of cross center 6-cycle from Definition~\ref{def:crosscenter} (this definition makes sense for doubly marked diagrams $\Lambda$ due to Definition~\ref{def:Coxeter to doubly marked}). 

\begin{thm}
	\label{thm:main cycle}
Suppose	 $\Delta_\Lambda$ is a firm, regular simplicial complex of type $S$, modeled on a connected doubly marked diagram $\Lambda\notin \mathcal E$, and satisfies C$_5$. Suppose $|\Lambda^0|\ge 3$. Suppose that in each link of $\Delta_\Lambda$ modeled on a subdiagram in $\mathcal E$, every special $4$-cycle has a center and every cross center $6$-cycle has a quasi-center.
Then all assumptions of Theorem~\ref{thm:main} hold. In particular $\Delta_\Lambda$ is contractible.
\end{thm}

\begin{proof}
Given vertices $s_1,\ldots,s_k$ in a tree diagram $\Pi$, let $\Pi_{s_1,\ldots,s_k}$ denote the smallest tree subdiagrams of $\Pi$ containing these vertices. When $k=2$, we write $\Pi_{s_1,s_2}$ as $[s_1,s_2]$. Define $(s_1,s_2]$ to be $[s_1,s_2]\setminus\{s_1\}$. Similarly we define $[s_1,s_2)$ and $(s_1,s_2)$.

Let $\mathcal U$ be the class of induced subdiagram of $\Lambda$ that are in $\mathcal E$. It suffices to show for any simplex $\sigma$ of type $\widehat T$ such that the subdiagram $\Pi$ induced on $(\Lambda\setminus T)^0$ is an element of $\mathcal U$, $\Delta^\sigma_{\Pi}$ is both specially \'etendard and satisfies the labeled 4-cycle condition. 
We induct on $|(\Lambda\setminus T)^0|$, and suppose these two properties already hold when $|(\Lambda\setminus T)^0|<n$. Now take $\sigma$ such that $\Pi\in \mathcal U$ has $n$ vertices.

We first show $\Delta^\sigma_\Pi$ satisfies labeled 4-cycle condition. Let $L$ be an arbitrary maximal linear subdiagram of $\Pi$. By Lemma~\ref{lem:4wheel}, it suffices to show $\Delta^\sigma_{\Pi,L}$ is bowtie free. By \cite[Cor 2.24]{hoda2026trees}, it suffices to show any special 4-cycle of $\Delta^\sigma_{\Pi}$ of type $\hat s\hat t\hat s\hat t$ with $s,t\in L$ has a center of type $\hat r$ with $r\in[s,t]$. By assumptions of the theorem, this 4-cycle indeed has a center $x\in \Delta^\sigma_\Pi$ of type $\hat r_0$. If $r_0\in [s,t]$ then we are done. If $r_0\notin [s,t]$, then we view this 4-cycle as in $\lk(x,\Delta^\sigma_\Pi)= \Delta^{\sigma*\{x\}}_{\Pi\setminus \{r_0\}}$. Let $\Pi'$ be the connected component of $\Pi\setminus\{r_0\}$ containing $[s,t]$. Then we view this 4-cycle as in $\Delta^{\sigma'}_{\Pi'}$ for a suitable  $\sigma'\supset \sigma$, and the desired center exists by induction hypothesis.

\medskip

Next we show $\Delta^\sigma_\Pi$ is specially \'etandard. 

\smallskip
\noindent
\underline{Case 1: $\Pi$ is of type $A_n$.} It suffices to verify the hypothesis of Corollary~\ref{cor:deg ac triple}. Let $t_1,t_2,t_3,t'_2\in \Pi$ be as in this corollary, with $t_3$ be a terminal vertex of $\Pi$. The first  hypothesis of the corollary follows from previous discussion. Now we prove Corollary~\ref{cor:deg ac triple} (3) holds. Let $\omega=x_1x_2x_3x_4x_5x_6$ be a 6-cycle of type $\hat t_1\hat t'_2\hat t_1\hat t'_2\hat t_1\hat t$ with $t\in (t'_2,t_3]$ (the indices $x_i$ are slightly shifted compared to Corollary~\ref{cor:deg ac triple} (3)). We $\omega$ is embedded, otherwise Corollary~\ref{cor:deg ac triple} (3) already follows.

We first consider $t=t_3$. Then $\omega$ is a cross center 6-cycle. Hence it has a quasi-center $x$ of type $\hat s$. We assume $x\neq x_6$, otherwise we already have $x_6\sim x_3$. If $s\notin [t_2,t_3]$, then $x\sim \{x_2,x_4,x_6\}$ by Lemma~\ref{lem:transitive}. Hence $\omega\subset\lk(x,\Delta^\sigma_\Pi)\cong \Delta^{\sigma*\{x\}}_{\Pi\setminus\{s\}}$, and Corollary~\ref{cor:deg ac triple} (3) follows by induction hypothesis. Now assume $s\in [t_2,t_3]$. If $s\in [t_2,t'_2]$, then $\{x_1,x_3,x_5\}$ have a common upper bound in $\mathcal P$ defined in Corollary~\ref{cor:deg ac triple}. It remains to consider $s\in (t'_2,t_3]$. We consider $\mathcal Q=(\Delta^\sigma_{\Pi,[t_1,t_3]})^0$ endowed with the partial order with vertices of type $\hat t_1$ being minimal. Then $\mathcal Q$ is bowtie free by previous discussion. Let $z$ be the join of $x_1$ and $x_5$ in $\mathcal Q$. Then $z$ is of type $\hat r$ with $r\in  [t_1,s]$, and $z\le \{x_6,x\}$ in $\mathcal Q$. We assume $z\neq x$, otherwise $x_6\sim x_3$ by Lemma~\ref{lem:transitive}. As $x_1\neq x_3$ and $t'_2$ is adjacent to $t_1$ in $\Pi$, we know $x_2$ is the join of $\{x_1,x_3\}$ in $\mathcal Q$. Hence $x\sim x_2$. As $s\in(t'_2,t_3]$, $x\neq x_2$. Similarly $x\sim x_4$ but $x\neq x_4$. So the 6-cycle $x_1x_2x_3x_4x_5z$ is contained in $\lk(x,\Delta^\sigma_\Pi)= \Delta^{\sigma*\{x\}}_{\Pi\setminus\{s\}}$. By induction, either $\{x_1,x_3,x_5\}$ have a common upper bound in $\mathcal P$; or $x_3\sim z$ which implies $x_3\sim x_6$ by Lemma~\ref{lem:transitive}.

 Assume $t\in (t'_2,t_3)$. Let $x'_6$ be a vertex in $\Delta_\Pi$ of type $\hat t_3$ such that $x'_6\sim x_6$. Then $x'_6\sim\{x_1,x_5\}$. Applying the previous paragraph to $x_1x_2x_3x_4x_5x'_6$, we know either $\{x_1,x_3,x_5\}$ have a common upper bound in $\mathcal P$, or $x_3\sim x'_6$. By C$_4$ applying to $x'_6x_1x_2x_3$ and $x'_6x_5x_4x_3$, up to replacing $x_2$ and $x_4$ by vertices of the same type, we can assume $\omega\subset \lk(x'_6,\Delta^\sigma_\Pi)\cong \Delta^{\sigma*\{x'\}}_{\Pi\setminus\{t_3\}}$, and we are done by induction hypothesis.  This finishes the verification of Corollary~\ref{cor:deg ac triple}(3). Treating Corollary~\ref{cor:deg ac triple} (2)is similar.

\smallskip
\noindent
\underline{Case 2: $\Pi$ is not of type $A_n$.}
Let $T=(t_1,t_2,t_3)$ be an almost colinear triple in $\Pi$ of type I or II, and let
$t'_2$ be as in Definition~\ref{def:almost colinear}. We aim to show $\Delta^\sigma_\Pi$ is $T$-\'etendard.

\smallskip
\noindent
\underline{Case 2.1: $T$ is of type I.}
We verify the three hypotheses of Corollary~\ref{cor:etendard criterion} for
$T$. Let $s_1,\ldots,s_k$ and $\mathcal P$ be as in that corollary.
Since $\Delta^\sigma_\Pi$ satisfies the labeled $4$-cycle condition,
Corollary~\ref{cor:etendard criterion}(1) follows from
Lemma~\ref{lem:subdivision bowtie free}.

For each $1\leq i<k$, the triple $(s_{i+1},t_2,t_3)$ is of type I or type II
in the connected component of $\Pi\setminus\{s_i\}$ containing
$\{s_{i+1},t_2,t_3\}$. Hence
Corollary~\ref{cor:etendard criterion}(3) follows from the induction
hypothesis.

It remains to verify Corollary~\ref{cor:etendard criterion}(2). Consider an
embedded $6$-cycle
\[
\omega=x_1x_2x_3x_4x_5x_6
\]
such that $\{x_1,x_3,x_5\}$ have type $\hat t_1$, the vertices
$x_2,x_4$ have type $\hat t_2$ or $\hat t'_2$, and $x_6$ has type
$\hat t$, where
\[
t\in [t'_2,t_3]\cup\{t_2\}.
\]

\smallskip
\noindent
\underline{Case 2.1.1: $t=t_3$.}
Then $\omega$ is a cross-center $6$-cycle. Hence there is a vertex
$z\in\Delta^\sigma_\Pi$ of type $\hat r$ such that
\[
z\sim\{x_1,x_3,x_5\}.
\]

Suppose first that $r\notin\Pi_{t_1,t_2,t_3}$. Then $\Pi$ is of type $E$
in Definition~\ref{def:special}, and $r$ and $t_2$ lie on the same arm of
$\Pi$. Applying Lemma~\ref{lem:tripod} to the $4$-cycle
$zx_5x_6x_1$, we obtain a center $x'_6\in\Delta_\Pi$ of type $\hat r'$,
where $r'\in[t_1,s_k]$. After using C$_4$ to replace $x_2$ and $x_4$, if necessary, by
vertices of the same respective types, we may assume that
\[
x_1x_2x_3x_4x_5x'_6
\subset \lk(z,\Delta^\sigma_\Pi)
\cong \Delta^{\sigma*\{z\}}_{\Pi\setminus\{r\}}.
\]
In particular, $\{x_1,x_3,x_5\}$ are pairwise bounded above in
$\mathcal P$. By the induction hypothesis (applying to suitable connected component of $\Pi\setminus\{r\}$) and
Lemma~\ref{lem:bdrobust}, they have a common upper bound in $\mathcal P$.

We may therefore assume that $r\in\Pi_{t_1,t_2,t_3}$. If
$r\in\Pi_{t_1,t_2,t'_2}$, then $z$ itself is a common upper bound for
$\{x_1,x_3,x_5\}$ in $\mathcal P$. It remains to consider the case
$
r\in(t'_2,t_3].
$

Let $\mathcal Q=(\Delta^\sigma_{\Pi,[t_1,t_3]})^0$, endowed with the partial order
for which vertices of type $\hat t_1$ are minimal, and let $x'_6$ be the
join of $x_1$ and $x_5$ in $\mathcal Q$. By
Remark~\ref{rmk:4cycle diagonal},
\[
x'_6\sim\{x_6,z\}.
\]
We assume $z\neq x'_6$, otherwise $x_3\sim x_6$ by Lemma~\ref{lem:transitive}. After replacing $x_2$ and
$x_4$, if necessary, we may assume that
\[
x_1x_2x_3x_4x_5x'_6
\subset \lk(z,\Delta^\sigma_\Pi)
\cong \Delta^{\sigma*\{z\}}_{\Pi\setminus\{r\}}.
\]
Let $\bar r\in[t_1,r]$ be the vertex adjacent to $r$. Then
$(t_1,t_2,\bar r)$ is a type I almost colinear triple in
$\Pi\setminus\{\bar r\}$. By the induction hypothesis,
$\Delta^{\sigma*\{z\}}_{\Pi\setminus\{\bar r\}}$ is $(t_1,t_2,\bar r)$-\'etendard. Hence either
$\{x_1,x_3,x_5\}$ have a common upper bound in $\mathcal P$, or
$x_3\sim x'_6$. In the latter case, Lemma~\ref{lem:transitive} implies
that $x_3\sim x_6$.

\smallskip
\noindent
\underline{Case 2.1.2: $t\in[t'_2,t_3)$.}
In this case $t'_2\neq t_3$. Let $\bar t_3\in[t_1,t_3]$ be the vertex
adjacent to $t_3$. Then $(t_1,t_2,\bar t_3)$ is a type I almost colinear
triple in $\Pi\setminus\{t_3\}$. Choose a vertex
$x'_6\in\Delta_\Pi$ of type $\hat t_3$ adjacent to $x_6$. We consider $x_1x_2x_3x_4x_5x'_6$ and repeat the last paragraph of Case 1 to reach the desired conclusion.

\smallskip
\noindent
\underline{Case 2.1.3: $t=t_2$.}
Assume $t_2\neq t'_2$, since otherwise the conclusion follows from
Case~2.1.2. Then $\Pi$ is of type $E$. Let $t_4$ be the tip of the arm
containing $t_2$, and choose a vertex $x'_6\in\Delta_\Pi$ of type
$\hat t_4$ adjacent to $x_6$. Then $(t_1,t'_2,t_4)$ is a type I almost
colinear triple in $\Pi$, and
$
x_1x_2x_3x_4x_5x'_6
$
is a cross center $6$-cycle in $\Delta^\sigma_\Pi$. Repeating the argument of
Case~2.1.1, we conclude that either $\{x_1,x_3,x_5\}$ have a common upper
bound in $\mathcal P$, or $x_3\sim x'_6$. We repeat the last paragraph of Case 1 to finish this case.

Thus Corollary~\ref{cor:etendard criterion}(2) holds in all cases.
Consequently, $\Pi$ is $T$-\'etendard.

\medskip
\noindent
\underline{Case 2.2: $T$ is of type II.}
We verify the three hypotheses of Lemma~\ref{lem:c-elementry etendard} for
$\Pi$. The first was established above. Since $\Pi$ is not of type $A_n$,
the third follows from the induction hypothesis. Finally, every $B_m$-like
subdiagram ($m\ge 2$) and every $D_m$-like subdiagram ($m\ge 4$) is contained
in a possibly larger $B_*$-like or $D_*$-like subdiagram that corresponds to the
$\mathcal P$-part of a type I triple (Definition~\ref{def:etendard}). Thus the second hypotheses follows
from Case~2.1 and Remark~\ref{rmk:upward flag}. This finishes the proof that $\Pi$ is specially \'etendard.
\end{proof}

\subsection{Group theoretical applications}
Recall that $\mathcal E$ is the collection of all $\wtC$-free doubly marked tree diagram with $E_h=\emptyset$. Let $(G,\{H_s\}_{s\in S})$ be a strongly admissible parabolic system over $\Lambda$, with its coset complex $\Delta_\Lambda$. 
A \emph{standard parabolic subgroup} $G_T$ of $G$ is a subgroup generated by $\{H_s\}_{s\in T}$ for some $T\subset S$. Note that $G_T$ itself inherits a strongly admissible parabolic system over $\Lambda'$, where $\Lambda'$ is the subdiagram induced on $T$. If the ambient system on $G$ is firm, so is the inherited system on $G_T$.
We say the parabolic subgroup is \emph{proper} if $S\subsetneq T$. Let $\Delta_{\Lambda'}$ (or $\Delta_T$) be the coset complex for $G_T$ with its inherited system. 

A special feature of $\Delta_{\Lambda}$ arising from a parabolic system is that the links of simplices of type $\widehat T$ are isomorphic to each other (in a way preserving vertex types), and they are all isomorphic to $\Delta_{\Pi}$ with $\Pi$ being the subdiagram induced on $S\setminus T$.

The following is a consequence of Theorem~\ref{thm:main} and Lemma~\ref{lem:group}.
\begin{thm}
	\label{thm:main group}
Suppose $\Lambda$ is connected doubly marked diagram with $|\Lambda^0|\ge 3$ and $\Lambda\notin\mathcal E$.	
Let $(G,\{H_s\}_{s\in S})$ be a firm, strongly admissible parabolic system over $\Lambda$, with its coset complex $\Delta_S$. Suppose that for any induced subdiagram $\Pi\subset \Lambda$ with $\Pi\in \mathcal E$, every special $4$-cycle in $\Delta_\Pi$ has a center and every cross center $6$-cycle in $\Delta_\Pi$ has a quasi-center. Then $\Delta_\Lambda$ is contractible.

 Moreover, the complexes $\Delta^P_S,\Delta_{\Lambda,\Lambda_0},\bar\Delta_{\Lambda,\Lambda'}$ in the three cases of Theorem~\ref{thm:main} are $G$-invariant, and $G$ acts cocompactly by isometries on the relevant metric spaces, such that stabilizers of faces are isomorphic to proper parabolic subgroups of $G$.
\end{thm}

If $\Lambda$ is an extended Coxeter diagram, we let $\bar \Lambda$ be the Coxeter diagram obtained from $\Lambda$ by forgetting the labels of the vertices. Also recall the definition of EFH-type Coxeter diagram from Definition~\ref{def:special}.
The following combines Theorem~\ref{thm:main group},  Theorem~\ref{thm:even Artin} and Lemma~\ref{lem:nonadj}.

\begin{thm}
	\label{thm:s}
	Suppose $\Lambda$ is a connected extended Coxeter diagram diagram such that   $|\Lambda^0|\ge 3$ and $\bar\Lambda$ is not of EFH-type.
	Suppose $\Sh_\Lambda$ is an even order Shephard group (or any strongly admissible Shephard group), with its coset complex $\Delta_\Lambda$. 
	
	Suppose that for each induced subdiagram $\Lambda'\subset\Lambda$ with $\bar\Lambda'$ being of type EFH, every special $4$-cycle in $\Delta_{\Lambda'}$ has a center and every cross center $6$-cycle in $\Delta_{\Lambda'} $ has a quasi-center. Then all conclusions of Theorem~\ref{thm:main group} hold for $\Delta_\Lambda$.
\end{thm}

At last we restrict to Artin groups.
\begin{thm}
	\label{thm:reduction}
	Let $\Lambda$ be a Coxeter diagram. Suppose that,
	for every induced $EFH$-type subdiagram $\Pi\subset\Lambda$,
	\begin{enumerate}
		\item the Artin group $A_\Pi$ satisfies the $K(\pi,1)$-conjecture;
		\item every special $4$-cycle in $\Delta_\Pi$ has a center;
		\item every cross center $6$-cycle in $\Delta_\Pi$ has a quasi-center.
	\end{enumerate}
	Then the Artin group $A_\Lambda$ satisfies the $K(\pi,1)$-conjecture.
\end{thm}

\begin{proof}
We prove the theorem by induction on $|\Lambda^0|$. The $K(\pi,1)$-conjecture known for Artin groups with $\le 2$ generators. Suppose the theorem holds for each $\Lambda$ with $|\Lambda^0|<n$. Take $\Lambda$ with $n$ vertices. We can assume $n\ge 3$. If $\Lambda$ is of type EFH, then $A_\Lambda$ satisfies the $K(\pi,1)$-conjecture by Assumption 1. Suppose $\Lambda$ is not of type EFH. If $\Lambda$ is disconnected with its connected components $\{\Lambda_i\}_{i=1}^k$. Then each $\Lambda_i$ still satisfies the above three assumptions, hence $A_{\Lambda_i}$ satisfies the $K(\pi,1)$-conjecture. So is $A_\Lambda$. Suppose $\Lambda$ is connected. Then Theorem~\ref{thm:s} implies that the Artin complex $\Delta_\Lambda$ is contractible. Note that for each vertex $s\in \Lambda$, $\Lambda\setminus\{s\}$ satisfies the above three assumptions, hence $A_{\hat s}$ satisfies the $K(\pi,1)$-conjecture by induction. Hence $A_\Lambda$ satisfies the $K(\pi,1)$-conjecture by Theorem~\ref{thm:kpi1}.
\end{proof}

\bibliographystyle{alpha}
\bibliography{mybib}
\end{document}